\documentclass[11pt,a4paper]{article}
\usepackage[T1]{fontenc}
\usepackage[utf8]{inputenc}
\usepackage{lmodern}
\usepackage{microtype}
\usepackage{needspace}
\usepackage[leqno]{amsmath}\usepackage{amssymb,mathtools,mathrsfs}\usepackage{graphicx}
\usepackage{bm}
\usepackage{adjustbox} 
\usepackage{amsthm}
\usepackage{capt-of}
\usepackage{caption}
\theoremstyle{plain}
\newtheorem{proposition}{Proposition}
\newtheorem{theorem}[proposition]{Theorem}
\newtheorem{property}[proposition]{Property}
\newtheorem{lemma}[proposition]{Lemma}
\newtheorem{corollary}[proposition]{Corollary}
\theoremstyle{definition}
\newtheorem{definition}[proposition]{Definition}

\theoremstyle{remark}
\newtheorem{remark}[proposition]{Remark}
\newtheorem*{unnumberedremark}{Remark}
\newcounter{majorsection}
\renewcommand{\theproposition}{\arabic{majorsection}.\arabic{proposition}}
\newcommand{\numberedhead}[1]{\refstepcounter{proposition}\textbf{#1~\theproposition.}}
\newcommand{\E}{\mathrm E}
\newcommand{\Sp}{\operatorname{Spec}}
\newcommand{\ii}{\mathrm i}

\usepackage[a4paper,margin=24mm]{geometry}
\usepackage{fancyhdr}
\usepackage{cite}
\usepackage[colorlinks=true,citecolor=black,linkcolor=black,urlcolor=blue,hypertexnames=false]{hyperref}
\allowdisplaybreaks[1]
\begin{document}

\begin{center}
\Large\bfseries The Split $G_2$-Geometry of Rolling-Ball Motions with Twist\\[0.65em]
\normalsize\mdseries Emilio Musso
\end{center}
\medskip

\begin{abstract}
\small
We study the rolling of one sphere on another without slipping and with nonvanishing twist, when their radii are in the ratio $3:1$. Such motions lift to spacelike curves in the double covering $S^2\times S^3$ of the physical configuration space, tangent to the first derived distribution of the exceptional $G_{2,2}$-invariant $(2,3,5)$-distribution. We distinguish six geometric types and use the method of moving frames to investigate the geometry and kinematics of rolling-ball motions of uniform type. For curves of generic or exceptional type, we relate the infinitesimal strain to contact with osculating degenerate curves. We interpret the scalar differential invariants of generic curves in terms of intrinsic projective structures and the exceptional curvature in terms of the variation of a canonical area form on a fixed isotropic plane. We classify periodic homogeneous motions, obtaining a rational resonance criterion for the geometric frequencies of motions of generic type in the elliptic regime. We show that, in symmetric configuration, the resulting one-parameter families of motions with fixed frequency ratio (isoresonant deformations) project onto open cylinders in Lawson minimal tori and Klein bottles in $S^3$. We then describe the kinematics of these deformations.
\end{abstract}
\medskip

\begingroup
\renewcommand{\thefootnote}{}
\footnotetext{%
\noindent\textit{2020 Mathematics Subject Classification.} Primary 53A55; Secondary 53A17, 53C17, 53A10.\par
\noindent\textit{Key words and phrases.} Split $G_2$-geometry, rolling-ball motions with twist, $(2,3,5)$-distributions, differential invariants, periodic homogeneous motions, resonance loci, Lawson minimal tori and Klein bottles, flip-gluing.\par
\noindent Author partially supported by PRIN project ``Real and Complex Manifolds: Topology, Geometry and Holomorphic Dynamics'' (protocols 2017JZ2SW5-004 and 2022AP8HZ9-003); by the GNSAGA of INdAM; and by Politecnico di Torino through the ``Finanziamento Individuale per le Missioni Istituzionali di Ateneo''.}
\endgroup

\section*{Introduction}

The geometry of rolling rigid bodies and the theory of exceptional Lie groups took shape within two largely independent traditions of nineteenth-century mathematics. The former belongs to classical kinematics and the theory of nonholonomic constraints, where the rolling of one surface on another was investigated, among others, by Bour, Darboux, Hadamard, Appell, and Chaplygin \cite{Bour1865,Darboux1896,Hadamard1895,Appell1899,Chaplygin1897}. Of particular relevance to the present work is Vierkandt's 1892 investigation \cite{Vierkandt1892}, which explicitly addressed the rolling and sliding motion of two spheres on one another. The second tradition originates in Killing's investigations into the classification of complex simple Lie algebras \cite{Killing1888,Killing1889a,Killing1889b,Killing1890}, which led to the discovery of the exceptional types, and in the subsequent geometric realizations of $\mathfrak g_2^{\mathbb C}$ by Engel and Cartan (see Agricola \cite{Agricola2008} for a historical account). In separate notes published in 1893, Cartan and Engel realized the fourteen-dimensional exceptional complex Lie algebra $\mathfrak g_2^{\mathbb C}$ as the infinitesimal symmetry algebra of a rank-two distribution on a complex five-dimensional space \cite{Cartan1893,Engel1893}. In his 1894 doctoral thesis \cite{Cartan1894}, Cartan completed Killing's classification of complex simple Lie algebras and exhibited a seven-dimensional complex linear representation of $\mathfrak g_2^{\mathbb C}$. A major achievement was Cartan's celebrated 1910 memoir, in which he developed the local equivalence theory of rank-two distributions with growth vector $(2,3,5)$, identified their maximally symmetric model, and gave a differential-system realization of this model whose integral curves project to curves of constant torsion $1/2$ or $2$ in the round unit three-sphere \cite{Cartan1910}. In his 1914 memoir \emph{Les groupes r\'eels simples, finis et continus} \cite{Cartan1914}, Cartan classified the real forms of complex simple Lie algebras, distinguishing, in particular, the compact real form $\mathfrak g_2$ and the split real form $\mathfrak g_{2,2}$ of $\mathfrak g_2^{\mathbb C}$.

Nearly eight decades later, the connection between the split real form $\mathfrak g_{2,2}$ and the geometry of two spheres rolling on one another without slipping or twisting was explicitly recognized by Robert Bryant (see \cite{Agrachev2007,BorMontgomery2009}). In their 1993 paper, Bryant and Hsu \cite{BryantHsu1993} showed that the rolling of two Riemannian surfaces without slipping or twisting naturally gives rise to a rank-two distribution with growth vector $(2,3,5)$, wherever the Gaussian curvatures of the two surfaces at the points of contact are distinct. As reported by Bor and Montgomery \cite{BorMontgomery2009}, Bryant related the rolling of spheres to curves of constant torsion in the round unit three-sphere and established the correspondence between the exceptional radius ratios $3:1$ and $1:3$ and the constant-torsion values $1/2$ and $2$ appearing in Cartan's 1910 geometric model. For unequal radii other than these exceptional values, the infinitesimal symmetry algebra of the rolling distribution is the six-dimensional algebra $\mathfrak{so}(3)\oplus\mathfrak{so}(3)$; at the exceptional ratios, it enlarges to the fourteen-dimensional split real form $\mathfrak g_{2,2}$. The equal-radius case is excluded from this comparison, since the corresponding no-slip, no-twist distribution is integrable. Bor and Montgomery \cite{BorMontgomery2009} subsequently gave explicit Lie-theoretic and split-octonionic realizations of the exceptional rolling distribution as a $G_{2,2}$-homogeneous geometry. More recently, Hwang and The \cite{HwangThe2025} gave a complementary geometric characterization of the exceptional radius ratio through projective Legendrian curves associated with the complexified rolling distribution. The projective equivalence class of these curves depends on the radius ratio, and the curves are rational normal cubics precisely at the exceptional ratios $3:1$ and $1:3$.

A related direction of research concerns the geometry of abnormal extremals and the associated conformal structures. In a fundamental development, Nurowski \cite{Nurowski2005} showed that every rank-two distribution with growth vector $(2,3,5)$ on a five-dimensional manifold $M$ canonically determines a conformal structure of signature $(2,3)$ on $M$. Agrachev and Zelenko, building on their investigations of abnormal extremals and the associated Jacobi curves, provided an intrinsic interpretation of Cartan's quartic invariant and a geometric construction of Nurowski's conformal structure \cite{AgrachevZelenko2006,Zelenko2006a,Zelenko2006b}. Agrachev \cite{Agrachev2007} also gave an interpretation of the exceptional rolling distribution based on rolling balls and octonions. For the exceptional rolling distribution, this conformal geometry admits a homogeneous realization on the double covering $S^2\times S^3$ of the physical configuration space, equipped with the conformally flat indefinite conformal class represented by the metric $-g_{S^2}\oplus g_{S^3}$, where the two factors carry their standard round metrics. The split group $G_{2,2}$ acts globally on this double covering by conformal transformations preserving the rolling distribution. Its action does not descend to the physical configuration space $S^2\times SO(3)$, although it induces the full exceptional algebra of local infinitesimal symmetries there. Further geometric interpretations and developments can be found in \cite{AnNurowski2014,BaezHuerta2014,BorHernandezLamoneda2023}.

Much of the preceding literature concerns the rank-two distribution $\mathcal D_2$, its intrinsic geometry and symmetries, and the geometry of its integral curves, which represent rolling motions without slipping or twisting. The first derived distribution $\mathcal D_3=\mathcal D_2+[\mathcal D_2,\mathcal D_2]$ has an equally natural kinematic interpretation: its integral curves describe rolling motions without slipping, with twisting allowed. The relation between these two classes is reflected directly in the associated conformal geometry. Indeed, the restriction of any representative of the conformal class to $\mathcal D_3$ is positive semidefinite of rank one, with radical precisely $\mathcal D_2$. Consequently, twist-free motions are null curves tangent to $\mathcal D_2$, whereas motions with nowhere-vanishing twist are spacelike curves tangent to $\mathcal D_3$ and transverse to $\mathcal D_2$. The differential-invariant theory of curves in $G_2$ flag varieties developed by Kruglikov and Llabr\'es \cite{KruglikovLlabres2022} encompasses spacelike curves tangent to $\mathcal D_3$ and describes their invariant structure at the level of jets. The present paper investigates the geometry and kinematics of these curves by the method of moving frames \cite{Cartan1935,Chern1985,Clelland2017,Griffiths1974,JensenMussoNicolodi2016} and gives a geometric interpretation of their differential invariants. Special attention is devoted to periodic homogeneous rolling motions with twist and to the relationship between their isoresonant deformations and Lawson minimal tori and Klein bottles in $S^3$.

In Section 1, we first revisit the kinematic and geometric description of the exceptional rolling distribution presented in \cite{BorMontgomery2009}, adapting it to the study of rolling motions with twist. Starting from the classical no-slipping equations, we pass to the double covering $S^2\times S^3$ of the physical configuration space and identify the associated distributions $\mathcal D_2$ and $\mathcal D_3$ with their counterparts in the $G_{2,2}$-homogeneous model.

In Section 2, according to the osculating geometry of the curves and the vanishing and sign properties of certain invariant differentials (cf. \cite{Green1978,Jensen1977}), we distinguish six uniform geometric types: two generic types $\mathsf T_g^\pm$, two exceptional types $\mathsf T_e^\pm$, a degenerate type $\mathsf T_d$, and a conic type $\mathsf T_c$. Curves of conic type are locally equivalent to arcs of a periodic homogeneous model whose full ambient $G_{2,2}$-symmetry group is six-dimensional, whereas curves of degenerate type are globally equivalent to arcs of a homogeneous model whose full ambient symmetry group is three-dimensional. Neither type admits nonconstant local scalar differential invariants.

For the remaining four types, we apply the moving-frame method to construct adapted frame reductions and the corresponding differential invariants. For the generic types $\mathsf T_g^\pm$, the reduction process yields a unique canonical frame, a distinguished positive differential $\eta_\gamma$ called the \emph{infinitesimal strain}, and two fundamental scalar differential invariants, the curvature $\kappa_\gamma$ and the torsion $\tau_\gamma$. The infinitesimal strain determines a natural parameter. For the exceptional types $\mathsf T_e^\pm$, a residual one-dimensional gauge freedom remains, but the construction still determines the infinitesimal strain $\eta_\gamma$ and a single fundamental scalar differential invariant, the exceptional curvature $\upsilon_\gamma$.

The resulting Frenet-type equations yield complete local congruence criteria and reduce the reconstruction of a curve from its prescribed infinitesimal strain and scalar differential invariants to the integration of a linear system of ordinary differential equations.

We give a geometric interpretation of the infinitesimal strain in terms of contact with an intrinsically associated osculating degenerate curve. The contact is exactly of order three for generic types and four for exceptional types. In both cases, the infinitesimal strain is recovered from the scalar coefficient of the first nonvanishing contact defect relative to a distinguished normal section.

We also associate intrinsic projective structures with rolling-ball motions. For curves of generic type, torsion measures the discrepancy between the projective structure induced by the infinitesimal strain and the projective structure of the first kind, while curvature, up to a sign determined by the helicity, measures the discrepancy between the projective structure of the second kind and their affine midpoint. For curves of exceptional type, the exceptional curvature is, up to a factor $1/5$, the logarithmic derivative, with respect to the natural parameter, of a canonical area form on the fixed isotropic plane associated with the curve.

In Section 3, we characterize homogeneity for complete rolling-ball motions with twist of uniform geometric type in terms of the constancy of their scalar differential invariants and investigate the periodicity of homogeneous motions. The complete conic motions are periodic, whereas the degenerate homogeneous motions are not. Among the exceptional homogeneous motions, there is, up to $G_{2,2}$-congruence, exactly one periodic model, which is of type $\mathsf T_e^-$ and has identically vanishing exceptional curvature. For homogeneous motions of generic type, periodicity requires the infinitesimal generator to be elliptic, that is, semisimple with purely imaginary spectrum. For each helicity $\varepsilon\in\{-1,1\}$, this spectral condition defines an elliptic domain $\Omega_\varepsilon$ in the curvature plane $(\kappa,\tau)$, consisting of two connected components $\Omega_\varepsilon^\uparrow$ and $\Omega_\varepsilon^\downarrow$. In the elliptic regime, periodicity is characterized by the rational resonance condition $\alpha/\beta=m/n$, where $\alpha,\beta$ are the geometric frequencies of the motion. The relatively prime integers $m,n$ are called the \emph{characteristic numbers} of the motion and satisfy $m\neq0$, $n>|m|$, and $2m+n\neq0$. In a suitable symmetric configuration, the contact curve is a spherical circle, while the positive spherical component $\gamma_+$, namely the projection of the motion onto $S^3$, traces a torus knot of type $(m,n)$ on a Clifford torus in $S^3$. The double covering of the physical configuration space distinguishes two types of periodic physical motions, called \emph{spin-1} and \emph{spin-1/2}, according to whether their lifts close after one or two traversals of the physical period. This description provides the starting point for the study of isoresonant deformations of periodic homogeneous rolling-ball motions and their relationship with Lawson's minimal tori and Klein bottles in $S^3$ \cite{Lawson1970}.

In Section 4, we show that every pair of characteristic numbers $(m,n)$ admissible for an elliptic component $\Omega_\varepsilon^\nu$ is realized by a one-parameter family of periodic homogeneous rolling-ball motions. The corresponding curve $\Sigma_{\varepsilon,m/n}^\nu$ in the curvature plane $(\kappa,\tau)$ is called a \emph{resonance locus}. Its points parametrize the $G_{2,2}$-congruence classes of naturally parametrized periodic homogeneous rolling-ball motions with the prescribed characteristic numbers. The corresponding one-parameter families of motions in symmetric configuration are called \emph{isoresonant deformations}. Every resonance locus is an unbounded, real-analytic embedded curve.

For each resonance locus $\Sigma_{\varepsilon,m/n}^\nu$, we prove that, after normalizing the least periods of the lifted motions to $2\pi$, the positive spherical component of the corresponding isoresonant deformation defines a real-analytic embedding $S^1\times\Sigma_{\varepsilon,m/n}^\nu\to S^3$. These embeddings reveal a rather unexpected connection with Lawson's minimal tori and Klein bottles $\tau_{m,n}$ in the round three-sphere \cite{Lawson1970}. The image of each embedding is an open minimal cylinder $\mathfrak c^\nu_{\varepsilon,m/n}$, referred to as the \emph{effective Lawson cylinder}, lying in the standard cylinder $\mathfrak c_{m/n}$ of the associated Lawson surface. Moreover, each isoresonant deformation is realized as the graph of a real-analytic map from its effective Lawson cylinder into $S^2$, explicitly determined by the characteristic numbers and the elliptic component. The distinction between spin-1 and spin-1/2 periodic physical motions in symmetric configuration is reflected in the topology of the associated Lawson immersions: their domains are Klein bottles and tori, respectively.

For the resonance loci $\Sigma^\downarrow_{+,m/n}$ and $\Sigma^\uparrow_{-,m/n}$, the effective cylinder coincides with $\mathfrak c_{m/n}$. For $-1/2<m/n<0$, the two complementary resonance loci $\Sigma^\uparrow_{+,m/n}$ and $\Sigma^\downarrow_{-,m/n}$ give rise to proper open subcylinders of $\mathfrak c_{m/n}$, separated by a torus knot.

In this case, we define a geometric \emph{flip-gluing} $\widehat\Sigma_{m/n}$ of $\Sigma^\uparrow_{+,m/n}$ and $\Sigma^\downarrow_{-,m/n}$ by reflecting the latter across the $\kappa$-axis and adjoining the common limiting point of the resulting curves, $(-3/2,1)$. This yields a real-analytic embedded curve. The corresponding flip-gluing of the motions is obtained by applying the involution $\mathcal F(\mathtt P,\mathtt p)=(-\mathtt P,\mathtt p)$ to the isoresonant deformation associated with $\Sigma^\uparrow_{+,m/n}$ and joining it to the complementary deformation. We obtain a real-analytic embedding $\widehat\gamma_{m,n}:S^1\times\widehat\Sigma_{m/n}\to S^2\times S^3$, whose image is a real-analytic graph over the entire standard Lawson cylinder $\mathfrak c_{m/n}$. Away from the joining point, the motions are regular, periodic, spacelike, and tangent to $\mathcal D_3$. At the joining point, the family passes through a regular periodic null motion tangent to $\mathcal D_2$, whose positive spherical component is the torus knot separating the two effective Lawson cylinders.

Finally, we derive uniform kinematic formulas for the full-cylinder isoresonant deformations and the flip-glued families. Using the Hopf angle as a common deformation parameter, we classify the kinematic regimes of these families in terms of the characteristic ratio, describing the evolution of the contact circles and normalized twist. In particular, we show that the normalized twist changes sign as the flip-glued families pass through the intermediate motion without twist.

We conclude by outlining further developments concerning the total strain variational problem, its Hamiltonian formulation, and its relations with algebraic complete integrability and noncommutative contact integrability.

The article is accompanied by supplementary material \cite{MussoZenodo2026}, available on Zenodo, including a Mathematica notebook with interactive geometric visualizations, animations of rolling-ball motions and isoresonant deformations, explanatory notes, and the corresponding computational scripts. A PDF version of the notebook and separate video files in MP4 format are also provided. The supplementary material is intended to complement the theoretical results of the article, facilitate their geometric interpretation, and ensure the reproducibility of the computational illustrations. All figures and animations were generated using Wolfram Mathematica.

\medskip

\section*{1.1. The kinematic model}

Consider two spheres of radii $3$ and $1$. The larger sphere is fixed, while the smaller sphere moves on its exterior surface, with slipping and twisting initially allowed. The radius ratio $3:1$ is distinguished by the exceptional symmetry properties of the associated no-slip, no-twist distribution (see \cite{Agrachev2007,BaezHuerta2014}). The brief kinematic description that follows is based on Bor and Montgomery \cite{BorMontgomery2009}, with the formulation extended to allow twist.

Let $\mathbb H$ denote the algebra of Hamilton quaternions, with standard imaginary units $\mathrm i,\mathrm j,\mathrm k$ satisfying $\mathrm i^2=\mathrm j^2=\mathrm k^2=\mathrm i\mathrm j\mathrm k=-1$. We identify $\mathbb R^4$ with $\mathbb H$, equipped with its standard Euclidean scalar product, and $\mathbb R^3$ with the space $\operatorname{Im}\mathbb H$ of purely imaginary quaternions, spanned by $\mathrm i,\mathrm j,\mathrm k$. Under these identifications, the unit spheres are realized as
\[
S^3=\{\mathtt q\in\mathbb H:|\mathtt q|=1\},\qquad
S^2=\{\mathtt P\in\operatorname{Im}\mathbb H:|\mathtt P|=1\}.
\]
Throughout, we use typewriter lowercase letters for quaternions, including elements of $\operatorname{Im}\mathbb H$, with the exception of the contact point $\mathtt P$.

We place the centre of the fixed sphere at the origin and identify $\mathfrak{so}(3)$ with $\operatorname{Im}\mathbb H$ via the correspondence $\mathtt u\mapsto\boldsymbol u$, where $\boldsymbol u(\mathtt v)=\mathtt u\times\mathtt v$.

A configuration of the system is represented by a pair $(\mathtt P,\mathbf R)\in S^2\times SO(3)$, where $\mathtt P$ is the outward unit normal to the fixed sphere at the contact point, oriented towards the centre of the moving sphere, and $\mathbf R=(\mathtt r_1,\mathtt r_2,\mathtt r_3)$ is a positively oriented orthonormal frame attached to the moving sphere, whose vectors are expressed in the standard orthonormal basis $(\mathrm i,\mathrm j,\mathrm k)$ of $\operatorname{Im}\mathbb H$. Thus, the physical configuration manifold is
\[
M_*=S^2\times SO(3).
\]

Let $t\longmapsto(\mathtt P(t),\mathbf R(t))$ be a smooth motion of the system, and let $\mathtt\omega(t)\in\operatorname{Im}\mathbb H$ denote the spatial angular velocity of the moving sphere, defined by $\mathbf R'=\boldsymbol\omega\mathbf R$.

The angular velocity admits an orthogonal decomposition $\mathtt\omega=\mathtt\omega_T+\mathtt\omega_N$ into its tangential and normal components at the contact point, where $\mathtt\omega_T=\mathtt\omega-\langle\mathtt\omega,\mathtt P\rangle\mathtt P\in T_{\mathtt P}S^2$ and $\mathtt\omega_N=\langle\mathtt\omega,\mathtt P\rangle\mathtt P\in N_{\mathtt P}S^2$.

\needspace{7\baselineskip}
The normal component $\mathtt\omega_N$ describes the instantaneous spinning of the moving sphere about the common normal at the point of contact. Such spinning produces no tangential velocity at the contact point and is therefore compatible with the no-slipping condition. The \emph{twist} of the motion is the signed component of the angular velocity along the common normal, defined by
\begin{equation}\tag{1.1}
\chi=\langle\mathtt\omega,\mathtt P\rangle.
\end{equation}

The centre of the moving sphere is at $4\mathtt P$, while the physical point of contact is at $3\mathtt P$. Consequently, the velocity of the material point of the moving sphere instantaneously in contact with the fixed sphere is $\mathtt\sigma=4\mathtt P'-\mathtt\omega\times\mathtt P\in T_{\mathtt P}S^2$. We call $\mathtt\sigma$ the \emph{slipping velocity}. Since the fixed sphere is at rest, the motion has no slipping precisely when $\mathtt\sigma=0$. Taking the cross product with $\mathtt P$ and using (1.1), the no-slipping condition can be written in the equivalent forms
\begin{equation}\tag{1.2}\label{eq:no-slipping}
\maxsizebox{0.96\linewidth}{!}{$\displaystyle
\mathtt\sigma=0\quad\Longleftrightarrow\quad 4\mathtt P'=\mathtt\omega\times\mathtt P\quad\Longleftrightarrow\quad\mathtt\omega=4\mathtt P\times\mathtt P'+\chi\mathtt P.
$}
\end{equation}
Thus, for motions without slipping, $\mathtt\omega_T=4\mathtt P\times\mathtt P'$ is the \emph{rolling component} of the angular velocity.

\medskip
\noindent\numberedhead{Definition} A smooth motion $t\mapsto(\mathtt P(t),\mathbf R(t))$ is called a \emph{rolling-ball motion} if it satisfies the no-slipping condition $\mathtt\sigma=0$. A rolling-ball motion is said to be \emph{without twist} if $\mathtt\omega_N=0$, \emph{with twist} if $|\mathtt\omega_N|>0$, and \emph{without rolling} if $\mathtt\omega_T=0$. These conditions are understood to hold for every $t$ in the domain of the motion. Henceforth, we consider exclusively rolling-ball motions.

Two animations illustrating, respectively, rolling-ball motions without twist and with twist are available in \cite{MussoZenodo2026}.

The no-slipping condition, with twisting allowed, defines a rank-three distribution $\mathscr D_3^*$ on $M_*$. Explicitly, for every $(\mathtt P,\mathbf R)\in M_*$,
\[
\maxsizebox{0.98\linewidth}{!}{$\displaystyle
\mathscr D_3^*|_{(\mathtt P,\mathbf R)}
=\bigl\{(\mathtt v,\boldsymbol\omega\mathbf R):\mathtt v\in T_{\mathtt P}S^2,\ \mathtt\omega=4\mathtt P\times\mathtt v+\chi\mathtt P,\ \chi\in\mathbb R\bigr\}
\subset T_{(\mathtt P,\mathbf R)}M_*.
$}
\]

Imposing the additional no-twisting condition $\chi=0$ defines a rank-two distribution $\mathscr D_2^*$, given by
\[
\maxsizebox{0.98\linewidth}{!}{$\displaystyle
\mathscr D_2^*|_{(\mathtt P,\mathbf R)}
=\bigl\{(\mathtt v,\boldsymbol\omega\mathbf R):\mathtt v\in T_{\mathtt P}S^2,\ \mathtt\omega=4\mathtt P\times\mathtt v\bigr\}
\subset\mathscr D_3^*|_{(\mathtt P,\mathbf R)}\subset T_{(\mathtt P,\mathbf R)}M_*.
$}
\]

The rank-two distribution $\mathscr D_2^*$ has growth vector $(2,3,5)$. More precisely, its derived flag is
\[
\mathscr D_2^*\subset
\mathscr D_3^*=\mathscr D_2^*+[\mathscr D_2^*,\mathscr D_2^*]
\subset[\mathscr D_3^*,\mathscr D_3^*]=TM_*,
\]
with respective ranks $2,3,5$, where brackets denote the distributions generated by Lie brackets of local sections.

Thus, smooth curves in $M_*$ tangent to $\mathscr D_2^*$ describe rolling-ball motions without twist, whereas smooth curves tangent to $\mathscr D_3^*$ describe rolling-ball motions with twisting allowed. In particular, a smooth curve tangent to $\mathscr D_3^*$ and nowhere tangent to $\mathscr D_2^*$ describes a rolling-ball motion with twist.

We now lift the kinematic model from the physical configuration manifold $M_*$ to its double covering $M=S^2\times S^3$. This allows us to describe rolling-ball motions and the associated distributions in quaternionic terms.

The unit quaternions $S^3$ form the Lie group $\operatorname{Sp}(1)$, isomorphic to $SU(2)$. Its Lie algebra is naturally identified with $\operatorname{Im}\mathbb H$. The standard double covering of $SO(3)$ (see \cite{Penrose2004}) is the Lie group homomorphism $\pi:\mathtt q\in S^3\mapsto\pi(\mathtt q)\in SO(3)$, defined by $\pi(\mathtt q)(\mathtt v)=\mathtt q\mathtt v\mathtt q^{-1}$ for $\mathtt v\in\operatorname{Im}\mathbb H$. Its kernel is $\{1,-1\}$. Accordingly, the double covering of the physical configuration manifold is
\[
\widehat\pi:(\mathtt P,\mathtt q)\in M=S^2\times S^3
\longmapsto(\mathtt P,\pi(\mathtt q))\in M_*.
\]

The distributions $\mathscr D_3^*$ and $\mathscr D_2^*$ lift to rank-three and rank-two distributions $\mathscr D_3$ and $\mathscr D_2$ on $M$, respectively. Since $\widehat\pi$ is a local diffeomorphism, $\mathscr D_2$ also has growth vector $(2,3,5)$, and $\mathscr D_3=\mathscr D_2+[\mathscr D_2,\mathscr D_2]$. The differential of $\pi$ at the identity is $d\pi_1(\mathtt u)=2\boldsymbol u$. Hence, if $\mathbf R(t)=\pi(\mathtt q(t))$, the angular velocity equation lifts to $\mathtt q'=\mathtt\omega\mathtt q/2$.

For imaginary quaternions, we use the standard convention $\mathtt u\mathtt v=-\langle\mathtt u,\mathtt v\rangle+\mathtt u\times\mathtt v$. Since $\mathtt P$ has unit norm and $\mathtt v=\mathtt P'$ is orthogonal to $\mathtt P$, we have $\mathtt P\mathtt v=-\mathtt v\mathtt P=\mathtt P\times\mathtt v$. Consequently, the no-slipping equation \eqref{eq:no-slipping} takes the quaternionic form
\begin{equation}\tag{1.3}\label{eq:quaternionic-no-slipping}
\mathtt q'=\left(2\mathtt P\mathtt v+(\chi/2)\mathtt P\right)\mathtt q,
\qquad\mathtt v=\mathtt P'.
\end{equation}

Every physical rolling-ball motion can be obtained by projecting under $\widehat\pi$ a curve in $M$ tangent to the corresponding lifted distribution. Henceforth, we shall represent rolling-ball motions by such curves in $M$.

\medskip
\noindent\numberedhead{Definition} In view of \eqref{eq:quaternionic-no-slipping}, the lifted \emph{rolling distributions} $\mathscr D_3$ and $\mathscr D_2$ on $M=S^2\times S^3$, corresponding respectively to arbitrary twist and vanishing twist, are given by
\begin{equation}\tag{1.4}\label{eq:lifted-rolling-distributions}
\mathscr D_3|_{(\mathtt P,\mathtt q)}
=\{(\mathtt v,(2\mathtt P\mathtt v+(\chi/2)\mathtt P)\mathtt q):\mathtt v\in T_{\mathtt P}S^2,\chi\in\mathbb R\},\;
\mathscr D_2|_{(\mathtt P,\mathtt q)}
=\{(\mathtt v,2\mathtt P\mathtt v\mathtt q):\mathtt v\in T_{\mathtt P}S^2\}.
\end{equation}

For the geometry of rank-two distributions with growth vector $(2,3,5)$ and their realization in the rolling-ball model, see \cite{BorMontgomery2009,Cartan1910,Nurowski2005}.

\medskip
\section*{1.2. The automorphism group and homogeneous model of the rolling-ball distribution}

We now turn to the symmetries of the lifted rolling-ball model introduced in Sec.~1.1. Throughout the sequel, the no-slipping condition is understood, with twist allowed.

\noindent\numberedhead{Definition} An \emph{automorphism} of the rolling-ball distribution is a diffeomorphism $\Phi:M\to M$ such that $d\Phi_x(\mathscr D_2(x))=\mathscr D_2(\Phi(x))$, for every $x\in M$. Since $\mathscr D_3$ is the first derived distribution of $\mathscr D_2$, and $\mathscr D_2$ can be recovered intrinsically from $\mathscr D_3$ \cite{McMillan2024}, the two distributions have the same automorphism group.

\medskip
\noindent\textbf{Remark.} By the classical theory of Cartan \cite{Cartan1910}, the infinitesimal symmetry algebra of a rank-two distribution with growth vector $(2,3,5)$ has dimension at most $14$, with the maximal case corresponding to the split real form $\mathfrak g_{2,2}$ of the exceptional simple Lie algebra of type $G_2$. For the rolling-ball distribution with radius ratio $3:1$, Bor and Montgomery \cite{BorMontgomery2009} construct an effective global action of the connected $14$-dimensional Lie group $G_{2,2}$ on $M$, preserving $\mathscr D_2$. By Cartan's dimension bound, this action realizes the full algebra of local infinitesimal symmetries.

The transformations of these rolling motions under $G_{2,2}$ are also illustrated in \cite{MussoZenodo2026}.

We now introduce a homogeneous model of the lifted rolling-ball configuration manifold $M$, adapted to the action of $G_{2,2}$.

Let $\boldsymbol E=(\mathrm E_1,\ldots,\mathrm E_7)$ be the standard basis of $\mathbb R^7$, and let $\boldsymbol E^*=(\mathrm E^1,\ldots,\mathrm E^7)$ denote its dual basis. Consider the alternating $3$-form
\[
\varphi=\mathrm E^{127}+\frac14\mathrm E^{156}+\mathrm E^{236}+\mathrm E^{245}+8\mathrm E^{347},
\]
where $\mathrm E^{ijk}=\mathrm E^i\wedge\mathrm E^j\wedge\mathrm E^k$. This $3$-form determines a nondegenerate symmetric bilinear form $\langle\, ,\,\rangle$ of signature $(3,4)$, defined by
\[
(\iota_{\mathrm X}\varphi)\wedge
(\iota_{\mathrm Y}\varphi)\wedge\varphi
=6\langle\mathrm X,\mathrm Y\rangle\,
\mathrm E^1\wedge\cdots\wedge\mathrm E^7.
\]

Let $\mathbf E_{ij}$ denote the elementary $7\times7$ matrix whose only nonzero entry is $1$ in position $(i,j)$.\footnote{Throughout the paper, we use the elementary matrices $\mathbf E_{ij}$ to express explicitly elements of $\operatorname{Mat}_{7\times7}(\mathbb R)$.} The Gram matrix of this bilinear form with respect to $\boldsymbol E$ is
\[
\mathbf G=\mathbf E_{17}+\mathbf E_{71}+\mathbf E_{22}+\mathbf E_{36}+\mathbf E_{63}+\mathbf E_{45}+\mathbf E_{54}.
\]
Henceforth, we denote by $\mathbb R^{3,4}$ the vector space $\mathbb R^7$ endowed with this scalar product. The $3$-form $\varphi$ and the scalar product determine the vector cross product $\times_\varphi$ on $\mathbb R^{3,4}$ (see \cite{Gray1969} for the general definition of vector cross products), defined by
\begin{equation}\tag{1.5}\label{eq:vector-cross-product}
\langle\mathrm U\times_\varphi\mathrm V,\mathrm W\rangle
=\varphi(\mathrm U,\mathrm V,\mathrm W).
\end{equation}

Let $\mathcal N=\{\mathrm X\in\mathbb R^{3,4}\setminus\{0\}:\langle\mathrm X,\mathrm X\rangle=0\}$ be the punctured null cone. We consider the five-dimensional manifold of positive null rays
\[
\mathcal Q=\mathcal N/\mathbb R_{>0},\qquad
[\mathrm X]=\{\rho\mathrm X:\rho>0\}.
\]
For a chosen representative $\mathrm X$ of a positive null ray, tangent vectors at $[\mathrm X]$ can be represented by elements of $\mathrm X^\perp/\mathbb R\mathrm X$.

The scalar product induces the \emph{standard conformally flat structure} of signature $(2,3)$ on $\mathcal Q$ (see \cite{Nurowski2005}). Indeed, if $U\subset\mathcal Q$ is open and $\mathrm X:U\to\mathcal N$ is a smooth local section of the natural projection $\mathcal N\to\mathcal Q$, then $g_{\mathrm X}=\langle d\mathrm X,d\mathrm X\rangle$ defines a metric on $U$. Replacing $\mathrm X$ by $\rho\mathrm X$, where $\rho:U\to\mathbb R_{>0}$ is smooth, gives $g_{\rho\mathrm X}=\rho^2g_{\mathrm X}$.

We now identify the null-ray model $\mathcal Q$ with the quaternionic rolling-ball configuration manifold $M=S^2\times S^3$ introduced in Sec.~1.1. To this end, it is convenient to introduce pseudo-orthonormal $G_{2,2}$-frames.

\medskip
\noindent\numberedhead{Definition}\label{def:pseudo-orthonormal-frame} A basis $\boldsymbol B=(\mathrm B_1,\ldots,\mathrm B_7)$ of $\mathbb R^{3,4}$, with dual coframe $(\mathrm B^1,\ldots,\mathrm B^7)$, is called a \emph{pseudo-orthonormal $G_{2,2}$-frame} if
\[
\varphi
=-\mathrm B^{123}-\mathrm B^{145}-\mathrm B^{167}
-\mathrm B^{247}-\mathrm B^{256}
+\mathrm B^{346}-\mathrm B^{357},
\]
where $\mathrm B^{ijk}=\mathrm B^i\wedge\mathrm B^j\wedge\mathrm B^k$. Every such frame is positively oriented, and the Gram matrix of the scalar product with respect to $\boldsymbol B$ is $\widehat{\mathbf G}=\operatorname{diag}(-I_3,I_4)$. Consider the basis $\boldsymbol P=\boldsymbol E\cdot\mathbf C_{WP}$, where the transition matrix $\mathbf C_{WP}$ is given by
\[
\begin{aligned}
\mathbf C_{WP}
={}&4(\mathbf E_{11}+\mathbf E_{14})
+\frac18(\mathbf E_{74}-\mathbf E_{71})
+\mathbf E_{25}\\
&+\frac1{\sqrt2}\bigl(
\mathbf E_{32}-\mathbf E_{62}
+\mathbf E_{43}-\mathbf E_{53}
+\mathbf E_{36}+\mathbf E_{66}
+\mathbf E_{47}+\mathbf E_{57}
\bigr).
\end{aligned}
\]
A direct computation shows that $\boldsymbol P$ is a pseudo-orthonormal $G_{2,2}$-frame, which we call the \emph{standard pseudo-orthonormal $G_{2,2}$-frame}.

With respect to $\boldsymbol P$, every positive null ray $[\mathrm X]\in\mathcal Q$ has a unique spherically normalized representative $\mathrm X=x^j\mathrm P_j$, characterized by $(x^1)^2+(x^2)^2+(x^3)^2=1$ and \mbox{$(x^4)^2+(x^5)^2+(x^6)^2+(x^7)^2=1$}. Setting $\mathrm X_-=(x^1,x^2,x^3)$ and $\mathrm X_+=(x^4,x^5,x^6,x^7)$, we obtain the diffeomorphism $[\mathrm X]\in\mathcal Q\longmapsto(\mathrm X_-,\mathrm X_+)\in S^2\times S^3$. Under this identification, the spherically normalized null lift induces the metric $g=\langle d\mathrm X,d\mathrm X\rangle=-g_{S^2}\oplus g_{S^3}$, where $g_{S^2}$ and $g_{S^3}$ are the standard round metrics. Define the unit quaternions $\mathtt P=x^1\mathrm i+x^2\mathrm j+x^3\mathrm k$ and $\mathtt p=x^4+x^5\mathrm i+x^7\mathrm j-x^6\mathrm k$. The identification $\Theta_{\boldsymbol P}:\mathcal Q\to M$, defined relative to the standard pseudo-orthonormal $G_{2,2}$-frame $\boldsymbol P$, is given by $\Theta_{\boldsymbol P}([\mathrm X])=(\mathtt P,-\mathtt P\mathtt p)$.

\medskip
\noindent\numberedhead{Definition} The \emph{rolling distributions} $\mathcal D_2$ and $\mathcal D_3$ on $\mathcal Q$ are defined by
\[
\mathcal D_2([\mathrm X])
=\{\mathrm Y\bmod\mathbb R\mathrm X:\mathrm Y\in\mathrm X^\perp,\mathrm X\times_\varphi\mathrm Y=0\},\;
\mathcal D_3([\mathrm X])
=\{\mathrm Y\bmod\mathbb R\mathrm X:\mathrm Y\in\mathrm X^\perp,\mathrm X\times_\varphi\mathrm Y\in\mathbb R\mathrm X\}.
\]
These definitions are independent of the representative $\mathrm X$ of the positive null ray. In the quaternionic coordinates induced by $\Theta_{\boldsymbol P}$, the conditions $\mathrm X\times_\varphi\mathrm Y\in\mathbb R\mathrm X$ and $\mathrm X\times_\varphi\mathrm Y=0$ become, respectively, $\mathtt p'\mathtt p^{-1}-\mathtt P'\mathtt P\in\mathbb R\mathtt P$ and $\mathtt p'\mathtt p^{-1}=\mathtt P'\mathtt P$. Comparing with \eqref{eq:lifted-rolling-distributions}, we obtain $d\Theta_{\boldsymbol P}(\mathcal D_j)=\mathscr D_j$, $j=2,3$.

\medskip
\noindent\textbf{Remark.} Since $\mathcal D_2$ and $\mathcal D_3$ are identified with the lifted rolling distributions through $\Theta_{\boldsymbol P}$, they inherit their ranks and derived-flag structure. In particular, $\mathcal D_2$ has growth vector $(2,3,5)$. Moreover, $\mathcal D_2$ is totally isotropic, and the restriction of the conformal metric to $\mathcal D_3$ is positive semidefinite of rank one, with radical $\mathcal D_2$. Thus, their respective degenerate signatures are $(0,0)$ and $(+,0,0)$. Furthermore, $\mathcal D_2=\mathcal D_3^\perp\subset\mathcal D_3=\mathcal D_2^\perp\subset T\mathcal Q$. The conformal structure induced by the ambient scalar product coincides with the canonical Nurowski conformal structure associated with $\mathcal D_2$ \cite{Nurowski2005}.

Composing $\Theta_{\boldsymbol P}$ with the double covering $\widehat\pi:M\to M_*$ introduced in Sec.~1.1, we obtain the physical \emph{reconstruction map}
\begin{equation}\tag{1.6}\label{eq:kinematic-reconstruction}
\mathcal R:\mathcal Q\longrightarrow M_*,
\qquad
\mathcal R([\mathrm X])
=(\widehat\pi\circ\Theta_{\boldsymbol P})([\mathrm X])
=\bigl(\mathtt P,\pi(-\mathtt P\mathtt p)\bigr).
\end{equation}
By construction, the reconstruction map identifies the distributions on $\mathcal Q$ with the corresponding physical rolling distributions on $M_*$, namely $d\mathcal R(\mathcal D_2)=\mathscr D_2^*$ and $d\mathcal R(\mathcal D_3)=\mathscr D_3^*$.

We now consider the action of the automorphism group on the homogeneous model. By their construction, the rolling distributions are preserved by every linear transformation of $\mathbb R^{3,4}$ preserving $\varphi$. The stabilizer of $\varphi$,
\[
G_{2,2}=\{\mathbf A\in\mathrm{GL}(7,\mathbb R):\mathbf A^*\varphi=\varphi\},
\]
is a connected, $14$-dimensional matrix Lie group realizing the split real form of $G_2$ (see, for instance, \cite{BaezHuerta2014,BorMontgomery2009}). Its Lie algebra is
\[
\mathfrak g_{2,2}
=\left\{\mathbf X\in\operatorname{End}(\mathbb R^{3,4}):
\mathfrak S_{i,j,k}\,
\varphi(\mathbf X\mathrm U_i,\mathrm U_j,\mathrm U_k)=0,\quad
\forall\,\mathrm U_1,\mathrm U_2,\mathrm U_3\in\mathbb R^{3,4}\right\},
\]
where $\mathfrak S_{i,j,k}$ denotes cyclic summation over the three cyclic permutations of $(1,2,3)$. Since the scalar product and the vector cross product are determined by $\varphi$, the group $G_{2,2}$ acts by linear isometries on $\mathbb R^{3,4}$, preserving the cross product. Consequently, it acts on $\mathcal Q$ by conformal transformations $\mathbf A\cdot[\mathrm X]=[\mathbf A\mathrm X]$. The action of $G_{2,2}$ on $\mathcal Q$ is transitive. Let
\[
P_+=\{\mathbf A\in G_{2,2}:\mathbf A\mathrm E_1=\rho\mathrm E_1,\ \rho>0\}
\]
be the nine-dimensional connected maximal parabolic subgroup stabilizing the positive null ray $[\mathrm E_1]$. Then $\mathcal Q\simeq G_{2,2}/P_+$, and the map $\pi_{\mathcal Q}:\mathbf A\in G_{2,2}\longmapsto[\mathrm A_1]\in\mathcal Q$ is a principal $P_+$-bundle.

\medskip
\noindent\numberedhead{Remark}\label{rem:flip} The exceptional symmetry at the radius ratio $3:1$ was established in the framework of rolling distributions developed by Bryant and Hsu \cite{BryantHsu1993} and subsequently studied by Bor and Montgomery \cite{BorMontgomery2009}. Let $\mathcal F:\mathbb R^{3,4}\to\mathbb R^{3,4}$ be the linear isometry whose matrix in the standard pseudo-orthonormal $G_{2,2}$-frame $\boldsymbol P$ is $\operatorname{diag}(-I_3,I_4)$. In the normalized null-ray coordinates $(\mathtt P,\mathtt p)$, it induces the \emph{flip} $(\mathtt P,\mathtt p)\mapsto(-\mathtt P,\mathtt p)$ on $\mathcal Q$. Although $\mathcal F^*\varphi=-\varphi$, this involution preserves both rolling distributions and reverses the orientation of $\mathcal Q$. To determine the full automorphism group, let $\Phi\in\operatorname{Aut}(\mathcal Q,\mathcal D_2)$. The automorphism induced by $\Phi$ on the infinitesimal symmetry algebra $\mathfrak g_{2,2}$ is inner (see \cite[Corollary~2.15]{Gundogan2010}). Consequently, after composition with a suitable element of $G_{2,2}$, the automorphism $\Phi$ becomes $G_{2,2}$-equivariant. Since $\mathcal Q\simeq G_{2,2}/P_+$, the group of $G_{2,2}$-equivariant automorphisms of $\mathcal Q$ is naturally isomorphic to $N_{G_{2,2}}(P_+)/P_+$. Let $P$ denote the stabilizer in $G_{2,2}$ of the unoriented null line $\mathbb R\mathrm E_1$. Since $P_+$ is a normal subgroup of $P$ of index two, and $P$ is the normalizer of their common parabolic Lie algebra, we obtain $N_{G_{2,2}}(P_+)=P$. Thus, the group of equivariant automorphisms is $P/P_+\simeq\mathbb Z_2$, represented by the identity and the antipodal involution $\iota([\mathrm X])=[-\mathrm X]$. On the other hand, $\mathcal F^*\varphi=-\varphi$ implies $-\mathcal F\in G_{2,2}$, and $\mathcal F=\iota\circ(-\mathcal F)$ on $\mathcal Q$. Hence, the flip represents the nontrivial coset, and the full automorphism group has exactly two connected components, $\widehat G_{2,2}:=\operatorname{Aut}(\mathcal Q,\mathcal D_2)=G_{2,2}\sqcup\mathcal F G_{2,2}$.

\medskip
\noindent\textbf{Remark.} The action of $G_{2,2}$ on $\mathcal Q$ does not descend to a global action on the physical configuration space $M_*$. Nevertheless, since the reconstruction map $\mathcal R:\mathcal Q\to M_*$ is a double covering that locally identifies the rolling distributions, the action of $G_{2,2}$ induces, through local inverse branches of $\mathcal R$, a pseudogroup of local automorphisms of the physical rolling distributions. Consequently, at every point of $M_*$, the Lie algebra of germs of infinitesimal symmetries of the physical rolling distribution is isomorphic to $\mathfrak g_{2,2}$ (cf.~\cite{BorMontgomery2009}).

We next introduce the Witt $G_{2,2}$-frames, which provide a convenient realization of $G_{2,2}$ for the moving-frame constructions developed in Sec.~2.2.

\medskip
\noindent\numberedhead{Definition} A basis $\boldsymbol A=(\mathrm A_1,\ldots,\mathrm A_7)$ of $\mathbb R^{3,4}$ is called a \emph{Witt $G_{2,2}$-frame} if the $3$-form $\varphi$ has the same expression in its dual basis $(\mathrm A^1,\ldots,\mathrm A^7)$ as in $(\mathrm E^1,\ldots,\mathrm E^7)$. Since the scalar product is determined by $\varphi$, every Witt $G_{2,2}$-frame satisfies $\langle\mathrm A_i,\mathrm A_j\rangle=\mathbf G_{ij}$.

The map $\mathbf A\mapsto\boldsymbol A=(\mathrm A_1,\ldots,\mathrm A_7)$, where $\mathrm A_j=\mathbf A\mathrm E_j$, identifies $G_{2,2}$ with the manifold of all Witt $G_{2,2}$-frames. We call $\boldsymbol E$ the \emph{standard Witt $G_{2,2}$-frame}. Set $\mathbf C_{PW}=\mathbf C_{WP}^{-1}$. Then the maps $\boldsymbol A\mapsto\boldsymbol A\cdot\mathbf C_{WP}$ and $\boldsymbol B\mapsto\boldsymbol B\cdot\mathbf C_{PW}$ provide mutually inverse identifications between the spaces of Witt $G_{2,2}$-frames and pseudo-orthonormal $G_{2,2}$-frames.

For computational purposes, the distributions admit the following expressions in terms of Witt $G_{2,2}$-frames. At $[\mathrm A_1]\in\mathcal Q$, for any Witt $G_{2,2}$-frame $\boldsymbol A$ with first vector $\mathrm A_1$, we have
\[
\mathcal D_2([\mathrm A_1])=\operatorname{span}\{\mathrm A_3,\mathrm A_4\}\pmod{\mathbb R\mathrm A_1},\qquad
\mathcal D_3([\mathrm A_1])=\operatorname{span}\{\mathrm A_2,\mathrm A_3,\mathrm A_4\}\pmod{\mathbb R\mathrm A_1}.
\]

Regarding the Witt $G_{2,2}$-frame vectors as vector-valued functions on $G_{2,2}$, we have $d\mathrm A_j=\mathrm A_i\,\omega^i{}_j$, where the $\omega^i{}_j$ are left-invariant $1$-forms on $G_{2,2}$. The matrix-valued Maurer--Cartan form $\Omega=(\omega^i{}_j)=\mathbf A^{-1}d\mathbf A$ takes values in $\mathfrak g_{2,2}$ and has the explicit expression
\[
\Omega=
\begin{pmatrix}
\omega^1{}_1&\omega^1{}_2&\omega^1{}_3&\omega^1{}_4&\omega^1{}_5&\omega^1{}_6&0\\
\omega^2{}_1&0&8\omega^4{}_1&-8\omega^3{}_1&\frac14\omega^1{}_3&-\frac14\omega^1{}_4&-\omega^1{}_2\\
\omega^3{}_1&\frac14\omega^1{}_4&\omega^3{}_3&\omega^3{}_4&-\frac18\omega^1{}_2&0&-\omega^1{}_6\\
\omega^4{}_1&-\frac14\omega^1{}_3&\omega^4{}_3&\omega^1{}_1-\omega^3{}_3&0&\frac18\omega^1{}_2&-\omega^1{}_5\\
\omega^5{}_1&8\omega^3{}_1&-4\omega^2{}_1&0&\omega^3{}_3-\omega^1{}_1&-\omega^3{}_4&-\omega^1{}_4\\
\omega^6{}_1&-8\omega^4{}_1&0&4\omega^2{}_1&-\omega^4{}_3&-\omega^3{}_3&-\omega^1{}_3\\
0&-\omega^2{}_1&-\omega^6{}_1&-\omega^5{}_1&-\omega^4{}_1&-\omega^3{}_1&-\omega^1{}_1
\end{pmatrix}.
\]
Its fourteen independent components form a left-invariant coframe on $G_{2,2}$. Differentiating $d\mathrm A_j=\mathrm A_i\,\omega^i{}_j$ yields the Maurer--Cartan structure equations
\[
d\Omega+\Omega\wedge\Omega=0.
\]
The inverse images of the rolling distributions under $d\pi_{\mathcal Q}$ are
\[
(d\pi_{\mathcal Q})^{-1}(\mathcal D_2)=\ker\{\omega^2{}_1,\omega^5{}_1,\omega^6{}_1\},\qquad
(d\pi_{\mathcal Q})^{-1}(\mathcal D_3)=\ker\{\omega^5{}_1,\omega^6{}_1\}.
\]

\medskip
\noindent\numberedhead{Definition} An immersed curve $\gamma:I\to\mathcal Q$ is called a \emph{rolling-ball motion without twist} if it is tangent to $\mathcal D_2$, that is, $\gamma'(t)\in\mathcal D_2(\gamma(t))$ for every $t\in I$. An immersed curve $\gamma:I\to\mathcal Q$ is called a \emph{rolling-ball motion with twist} if it is spacelike and tangent to $\mathcal D_3$, that is, $\gamma'(t)\in\mathcal D_3(\gamma(t))$ and $g(\gamma'(t),\gamma'(t))>0$ for every $t\in I$, where $g$ is any representative of the conformal class on $\mathcal Q$.

\medskip
\noindent\textbf{Remark.} In the quaternionic coordinates associated with the standard pseudo-orthonormal $G_{2,2}$-frame $\boldsymbol P$, where $\mathtt q=-\mathtt P\mathtt p$, the kinematic equation \eqref{eq:quaternionic-no-slipping} takes the equivalent form
\begin{equation}\tag{1.7}\label{eq:rolling-quaternionic-tangency}
\mathtt p'\mathtt p^{-1}
=\mathtt P'\mathtt P+\lambda\mathtt P,
\qquad
\lambda=\chi/2.
\end{equation}
Consequently, a curve $(\mathtt P,\mathtt p)$ is tangent to $\mathcal D_3$ if and only if this identity holds for some real-valued function $\lambda$. For the normalized conformal metric, we have $g(\gamma',\gamma')=\lambda^2=\chi^2/4$. Moreover, its spherically normalized null lift $\Gamma$ satisfies $\Gamma\times_\varphi\Gamma'=\lambda\Gamma$. Indeed, denoting by $\Gamma_-$ the negative component of $\Gamma$, the expression of $\varphi$ in Definition~\ref{def:pseudo-orthonormal-frame} and (1.7) give $\varphi(\Gamma,\Gamma',\Gamma_-)=-\langle\mathtt p'\mathtt p^{-1},\mathtt P\rangle=-\lambda$. Since $\Gamma\times_\varphi\Gamma'\in\mathbb R\Gamma$ and $\langle\Gamma,\Gamma_-\rangle=-1$, the asserted identity follows. Thus, under the reconstruction map $\mathcal R$, curves tangent to $\mathcal D_2$ correspond to physical rolling motions without twist, whereas spacelike curves tangent to $\mathcal D_3$ correspond to rolling motions with nowhere-vanishing twist.

\medskip
\setcounter{majorsection}{2}
\setcounter{proposition}{0}
\section*{2. Geometry of rolling-ball motions with twist}

The purpose of this section is to investigate the geometry of rolling-ball motions with twist. We first introduce six geometric types, characterized by their osculating spaces and certain invariant differentials. We then construct the corresponding adapted moving frames by successive Cartan reductions and determine their differential invariants. These constructions lead to local existence, reconstruction, and equivalence results for rolling-ball motions under the action of $G_{2,2}$.

Throughout the sequel, whenever local computations are performed along a rolling-ball motion, we work with a local parameter $t$ and a corresponding null lift $\Gamma$. Primes denote differentiation with respect to $t$, unless otherwise specified.

\subsection*{2.1. Osculating spaces and geometric types}

Let $C$ be a connected smooth one-dimensional manifold and let $\gamma:C\to\mathcal Q$ be a rolling-ball motion with twist. Given a local null lift $\Gamma$ of $\gamma$, a point $\mathrm{x}_0\in\operatorname{Dom}(\Gamma)\subseteq C$, and a local parametrization $x:I\subset\mathbb R\to\operatorname{Dom}(\Gamma)$ such that $x(t_0)=\mathrm{x}_0$, set $\Gamma_x=\Gamma\circ x$. We define the $k$-th osculating space of $\gamma$ at $\mathrm{x}_0$ by $\mathcal O_k(\mathrm{x}_0)=\operatorname{span}\{\Gamma_x(t_0),\Gamma_x'(t_0),\ldots,\Gamma_x^{(k)}(t_0)\}$. This space is independent of the choice of null lift and local parametrization. The osculating spaces are equivariant under the action of $G_{2,2}$.

\Needspace{7\baselineskip}
\medskip
\noindent\numberedhead{Definition} A nondegenerate three-plane $\mathbb W\subset\mathbb R^{3,4}$ is \emph{associative} if $\mathbb W\times_\varphi\mathbb W\subseteq\mathbb W$, where $\times_\varphi$ is the vector cross product defined by \eqref{eq:vector-cross-product}.

We begin by examining the second osculating space and the orientation it induces on the motion.

\begin{property}\label{prop:associative-osculating-plane}
Let $\gamma:C\to\mathcal Q$ be a rolling-ball motion with twist. Then, for every $\mathrm{x}\in C$, the second osculating space $\mathcal O_2(\mathrm{x})$ is an associative three-plane of signature $(1,2)$, and $\varphi|_{\mathcal O_2(\mathrm{x})}$ is a volume form on $\mathcal O_2(\mathrm{x})$.
\end{property}

\noindent\emph{Proof.} Put $v=\langle\Gamma',\Gamma'\rangle$. Since $\gamma$ is spacelike, $v>0$. Differentiating $\langle\Gamma,\Gamma\rangle=0$, we obtain $\langle\Gamma,\Gamma'\rangle=0$ and $\langle\Gamma,\Gamma''\rangle=-v$. Consequently, the Gram matrix of the restriction of the scalar product to $\mathcal O_2$, relative to the basis $(\Gamma,\Gamma',\Gamma'')$, is
\[
\begin{pmatrix}
0&0&-v\\
0&v&\frac12v'\\
-v&\frac12v'&\langle\Gamma'',\Gamma''\rangle
\end{pmatrix}.
\]
Its determinant is $-v^3$. Since $v>0$, it follows that $\mathcal O_2$ is nondegenerate of signature $(1,2)$. The tangency condition to $\mathcal D_3$ is equivalent to the existence of a nowhere-vanishing function $a$ satisfying $\Gamma\times_\varphi\Gamma'=a\,\Gamma$ and $a^2=v$. Differentiation gives $\Gamma\times_\varphi\Gamma''=a'\Gamma+a\Gamma'$. The cross-product identities further yield $\Gamma'\times_\varphi\Gamma''=a\Gamma''-a'\Gamma'+a^{-1}\bigl(\langle\Gamma'',\Gamma''\rangle-(a')^2\bigr)\Gamma$. Hence $\mathcal O_2$ is associative. Finally, $\varphi(\Gamma,\Gamma',\Gamma'')=\langle\Gamma\times_\varphi\Gamma',\Gamma''\rangle=-a^3\neq0$. This completes the proof.\hfill$\square$

Since $\varphi|_{\mathcal O_2(\mathrm{x})}$ is a volume form, it determines an orientation of each second osculating plane. Together with the distinguished positive null ray $\gamma(\mathrm{x})$, this induces an intrinsic orientation on $C$. Indeed, given a local null lift $\Gamma$ and a local parameter $t$, the quantity $\varphi(\Gamma,\Gamma',\Gamma'')$ is nowhere zero. Under a change of null lift and local parameter, $\widetilde\Gamma(s)=\lambda(s)\Gamma(t(s))$, with $\lambda(s)>0$, one has $\varphi(\widetilde\Gamma,\widetilde\Gamma',\widetilde\Gamma'')=\lambda^3(dt/ds)^3\varphi(\Gamma,\Gamma',\Gamma'')$. Consequently, its sign is independent of the null lift and changes precisely when the orientation of the local parameter is reversed.

\medskip
\noindent\numberedhead{Definition}\label{def:intrinsic-orientation} The \emph{intrinsic orientation} of a rolling-ball motion with twist $\gamma:C\to\mathcal Q$ is the unique orientation of $C$ characterized by $\varphi(\Gamma,\Gamma',\Gamma'')<0$ for every positively oriented local parameter $t$ and every local null lift $\Gamma$. This orientation is preserved by $G_{2,2}$. In particular, for positively oriented parameters, the function $a$ defined by $\Gamma\times_\varphi\Gamma'=a\Gamma$ satisfies $a=\sqrt{\langle\Gamma',\Gamma'\rangle}$.

Since $\mathcal O_2$ is nondegenerate, we may define $\mathrm V_3=\operatorname{pr}_{\mathcal O_2^\perp}\Gamma'''$. Although $\mathrm V_3$ depends on the null lift and local parameter, its vanishing does not. Indeed, under a change of null lift and parameter, it is multiplied by a nowhere-vanishing scalar function. We first consider the case in which $\mathrm V_3$ vanishes identically.

\begin{property}\label{prop:conic-characterization}
Let $\gamma:C\to\mathcal Q$ be a rolling-ball motion with twist. The following conditions are equivalent:
\begin{enumerate}
\item $\mathrm V_3\equiv0$, or equivalently $\dim\mathcal O_3(\mathrm{x})=3$ for every $\mathrm{x}\in C$.
\item The second osculating space $\mathcal O_2(\mathrm{x})$ is independent of $\mathrm{x}$.
\item The image of $\gamma$ is contained in the projectivized null cone of a fixed associative three-plane of signature $(1,2)$.
\end{enumerate}
\end{property}

\noindent\emph{Proof.} If $\mathrm V_3\equiv0$, then $\Gamma'''\in\mathcal O_2$. Since the derivatives of $\Gamma$ and $\Gamma'$ also belong to $\mathcal O_2$, differentiation preserves $\mathcal O_2$. Thus $\mathcal O_2$ is locally constant and, since $C$ is connected, constant on $C$. If $\mathcal O_2=\mathbb W$ is constant, then $\Gamma$ takes values in $\mathbb W$. By Property~\ref{prop:associative-osculating-plane}, $\mathbb W$ is an associative three-plane of signature $(1,2)$. Hence $\gamma(C)$ is contained in its projectivized null cone. Conversely, suppose that $\gamma(C)$ is contained in the projectivized null cone of a fixed associative three-plane $\mathbb W$ of signature $(1,2)$. Then $\Gamma$ and all its derivatives take values in $\mathbb W$. Since $\dim\mathcal O_2=3$, we have $\mathcal O_2=\mathbb W$, and therefore $\Gamma'''\in\mathcal O_2$, which implies $\mathrm V_3\equiv0$.\hfill$\square$

\medskip
\noindent\textbf{Remark.} Any immersed curve in the projectivized null cone of an associative three-plane $\mathbb W$ of signature $(1,2)$ is a rolling-ball motion with twist. Indeed, for a local null lift $\Gamma$ taking values in $\mathbb W$, the positive definiteness of $(\Gamma^\perp\cap\mathbb W)/\mathbb R\Gamma$ implies $\langle\Gamma',\Gamma'\rangle>0$, while associativity and alternation yield $\Gamma\times_\varphi\Gamma'\in\mathbb W\cap\Gamma^\perp\cap(\Gamma')^\perp=\mathbb R\Gamma$, proving tangency to $\mathcal D_3$.

\medskip
\noindent\numberedhead{Definition} A rolling-ball motion with twist is called \emph{conic} if $\mathrm V_3\equiv0$. Such curves are assigned geometric type $\mathsf T_c$.

Thus, conic rolling-ball motions are the immersed curves contained in the projectivized null cones of associative three-planes of signature $(1,2)$. A periodic model of a conic rolling-ball motion is given by
\begin{equation}\tag{2.1}\label{eq:conic-periodic-model}
\gamma(t)=\bigl[
2^{-1}(1+\cos t)\,\mathrm E_1
+\sin t\,\mathrm E_2
-(1-\cos t)\,\mathrm E_7
\bigr].
\end{equation}
Its second osculating space is the fixed associative plane $\operatorname{span}\{\mathrm E_1,\mathrm E_2,\mathrm E_7\}$. Moreover, $\langle\Gamma',\Gamma'\rangle=1$ and $\varphi(\Gamma,\Gamma',\Gamma'')=-1$, consistently with the intrinsic orientation.

We now assume that $\dim\mathcal O_3(\mathrm{x})=4$ at every point of $C$, equivalently that $\mathrm V_3$ is nowhere zero. Define $\mathrm V_4=\operatorname{pr}_{\mathcal O_2^\perp}\Gamma^{(4)}$. The tangency identities imply $\langle\mathrm V_3,\mathrm V_3\rangle=\langle\mathrm V_3,\mathrm V_4\rangle=0$. Moreover, for a positively oriented local parameter, differentiation of the rolling equation and the cross-product identities give $\Gamma\times_\varphi\mathrm V_3=0$, $\Gamma'\times_\varphi\mathrm V_3=a\mathrm V_3$, and $\Gamma\times_\varphi\mathrm V_4=-a\mathrm V_3$, where $a=\sqrt{\langle\Gamma',\Gamma'\rangle}$. Since $a\neq0$ and $\mathrm V_3\neq0$, the vectors $\mathrm V_3$ and $\mathrm V_4$ are linearly independent. Consequently, $\dim\mathcal O_4=5$.

\medskip
\noindent\numberedhead{Definition} Let $\gamma:C\to\mathcal Q$ be a rolling-ball motion with twist satisfying $\dim\mathcal O_3=4$ everywhere. Given a local null lift $\Gamma$ and a local parameter $t$, the \emph{sextic differential} of $\gamma$ is defined by
\begin{equation}\tag{2.2}\label{eq:sextic-differential}
\mathfrak S_\gamma
=\frac18\langle\mathrm V_4,\mathrm V_4\rangle
\langle\Gamma',\Gamma'\rangle^{-1}(dt)^6.
\end{equation}
This expression is independent of the null lift and local parameter. Thus $\mathfrak S_\gamma$ is a globally defined $G_{2,2}$-invariant sextic differential.

\medskip
\noindent\numberedhead{Definition} A rolling-ball motion with twist satisfying $\dim\mathcal O_3=4$ and $\mathfrak S_\gamma\neq0$ everywhere is said to have \emph{generic geometric type}. The constant sign $\varepsilon=\operatorname{sgn}\mathfrak S_\gamma\in\{-1,1\}$ is called the \emph{helicity} of the motion. Its geometric type is denoted by $\mathsf T_g^\varepsilon$.

We next consider the remaining case $\dim\mathcal O_3=4$ and $\mathfrak S_\gamma\equiv0$.

\Needspace{7\baselineskip}
\begin{proposition}
Let $\gamma:C\to\mathcal Q$ be a rolling-ball motion with twist satisfying $\dim\mathcal O_3=4$ and $\mathfrak S_\gamma\equiv0$. Then $\gamma(C)$ is contained in the projectivized null cone of a fixed degenerate five-dimensional subspace $\mathbb W\subset\mathbb R^{3,4}$, whose radical is a totally isotropic two-plane on which the vector cross product vanishes identically.
\end{proposition}

\noindent\emph{Proof.} Since $\mathcal O_2$ is nondegenerate and $\mathrm V_3,\mathrm V_4$ are linearly independent, mutually orthogonal null vectors, the five-plane $\mathcal O_4=\mathcal O_2\oplus\operatorname{span}\{\mathrm V_3,\mathrm V_4\}$ is degenerate, with radical $\operatorname{span}\{\mathrm V_3,\mathrm V_4\}$. Differentiating the orthogonality relations defining $\mathrm V_3$, and using $\langle\mathrm V_3,\mathrm V_3\rangle=0$, shows that $\mathrm V_3'\in\mathcal O_2^\perp$. Moreover, differentiating the decomposition of $\Gamma'''$ into its tangential and normal components gives $\mathrm V_3'\in\mathcal O_4$. Hence $\mathrm V_3'\in\operatorname{span}\{\mathrm V_3,\mathrm V_4\}$. Similarly, differentiating $\langle\mathrm V_4,\Gamma^{(j)}\rangle=0$, $j=0,1,2$, and using $\langle\mathrm V_3,\mathrm V_4\rangle=0$, gives $\mathrm V_4'\in\mathcal O_2^\perp$. Since $\mathfrak S_\gamma=0$, we also have $\langle\mathrm V_4,\mathrm V_4\rangle=0$. Differentiating this identity and $\langle\mathrm V_3,\mathrm V_4\rangle=0$, we obtain $\langle\mathrm V_4',\mathrm V_3\rangle=\langle\mathrm V_4',\mathrm V_4\rangle=0$. As $\operatorname{span}\{\mathrm V_3,\mathrm V_4\}$ is maximally isotropic in $\mathcal O_2^\perp$, which has signature $(2,2)$, it follows that $\mathrm V_4'\in\operatorname{span}\{\mathrm V_3,\mathrm V_4\}$. Consequently, differentiation preserves $\operatorname{span}\{\mathrm V_3,\mathrm V_4\}$, so this two-plane is locally constant and, since $C$ is connected, constant on $C$. Its orthogonal complement $\mathcal O_4$ is therefore also constant. Denoting this fixed five-dimensional subspace by $\mathbb W$, we conclude that $\gamma(C)$ is contained in its projectivized null cone. Finally, put $U=\mathrm V_3\times_\varphi\mathrm V_4$. Since $\mathcal O_2$ is associative, the cross-product identities imply $\mathcal O_2^\perp\times_\varphi\mathcal O_2^\perp\subseteq\mathcal O_2$. Hence $U\in\mathcal O_2$. Moreover, the identities $\Gamma\times_\varphi\mathrm V_3=0$ and $\Gamma'\times_\varphi\mathrm V_3=a\mathrm V_3$ give $\langle U,\Gamma\rangle=\langle U,\Gamma'\rangle=0$. Thus $U$ is proportional to $\Gamma$. On the other hand, since $\mathrm V_4$ is null and orthogonal to $\Gamma,\Gamma''$, the cross-product metric identity gives $\langle\Gamma\times_\varphi\mathrm V_4,\Gamma''\times_\varphi\mathrm V_4\rangle=0$. Using $\Gamma\times_\varphi\mathrm V_4=-a\mathrm V_3$, we conclude that $\langle U,\Gamma''\rangle=0$. Since $\langle\Gamma,\Gamma''\rangle=-a^2\neq0$, it follows that $U=0$. Thus the vector cross product vanishes identically on $\mathbb W^\perp$.\hfill$\square$

By the transitivity of $G_{2,2}$ on totally isotropic two-planes with vanishing cross product \cite[Proposition~2.1]{LeistnerNurowskiSagerschnig2017}, there exists a Witt $G_{2,2}$-frame $\boldsymbol B=(\mathrm B_1,\ldots,\mathrm B_7)$ such that $\mathbb W=\operatorname{span}\{\mathrm B_1,\mathrm B_2,\mathrm B_4,\mathrm B_6,\mathrm B_7\}$ and $L:=\mathbb W^\perp=\operatorname{span}\{\mathrm B_4,\mathrm B_6\}$. Since $\langle\Gamma,\Gamma''\rangle=-\langle\Gamma',\Gamma'\rangle<0$, we have $\Gamma\notin L$, so $\gamma$ projects to a curve of positive null rays in $\mathbb W/L$. This quotient has signature $(1,2)$, and its projectivized null cone is a nondegenerate projective conic.

For $X\in\mathbb W$ representing a nonzero null vector of $\mathbb W/L$, the endomorphism $N_X:L\to L$, $V\mapsto X\times_\varphi V$, is nonzero, nilpotent, and of rank one. Indeed, writing $X=x\mathrm B_1+y\mathrm B_2+z\mathrm B_7\pmod L$ and denoting by $\mathbf e_{ij}$ the elementary $2\times2$ matrices,\footnote{Throughout the paper, we use the elementary matrices $\mathbf e_{ij}$ to express explicitly elements of $\operatorname{Mat}_{2\times2}(\mathbb R)$.} in the basis $(\mathrm B_4,\mathrm B_6)$ we have
\[
[N_X]=y(\mathbf e_{11}-\mathbf e_{22})-\frac{x}{4}\mathbf e_{12}-8z\mathbf e_{21},
\]
so $N_X^2=(y^2+2xz)I=0$ and $N_X\neq0$. Since $L\times_\varphi L=0$, it depends only on the class of $X$ modulo $L$. The pair $(V,N_XV)$, with $V\notin\ker N_X$, defines an orientation of $L$, independent of $V$, preserved under positive rescalings of $X$, and reversed when $X$ is replaced by $-X$. Thus the two components of positive null rays in $\mathbb W/L$ correspond canonically to the two orientations of $L$. We orient $L$ according to the component containing the projection of $\gamma$.

\medskip
\noindent\numberedhead{Definition}\label{def:adapted-witt-frame} A Witt $G_{2,2}$-frame $\boldsymbol B=(\mathrm B_1,\ldots,\mathrm B_7)$ is said to be \emph{adapted to} $\gamma$ if $L=\operatorname{span}\{\mathrm B_4,\mathrm B_6\}$ and $(\mathrm B_4,\mathrm B_6)$ is a positively oriented basis of $L$. Such a frame always exists, since the stabilizer of $L$ in $G_{2,2}$ contains elements reversing its orientation.

The projection of $\gamma$ onto the conic is locally an immersion; otherwise, $\Gamma'$ would belong to $\mathbb R\Gamma+L$, contradicting $\langle\Gamma',\Gamma'\rangle>0$. Choosing an adapted Witt $G_{2,2}$-frame, a corresponding local affine projective coordinate $t$ and a suitable null lift, we may write
\begin{equation}\tag{2.3}\label{eq:exceptional-normal-form}
\Gamma(t)=\mathrm B_1+t\mathrm B_2-2^{-1}t^2\mathrm B_7
+f(t)\mathrm B_4+g(t)\mathrm B_6,
\end{equation}
where $f$ and $g$ are smooth functions. The tangency condition to $\mathcal D_3$ becomes $g'(t)=4tf'(t)-8f(t)$. In particular, $\Gamma'''(t)=f'''(t)(\mathrm B_4+4t\mathrm B_6)$. Thus the assumption $\dim\mathcal O_3=4$ is equivalent to $f'''(t)\neq0$.

\Needspace{7\baselineskip}
\begin{lemma}\label{lem:quadratic-invariance}
Suppose that $\dim\mathcal O_3=4$ and $\mathfrak S_\gamma\equiv0$. Then the quadratic differential
\begin{equation}\tag{2.4}\label{eq:quadratic-differential}
\mathfrak Q_\gamma=
\Bigl((\log|f'''|)''-\tfrac15\bigl((\log|f'''|)'\bigr)^2\Bigr)(dt)^2
\end{equation}
is independent of the choice of the adapted Witt $G_{2,2}$-frame and of the corresponding projective coordinate.
\end{lemma}

\noindent\emph{Proof.} Let $\boldsymbol B$ and $\widetilde{\boldsymbol B}$ be two Witt $G_{2,2}$-frames adapted to $\gamma$, with corresponding projective coordinates $t$ and $s$. Put $R_{\boldsymbol B}(t)=\mathrm B_4+4t\mathrm B_6$ and $R_{\widetilde{\boldsymbol B}}(s)=\widetilde{\mathrm B}_4+4s\widetilde{\mathrm B}_6$. With the chosen orientation, both normal forms provide positive null lifts of $\gamma$. In either normal form, $\Gamma\times_\varphi\Gamma'=\Gamma$ and $\langle\Gamma',\Gamma'\rangle=1$, so Definition~\ref{def:intrinsic-orientation} ensures that both parameters are positively oriented. Consequently, the two lifts are related by $\widetilde\Gamma(s)=(ds/dt)\Gamma(t)$. Their third normal osculating vectors therefore satisfy $\widetilde{\mathrm V}_3(s)=(dt/ds)^2\mathrm V_3(t)$. In particular, the lines generated by $R_{\boldsymbol B}(t)$ and $R_{\widetilde{\boldsymbol B}}(s)$ coincide.

Since $(\mathrm B_4,\mathrm B_6)$ and $(\widetilde{\mathrm B}_4,\widetilde{\mathrm B}_6)$ are bases of the same two-plane $\mathbb W^\perp$, their linear transition induces an orientation-preserving M\"obius reparameterization $s=s(t)=(b+dt)(a+ct)^{-1}$, with $ad-bc>0$, such that $R_{\boldsymbol B}(t)=(a+ct)R_{\widetilde{\boldsymbol B}}(s(t))$. Since $ds/dt=(ad-bc)(a+ct)^{-2}$, we obtain $R_{\boldsymbol B}(t)=\mu(ds/dt)^{-1/2}R_{\widetilde{\boldsymbol B}}(s(t))$, for some nonzero constant $\mu$. Using $\mathrm V_3(t)=f'''(t)R_{\boldsymbol B}(t)$ and $\widetilde{\mathrm V}_3(s)=\widetilde f'''(s)R_{\widetilde{\boldsymbol B}}(s)$, it follows that $\widetilde f'''(s)=\mu(dt/ds)^{5/2}f'''(t(s))$. Now put $u=\log|f'''|$ and $Q=u''-\frac15(u')^2$. The preceding transformation law gives $\widetilde u(s)=u(t(s))+\frac52\log(dt/ds)+\log|\mu|$. Differentiating yields
\[
\widetilde Q(s)=(dt/ds)^2Q(t(s))+(5/2)\{t,s\},
\]
where $\{t,s\}=t'''/t'-(3/2)(t''/t')^2$ is the Schwarzian derivative, with derivatives taken with respect to $s$. Since $t=t(s)$ is a M\"obius transformation, $\{t,s\}=0$. Hence $\widetilde Q(s)(ds)^2=Q(t)(dt)^2$. Since the construction uses only the $G_{2,2}$-invariant structures and adapted Witt $G_{2,2}$-frames, it is also equivariant under $G_{2,2}$. This proves the assertion.\hfill$\square$

\medskip
\noindent\numberedhead{Definition} Under the hypotheses of Lemma~\ref{lem:quadratic-invariance}, the globally defined $G_{2,2}$-invariant quadratic differential $\mathfrak Q_\gamma$ given by \eqref{eq:quadratic-differential} is called the \emph{quadratic differential} of $\gamma$.

\medskip
\noindent\numberedhead{Definition} A rolling-ball motion satisfying $\dim\mathcal O_3=4$, $\mathfrak S_\gamma\equiv0$, and $\mathfrak Q_\gamma>0$ everywhere is said to have geometric type $\mathsf T_e^{+}$. If $\mathfrak Q_\gamma<0$ everywhere, it has geometric type $\mathsf T_e^{-}$. Finally, if $\dim\mathcal O_3=4$ and both differentials vanish identically, $\mathfrak S_\gamma\equiv0$ and $\mathfrak Q_\gamma\equiv0$, we say that $\gamma$ has geometric type $\mathsf T_d$.

\medskip
\noindent\textbf{Remark.} A general rolling-ball motion with twist need not have uniform geometric type. The dimension of its third osculating space may vary, and the sextic differential may vanish or change sign on the nonconic locus. On open arcs where the sextic differential vanishes identically, the quadratic differential may likewise have zeros or change sign. The preceding classification singles out the six uniform geometric regimes.

\Needspace{8\baselineskip}
\subsection*{2.2. Canonical frame reductions and differential invariants}

We construct adapted moving frames for spacelike rolling-ball motions with twist of uniform geometric type by successive explicit gauge transformations. The first two reductions apply to every spacelike rolling-ball motion with twist, while the third-order reduction is defined wherever \(\mathrm V_3\neq0\). The normalizations are determined by the osculating geometry and the invariant differentials introduced in Sec.~2.1. The resulting principal reductions provide the differential invariants of the various geometric types. These reductions depend only on the oriented unparameterized jets of the motion, in accordance with the general framework for curves of constant type developed by Green~\cite{Green1978} and Jensen~\cite{Jensen1977}.

Throughout, \(\gamma:C\to\mathcal Q\) denotes a connected spacelike rolling-ball motion with twist, endowed with its intrinsic orientation. We use the Witt $G_{2,2}$-frame conventions of Sec.~1.2. For a local frame \(\boldsymbol A=(\mathrm A_1,\ldots,\mathrm A_7)\), we write \(\Omega=\boldsymbol A^{-1}d\boldsymbol A=(\omega^i{}_j)\) and \(\eta=\omega^2{}_1\). We omit explicit pullback notation for the Maurer--Cartan forms and their components. Whenever a local frame is specified, these forms are understood to be pulled back by that frame.

\noindent\numberedhead{Definition}\label{def:zeroth-order-frame} A \emph{zeroth-order frame} along \(\gamma\) is a smooth map \(\boldsymbol A^{(0)}:U\to G_{2,2}\), defined on an open neighbourhood \(U\subset C\), such that \([\mathrm A_1^{(0)}]=\gamma\). The collection of all zeroth-order frames defines the principal \(P_+\)-bundle
\[
\mathcal F_0(\gamma)=\left\{(\mathrm{x},\boldsymbol A)\in C\times G_{2,2}:[\mathrm A_1]=\gamma(\mathrm{x})\right\}.
\]
Since \(\gamma\) is tangent to \(\mathcal D_3\), the Maurer--Cartan form of any zeroth-order frame satisfies \(\omega^5{}_1=\omega^6{}_1=0\). Moreover, \(\eta=\omega^2{}_1\) is nowhere vanishing and positive with respect to the intrinsic orientation. Consequently,
\[
d\mathrm A_1=\omega^1{}_1\mathrm A_1+\eta(\mathrm A_2+u\mathrm A_3+v\mathrm A_4),
\]
where \(u=\omega^3{}_1/\eta\) and \(v=\omega^4{}_1/\eta\).

\medskip
\noindent\numberedhead{Definition}\label{def:first-order-frame} A \emph{first-order frame} along \(\gamma\) is a zeroth-order frame \(\boldsymbol A=(\mathrm A_1,\ldots,\mathrm A_7)\) such that \(\operatorname{span}\{\mathrm A_1,\mathrm A_2\}=\mathcal O_1\). Equivalently, its Maurer--Cartan form satisfies \(\omega^5{}_1=\omega^6{}_1=0\); \(\omega^3{}_1=\omega^4{}_1=0\).

\begin{lemma}\label{prop:bundle-first}
First-order frames exist locally and constitute a principal subbundle \(\mathcal F_1(\gamma)\subset\mathcal F_0(\gamma)\), whose structure group is the seven-dimensional subgroup
\[
P_1=\left\{g\in P_+:g\operatorname{span}\{\mathrm E_1,\mathrm E_2\}=\operatorname{span}\{\mathrm E_1,\mathrm E_2\}\right\}.
\]
\end{lemma}

\noindent\emph{Proof.} Let \(\boldsymbol A^{(0)}:U\to G_{2,2}\) be a zeroth-order frame, and set \(u=\omega^3{}_1/\eta\), \(v=\omega^4{}_1/\eta\). Consider the elements \(\mathbf X_3=\mathbf E_{13}+\frac14\mathbf E_{25}-\frac14\mathbf E_{42}-\mathbf E_{67}\) and \(\mathbf X_4=\mathbf E_{14}-\frac14\mathbf E_{26}+\frac14\mathbf E_{32}-\mathbf E_{57}\) of \(\mathfrak g_{2,2}\). The gauge \(B_0^{\,1}=\exp(-4v\mathbf X_3+4u\mathbf X_4)\) takes values in \(P_+\) and satisfies \(B_0^{\,1}\mathrm E_1=\mathrm E_1\) and \(B_0^{\,1}\mathrm E_2=\mathrm E_2+u\mathrm E_3+v\mathrm E_4\). Consequently, the transformed frame \(\boldsymbol A^{(1)}=\boldsymbol A^{(0)}B_0^{\,1}\) satisfies \(d\mathrm A_1^{(1)}=\omega^1{}_1\mathrm A_1^{(1)}+\eta\mathrm A_2^{(1)}\), and hence is of first order. The normalization is preserved precisely by the elements of \(P_+\) stabilizing \(\operatorname{span}\{\mathrm E_1,\mathrm E_2\}\). Thus the collection of all first-order frames defines the stated principal reduction. \(\square\)

\medskip
\noindent\numberedhead{Definition}\label{def:second-order-frame} A \emph{second-order frame} along \(\gamma\) is a first-order frame \(\boldsymbol A=(\mathrm A_1,\ldots,\mathrm A_7)\) satisfying \(\operatorname{span}\{\mathrm A_1,\mathrm A_2,\mathrm A_7\}=\mathcal O_2\). Equivalently, its Maurer--Cartan form satisfies \(\omega^5{}_1=\omega^6{}_1=0\); \(\omega^3{}_1=\omega^4{}_1=0\); \(\omega^1{}_3=\omega^1{}_4=0\).

\begin{lemma}\label{prop:bundle-second}
Second-order frames exist locally and constitute a principal subbundle \(\mathcal F_2(\gamma)\subset\mathcal F_1(\gamma)\), whose structure group is the five-dimensional subgroup
\[
P_2=\{g\in P_1:g\mathbb W_0=\mathbb W_0\}=\{X(\lambda,b)=N(\lambda)L(b):\lambda\in\mathbb R,\ b\in GL_+(2,\mathbb R)\},
\]
where \(\mathbb W_0=\operatorname{span}\{\mathrm E_1,\mathrm E_2,\mathrm E_7\}\), \(\Delta=\det b>0\), and
\[
N(\lambda)=\exp\!\left(\lambda(\mathbf E_{12}-\mathbf E_{27}-\tfrac18\mathbf E_{35}+\tfrac18\mathbf E_{46})\right),\;
L(b)=\operatorname{diag}(\Delta,1,b,\widetilde Jb^{-T}\widetilde J,\Delta^{-1}),\;
\widetilde J=\mathbf e_{12}+\mathbf e_{21}.
\]
\end{lemma}

\noindent\emph{Proof.} Let \(\boldsymbol A^{(1)}:U\to G_{2,2}\) be a first-order frame and set \(r=\omega^1{}_3/(4\eta)\), \(s=\omega^1{}_4/(4\eta)\). Consider the elements \(\mathbf Y_1=\mathbf E_{15}-\mathbf E_{47}\) and \(\mathbf Y_2=\mathbf E_{16}-\mathbf E_{37}\) of \(\mathfrak g_{2,2}\). The gauge \(B_1^{\,2}=\exp(-r\mathbf Y_1+s\mathbf Y_2)\) takes values in \(P_1\), preserving the first-order normalization. The transformed Maurer--Cartan form satisfies \(\widetilde\omega^1{}_3=\omega^1{}_3-4r\eta\) and \(\widetilde\omega^1{}_4=\omega^1{}_4-4s\eta\). Hence \(\widetilde\omega^1{}_3=\widetilde\omega^1{}_4=0\), and \(\boldsymbol A^{(2)}=\boldsymbol A^{(1)}B_1^{\,2}\) is a second-order frame. The second-order conditions are preserved precisely by those elements of \(P_1\) stabilizing \(\mathbb W_0\). Indeed, the structure of the stabilizer of the associative three-plane \(\mathbb W_0\) (see \cite[Remark~4.2]{KnarrStroppel2025}) shows that its subgroup fixing the positive null ray \([\mathrm E_1]\) is connected: its effective action is the stabilizer of a positive nilpotent ray in \(PGL(2,\mathbb R)\), with connected kernel \(SL(2,\mathbb R)\). Consequently, the five-dimensional subgroup \(\{N(\lambda)L(b):\lambda\in\mathbb R,\ b\in GL_+(2,\mathbb R)\}\) exhausts \(P_2\). \(\square\)

Let \(\boldsymbol A^{(2)}:U\to G_{2,2}\) be a second-order frame along \(\gamma\). Since \(\eta\) is nowhere vanishing, there exist unique smooth functions \(h_1,h_2:U\to\mathbb R\) such that \(\omega^1{}_5=h_1\eta\) and \(\omega^1{}_6=h_2\eta\). Under a change of second-order frame \(\widetilde{\boldsymbol A}^{(2)}=\boldsymbol A^{(2)}X(\lambda,b)\), these functions transform according to
\[
(\widetilde h_1,\widetilde h_2)=\Delta^{-3}(h_1,h_2)
(b^1{}_1\mathbf e_{11}-b^1{}_2\mathbf e_{12}-b^2{}_1\mathbf e_{21}+b^2{}_2\mathbf e_{22}).
\]
If \(\Gamma=\mathrm A_1^{(2)}\) and \(\eta=\rho(t)\,dt\), differentiation gives \(\mathrm V_3=\rho^3(h_2\mathrm A_3^{(2)}+h_1\mathrm A_4^{(2)})\). Hence \(\mathrm V_3=0\) if and only if \((h_1,h_2)=(0,0)\).

\begin{theorem}\label{thm:conic-homogeneous}
Every spacelike rolling-ball motion with twist of conic type \(\mathsf T_c\) is locally equivalent to an open arc of the periodic homogeneous model \eqref{eq:conic-periodic-model} and has no nonconstant local scalar differential invariants. The full ambient \(G_{2,2}\)-symmetry group of the complete homogeneous conic is connected and six-dimensional.
\end{theorem}

\noindent\emph{Proof.} Since \(\mathrm V_3\equiv0\), it follows from Property~\ref{prop:conic-characterization} that the second osculating space \(\mathcal O_2=\mathbb W\) is a fixed associative three-plane of signature \((1,2)\). Let \(H_c\) be the identity component of the stabilizer of \(\mathbb W_0\) in \(G_{2,2}\), with Lie algebra \(\mathfrak h_c=\{X\in\mathfrak g_{2,2}:X\mathbb W_0\subset\mathbb W_0\}\). By the structure of the stabilizer of an associative three-plane of signature \((1,2)\) (see \cite[Remark~4.2]{KnarrStroppel2025}), \(H_c\) is locally isomorphic to \(SL(2,\mathbb R)\times SL(2,\mathbb R)\). Its action on \(\mathbb W_0\) is induced by the adjoint representation of one factor, while the other acts trivially. Consequently, \(\dim H_c=6\), and the homomorphism \(\boldsymbol{\rho}:H_c\longrightarrow SO_0(\mathbb W_0)\simeq SO_0(1,2)\) is surjective, with a three-dimensional kernel. In particular, \(H_c\) acts transitively on each connected component of the positive-ray null cone of \(\mathbb W_0\). Given a second-order frame \(\boldsymbol A^{(2)}:U\to G_{2,2}\) on a connected open neighbourhood \(U\subset C\), fix \(\mathrm{x}_0\in U\) and set \(\boldsymbol A_0=\boldsymbol A^{(2)}(\mathrm{x}_0)\). Since \(\boldsymbol A^{(2)}(\mathrm{x})\mathbb W_0=\mathbb W\), the frame takes values in \(\boldsymbol A_0H_c\). Its Maurer--Cartan form therefore takes values in \(\mathfrak h_c\), and \(\gamma(U)\subset\pi_{\mathcal Q}(\boldsymbol A_0H_c)\). By the transitivity established above, this orbit is the corresponding component of the space of positive null rays in \(\mathbb W\). Since \(\gamma\) is an immersed curve, it is locally equivalent to an open arc of the periodic homogeneous model given by \eqref{eq:conic-periodic-model}. Let \(\mathcal C_0=\pi_{\mathcal Q}(H_c)\) be the complete standard conic, and let \(g\in G_{2,2}\) preserve \(\mathcal C_0\). Since \(H_c\) acts transitively on \(\mathcal C_0\), there exists \(h\in H_c\) such that \(hg[\mathrm E_1]=[\mathrm E_1]\). As \(hg\) preserves the first and second osculating spaces of \(\mathcal C_0\) at \([\mathrm E_1]\), it belongs to \(P_2\). By Lemma~\ref{prop:bundle-second}, \(P_2\) is connected and hence contained in \(H_c\). Consequently, \(g\in H_c\). Since \(H_c\) preserves \(\mathcal C_0\), it is the full ambient symmetry group of the standard conic. The full ambient symmetry group of its translate by \(\boldsymbol A_0\) is therefore \(\boldsymbol A_0H_c\boldsymbol A_0^{-1}\), which is connected and six-dimensional. \(\square\)

\medskip
\noindent\textbf{Remark.} Although the full ambient symmetry group of the complete homogeneous conic is six-dimensional, its effective action is given by the three-dimensional group \(SO_0(1,2)\simeq PSL(2,\mathbb R)\). Thus the effective ambient symmetry group realizes the orientation-preserving projective transformations of the conic.

Henceforth, assume that \(\mathrm V_3\) is nowhere vanishing on \(C\).

\medskip
\noindent\numberedhead{Definition}\label{def:third-order-frame} A \emph{third-order frame} along \(\gamma\) is a second-order frame \(\boldsymbol A=(\mathrm A_1,\ldots,\mathrm A_7)\) whose Maurer--Cartan form satisfies \(\omega^5{}_1=\omega^6{}_1=0\); \(\omega^3{}_1=\omega^4{}_1=0\); \(\omega^1{}_3=\omega^1{}_4=0\); \(\omega^1{}_5=\eta,\ \omega^1{}_6=0\).

\begin{proposition}\label{prop:bundle-third}\label{lem:frame-sextic}
Third-order frames exist locally and constitute a principal subbundle \(\mathcal F_3(\gamma)\subset\mathcal F_2(\gamma)\), with structure group
\[
P_3=\bigl\{X(\lambda,b)\in P_2:b^1{}_2=0,\ b^1{}_1>0,\  b^2{}_2=(b^1{}_1)^{-2/3}\bigr\}.
\]
For any local third-order frame, the sextic differential is given by \(\mathfrak S_\gamma=\ell_2\eta^6\), where \(\omega^3{}_4=\ell_2\eta\).
\end{proposition}

\noindent\emph{Proof.} Let \(\boldsymbol A^{(2)}:U\to G_{2,2}\) be a second-order frame and set \(q=|h_1+\mathrm i h_2|>0\). Choose locally a smooth determination \(\varphi=\arg(h_1+\mathrm i h_2)\). Consider the commuting elements \(\mathbf H=2\mathbf E_{11}+\mathbf E_{33}+\mathbf E_{44}-\mathbf E_{55}-\mathbf E_{66}-2\mathbf E_{77}\) and \(\mathbf J=\mathbf E_{34}-\mathbf E_{43}-\mathbf E_{56}+\mathbf E_{65}\) of \(\mathfrak g_{2,2}\). The gauge \(B_2^{\,3}=\exp((\log q)\mathbf H/5+\varphi\mathbf J)\) belongs to \(P_2\) and equals \(L(b)\), where \(b=q^{1/5}\bigl(\cos\varphi\, I_2+\sin\varphi\,(\mathbf e_{12}-\mathbf e_{21})\bigr)\) and \(\Delta=q^{2/5}\). By the transformation law for \((h_1,h_2)\), we have \((\widetilde h_1,\widetilde h_2)=\Delta^{-3}(h_1,h_2)b^T=(1,0)\). Thus \(\boldsymbol A^{(3)}=\boldsymbol A^{(2)}B_2^{\,3}\) is a third-order frame. Although \(\varphi\) is locally defined modulo \(2\pi\), the gauge is independent of this choice. The third-order normalization is preserved precisely by the elements of \(P_3\).

To identify the sextic differential, write \(\eta=\rho(t)\,dt\), with \(\rho>0\), and set \(\Gamma=\mathrm A_1^{(3)}\). The third-order normalization gives \(\mathrm V_3=\rho^3\mathrm A_4\). Since \(\Gamma'''-\mathrm V_3\) is a linear combination of \(\Gamma,\Gamma',\Gamma''\), the orthogonal projection of its derivative onto \(\mathcal O_2^\perp\) is proportional to \(\mathrm V_3\). Hence, using \(\omega^3{}_4=\ell_2\eta\) and \(\omega^6{}_4=4\eta\), we obtain \(\mathrm V_4=\rho^4(\ell_2\mathrm A_3+4\mathrm A_6)+f\mathrm A_4\) for some smooth function \(f\). Since \(\langle\mathrm A_3,\mathrm A_6\rangle=1\), whereas all other pairings among \(\mathrm A_3,\mathrm A_4,\mathrm A_6\) vanish, we have \(\langle\mathrm V_4,\mathrm V_4\rangle=8\ell_2\rho^8\). Moreover, \(\langle\Gamma',\Gamma'\rangle=\rho^2\). The conclusion follows from the definition \eqref{eq:sextic-differential} of the sextic differential. \(\square\)

For a third-order frame there exist unique smooth functions \(\ell_1,\ell_2\) such that \(\omega^3{}_3-3\omega^1{}_1=\ell_1\eta\) and \(\omega^3{}_4=\ell_2\eta\). Under a change of third-order frame \(\widetilde{\boldsymbol A}^{(3)}=\boldsymbol A^{(3)}X(\lambda,b)\), with \(X(\lambda,b)\in P_3\), we have
\[
\widetilde\eta=(b^1{}_1)^{1/3}\eta,\;
\widetilde\ell_1=(b^1{}_1)^{-1/3}\bigl(\ell_1+5\lambda/2+(b^2{}_1/b^1{}_1)\ell_2\bigr),\;
\widetilde\ell_2=(b^1{}_1)^{-2}\ell_2.
\]

The subsequent reductions depend on whether \(\ell_2\) vanishes or not and will be considered separately.

\medskip
\noindent\textbf{Fourth- and fifth-order frames for curves of generic type \(\mathsf T_g^\varepsilon\)}
\medskip

Suppose that \(\gamma\) has generic geometric type \(\mathsf T_g^\varepsilon\), where \(\varepsilon\in\{-1,1\}\) is its helicity. Since the sextic differential \eqref{eq:sextic-differential} is nowhere vanishing, the function \(\ell_2\) associated with any local third-order frame is nowhere zero and has constant sign \(\varepsilon\).

\medskip
\noindent\numberedhead{Definition}\label{def:generic-fourth-order-frame} A \emph{fourth-order frame} along \(\gamma\) is a third-order frame \(\boldsymbol A=(\mathrm A_1,\ldots,\mathrm A_7)\) whose Maurer--Cartan form satisfies \(\omega^5{}_1=\omega^6{}_1=0\); \(\omega^3{}_1=\omega^4{}_1=0\); \(\omega^1{}_3=\omega^1{}_4=0\); \(\omega^1{}_5=\eta,\ \omega^1{}_6=0\); \(\omega^3{}_3-3\omega^1{}_1=0,\ \omega^3{}_4-\varepsilon\eta=0\). Equivalently, \(\ell_1=0\) and \(\ell_2=\varepsilon\).

\begin{lemma}\label{prop:bundle-generic-fourth}
Fourth-order frames exist locally and constitute a principal subbundle \(\mathcal F_4(\gamma)\subset\mathcal F_3(\gamma)\), whose structure group is the one-dimensional subgroup
\[
P_4=\left\{X\left(-\tfrac25\varepsilon t,I_2+t\mathbf e_{21}\right):t\in\mathbb R\right\}.
\]
Moreover, the restriction of \(\eta\) to \(\mathcal F_4(\gamma)\) is basic and defines a positive differential \(\eta_\gamma\) on \(C\), characterized by \(\mathfrak S_\gamma=\varepsilon\eta_\gamma^6\).
\end{lemma}

\noindent\emph{Proof.} Let \(\boldsymbol A^{(3)}:U\to G_{2,2}\) be a third-order frame. Consider the gauge \(B_3^{\,4}=\allowbreak X\bigl(-\tfrac25\ell_1,|\ell_2|^{1/2}\mathbf e_{11}+|\ell_2|^{-1/3}\mathbf e_{22}\bigr)\in P_3\). The transformation laws for \(\ell_1,\ell_2\) give \(\widetilde\ell_1=|\ell_2|^{-1/6}(\ell_1+(5/2)(-2\ell_1/5))=0\) and \(\widetilde\ell_2=|\ell_2|^{-1}\ell_2=\varepsilon\). Thus \(\boldsymbol A^{(4)}=\boldsymbol A^{(3)}B_3^{\,4}\) is a fourth-order frame. An element \(X(\lambda,b)\in P_3\) preserves \(\ell_2=\varepsilon\) precisely when \(b^1{}_1=1\). Writing \(t=b^2{}_1\), preservation of \(\ell_1=0\) then requires \(\lambda=-\frac25\varepsilon t\). Hence the residual structure group is \(P_4\). Since \(\eta\) is semibasic and invariant under \(P_4\), it descends to a positive differential \(\eta_\gamma\) on \(C\). By Proposition~\ref{lem:frame-sextic}, \(\mathfrak S_\gamma=\varepsilon\eta_\gamma^6\). \(\square\)

We complete the reduction by eliminating the remaining one-dimensional freedom.

\medskip
\noindent\numberedhead{Definition}\label{def:generic-fifth-order-frame} A \emph{fifth-order frame} along \(\gamma\) is a fourth-order frame \(\boldsymbol A=(\mathrm A_1,\ldots,\mathrm A_7)\) whose Maurer--Cartan form satisfies \(\omega^5{}_1=\omega^6{}_1=0\); \(\omega^3{}_1=\omega^4{}_1=0\); \(\omega^1{}_3=\omega^1{}_4=0\); \(\omega^1{}_5=\eta,\ \omega^1{}_6=0\); \(\omega^3{}_3-3\omega^1{}_1=0,\ \omega^3{}_4-\varepsilon\eta=0\); \(\omega^1{}_1=0\).

\begin{theorem}\label{prop:canonical-frame}\label{thm:generic-maurer-cartan}\label{cor:generic-fundamental}
Let \(\varepsilon\in\{-1,1\}\) and let \(\gamma:C\to\mathcal Q\) be a spacelike rolling-ball motion with twist of generic type \(\mathsf T_g^\varepsilon\). There exists a unique global fifth-order frame \(\boldsymbol A_\gamma:C\to G_{2,2}\), called the \emph{canonical frame} of \(\gamma\), and there exist unique smooth functions \(\kappa_\gamma,\tau_\gamma:C\to\mathbb R\) such that
\begin{equation}\tag{2.5a}\label{eq:canonical-linear-system}
\boldsymbol A_\gamma^{-1}d\boldsymbol A_\gamma=\mathcal K_\varepsilon(\kappa_\gamma,\tau_\gamma)\eta_\gamma,
\end{equation}
where \(\mathcal K_\varepsilon:\mathbb R^2\to\mathfrak g_{2,2}\) is the affine map \(\mathcal K_\varepsilon(u,v)=K_0^\varepsilon+uK_1+vK_2\), with
\begin{equation}\tag{2.5b}\label{eq:generic-K}
\left\{
\begin{aligned}
K_0^\varepsilon={}&\mathbf E_{15}+\mathbf E_{21}-\mathbf E_{47}-4\mathbf E_{53}+4\mathbf E_{64}-\mathbf E_{72}+\varepsilon(\mathbf E_{34}-\mathbf E_{56}),\\
K_1={}&\mathbf E_{43}-\mathbf E_{65},\\
K_2={}&\mathbf E_{12}-\mathbf E_{27}-\tfrac18\mathbf E_{35}+\tfrac18\mathbf E_{46}.
\end{aligned}
\right.
\end{equation}

Conversely, given an interval \(C\subset\mathbb R\), a positive smooth differential \(\eta\) on \(C\), and two smooth functions \(\kappa,\tau:C\to\mathbb R\), there exists a spacelike rolling-ball motion with twist \(\gamma:C\to\mathcal Q\) of type \(\mathsf T_g^\varepsilon\) such that \(\eta_\gamma=\eta\), \(\kappa_\gamma=\kappa\), and \(\tau_\gamma=\tau\).

Let \(\gamma:C\to\mathcal Q\) and \(\widetilde\gamma:\widetilde C\to\mathcal Q\) be two motions of the same generic type \(\mathsf T_g^\varepsilon\), defined on connected domains. Given a diffeomorphism \(\phi:C\to\widetilde C\), there exists an element \(g\in G_{2,2}\) such that \(\widetilde\gamma\circ\phi=g\cdot\gamma\) if and only if \(\phi^*\eta_{\widetilde\gamma}=\eta_\gamma\), \(\phi^*\kappa_{\widetilde\gamma}=\kappa_\gamma\), and \(\phi^*\tau_{\widetilde\gamma}=\tau_\gamma\). Whenever these conditions hold, the element \(g\) is unique.
\end{theorem}

\noindent\emph{Proof.} Let \(\boldsymbol A^{(4)}:U\to G_{2,2}\) be a fourth-order frame and define \(f:U\to\mathbb R\) by \(\omega^1{}_1=f\eta\). Under a change of fourth-order frame with residual parameter \(t=b^2{}_1\), we have \(\widetilde f=f+2\varepsilon t/5\). Consider the gauge \(B_4^{\,5}=X\left(f,I_2-\tfrac52\varepsilon f\,\mathbf e_{21}\right)\in P_4\). The transformed frame \(\boldsymbol A^{(5)}=\boldsymbol A^{(4)}B_4^{\,5}\) satisfies \(\widetilde f=0\). Since this normalization uniquely determines the residual gauge, the locally constructed fifth-order frames agree on overlaps and define a unique global frame \(\boldsymbol A_\gamma\).

Let \(\Omega=(\omega^i{}_j)=\boldsymbol A_\gamma^{-1}d\boldsymbol A_\gamma\). The successive normalizations defining the canonical frame give \(\omega^3{}_1=\omega^4{}_1=\omega^5{}_1=\omega^6{}_1=0\), \(\omega^1{}_3=\omega^1{}_4=\omega^1{}_6=\omega^1{}_1=\omega^3{}_3=0\), \(\omega^1{}_5=\omega^2{}_1=\eta_\gamma\), and \(\omega^3{}_4=\varepsilon\eta_\gamma\). The only remaining independent components of \(\Omega\) are \(\omega^4{}_3\) and \(\omega^1{}_2\). Since \(\eta_\gamma\) is nowhere vanishing, there exist unique smooth functions \(\kappa_\gamma,\tau_\gamma\) such that \(\omega^4{}_3=\kappa_\gamma\eta_\gamma\) and \(\omega^1{}_2=\tau_\gamma\eta_\gamma\). Substitution into the Maurer--Cartan matrix of \(G_{2,2}\) gives \eqref{eq:canonical-linear-system}.

Conversely, fix \(\mathrm{x}_0\in C\) and \(\boldsymbol A_0\in G_{2,2}\). The initial-value problem \(\boldsymbol A^{-1}d\boldsymbol A=\mathcal K_\varepsilon(\kappa,\tau)\eta\), \(\boldsymbol A(\mathrm{x}_0)=\boldsymbol A_0\), has a unique smooth solution on the entire interval \(C\). Setting \(\gamma=[\mathrm A_1]\), the normalized frame equations show that \(\gamma\) is a spacelike rolling-ball motion with twist of generic type \(\mathsf T_g^\varepsilon\), with canonical frame \(\boldsymbol A\) and prescribed invariants. 

Necessity of the equivalence conditions follows from equivariance. Conversely, if \(\phi\) preserves the intrinsic differential and both invariants, the canonical frames \(\boldsymbol A_\gamma\) and \(\boldsymbol A_{\widetilde\gamma}\circ\phi\) have identical Maurer--Cartan forms. They therefore differ by left multiplication by a constant \(g\in G_{2,2}\), and \(\widetilde\gamma\circ\phi=g\cdot\gamma\). The uniqueness of the canonical frame also implies uniqueness of \(g\). \(\square\)

\medskip
\noindent\numberedhead{Definition}\label{def:generic-invariants} The functions \(\kappa_\gamma\) and \(\tau_\gamma\) are called the \emph{curvature} and \emph{torsion} of \(\gamma\), respectively. We refer to \eqref{eq:canonical-linear-system} as the \emph{canonical linear system} of \(\gamma\).

\medskip
\noindent\textbf{Remark.} The construction of the canonical frame is algorithmic. Starting from any local zeroth-order frame \(\boldsymbol A^{(0)}\), the successive reductions are performed by the explicitly prescribed gauge transformations \(\boldsymbol A^{(j+1)}=\boldsymbol A^{(j)}B_j^{\,j+1}(\boldsymbol A^{(j)})\), \(j=0,\ldots,4\). Each gauge is determined by the Maurer--Cartan coefficients of the preceding frame. Thus the canonical frame is obtained through finitely many differentiations and pointwise operations. Its uniqueness guarantees independence of the initial zeroth-order frame.

\medskip
\noindent\textbf{Fourth-order frames for curves with vanishing sextic differential}
\medskip

Throughout this part of Sec. 2.2, we assume that \(\gamma\) satisfies \(\dim\mathcal O_3=4\) and \(\mathfrak S_\gamma\equiv0\). By Proposition~\ref{lem:frame-sextic}, \(\ell_2=0\) for every third-order frame. We now construct a fourth-order reduction common to the exceptional and degenerate geometric types.

\medskip
\noindent\numberedhead{Definition}\label{def:zero-sextic-fourth-order-frame} A \emph{fourth-order frame} along \(\gamma\) is a third-order frame \(\boldsymbol A=(\mathrm A_1,\ldots,\mathrm A_7)\) whose Maurer--Cartan form satisfies \(\omega^5{}_1=\omega^6{}_1=0\); \(\omega^3{}_1=\omega^4{}_1=0\); \(\omega^1{}_3=\omega^1{}_4=0\); \(\omega^1{}_5=\eta,\ \omega^1{}_6=0\); \(\omega^3{}_3-3\omega^1{}_1=0,\ \omega^3{}_4=0\). Equivalently, \(\ell_1=0\); the condition \(\omega^3{}_4=0\) follows from \(\mathfrak S_\gamma\equiv0\).

\begin{lemma}\label{prop:bundle-zero-sextic-fourth}
Fourth-order frames exist locally and constitute a principal subbundle \(\widetilde{\mathcal F}_4(\gamma)\subset\mathcal F_3(\gamma)\), whose structure group is the two-dimensional subgroup
\[
H_4=\left\{\widehat L(a,t):=L\left(a\mathbf e_{11}+t\mathbf e_{21}+a^{-2/3}\mathbf e_{22}\right):a>0,\ t\in\mathbb R\right\}.
\]
\end{lemma}

\noindent\emph{Proof.} Let \(\boldsymbol A^{(3)}:U\to G_{2,2}\) be a third-order frame. Since \(\ell_2=0\), the gauge \(B_3^{\,4}=X(-2\ell_1/5,I_2)\) takes values in \(P_3\) and satisfies \(\widetilde\ell_1=\ell_1+\frac52(-\frac25\ell_1)=0\). Thus \(\boldsymbol A^{(4)}=\boldsymbol A^{(3)}B_3^{\,4}\) is a fourth-order frame. Moreover, an element \(X(\lambda,b)\in P_3\) preserves \(\ell_1=0\) precisely when \(\lambda=0\). Hence the residual structure group is \(H_4\). \(\square\)

The quadratic differential \eqref{eq:quadratic-differential} admits an analogous interpretation through the fourth-order Maurer--Cartan coefficients.

\begin{proposition}\label{lem:frame-quadratic}
Let \(\gamma:C\to\mathcal Q\) be a spacelike rolling-ball motion with twist satisfying \(\dim\mathcal O_3=4\) and \(\mathfrak S_\gamma\equiv0\). There exists a unique smooth function \(r:\widetilde{\mathcal F}_4(\gamma)\to\mathbb R\) such that \(\omega^1{}_2=r\eta\). For every local fourth-order frame \(\boldsymbol A^{(4)}:U\to G_{2,2}\), the quadratic differential defined in \eqref{eq:quadratic-differential} satisfies \(\mathfrak Q_\gamma|_U=5r\eta^2/2\), where the forms and \(r\) are pulled back by \(\boldsymbol A^{(4)}\).
\end{proposition}

\noindent\emph{Proof.} The fourth-order normalization conditions imply \(\omega^3{}_3=3\omega^1{}_1\) and \(\omega^3{}_4=0\). Restricting the Maurer--Cartan equation \(d\Omega=-\Omega\wedge\Omega\) to the fourth-order frame bundle, we obtain \(2d(\omega^3{}_3-3\omega^1{}_1)=5\omega^1{}_2\wedge\eta\). Since the left-hand side vanishes on \(\widetilde{\mathcal F}_4(\gamma)\), we have \(\omega^1{}_2\wedge\eta=0\). As \(\eta\) is nowhere vanishing on this bundle, there exists a unique smooth function \(r\) such that \(\omega^1{}_2=r\eta\). Under a change of fourth-order frame \(\widetilde{\boldsymbol A}^{(4)}=\boldsymbol A^{(4)}\widehat L(a,t)\), we have \(\widetilde r=a^{-2/3}r\) and \(\widetilde\eta=a^{1/3}\eta\). Thus \(r\eta^2\) is independent of the chosen fourth-order frame.

To identify the invariant differential obtained from the fourth-order reduction with the quadratic differential \eqref{eq:quadratic-differential}, we construct an explicit adapted frame for the local normal form \eqref{eq:exceptional-normal-form}. Recall that \(\Gamma(t)=\mathrm B_1+t\mathrm B_2-(t^2/2)\mathrm B_7+f(t)\mathrm B_4+g(t)\mathrm B_6\), where \(\boldsymbol B\) is a Witt $G_{2,2}$-frame adapted to $\gamma$ (see Definition~\ref{def:adapted-witt-frame}), \(g'=4tf'-8f\), and \(f'''\neq0\). Let \(\boldsymbol A^{(1)}\) be the frame whose columns are
\[
\mathrm A_1^{(1)}=\Gamma,\quad
\mathrm A_2^{(1)}=\Gamma',\quad
\mathrm A_4^{(1)}=\mathrm B_4+4t\mathrm B_6,\quad
\mathrm A_6^{(1)}=\mathrm B_6,\quad
\mathrm A_7^{(1)}=\mathrm B_7+4f'\mathrm B_6,
\]
and
\[
\begin{aligned}
\mathrm A_3^{(1)}={}&-4f'\mathrm B_1+(8f-4tf')\mathrm B_2+\mathrm B_3-4ff'\mathrm B_4-4t\mathrm B_5\\
&-(32f^2+4f'g)\mathrm B_6+(-4ft+2t^2f'-g)\mathrm B_7,\\[3pt]
\mathrm A_5^{(1)}={}&-f'\mathrm B_2-\tfrac12(f')^2\mathrm B_4+\mathrm B_5+(8ff'-2t(f')^2)\mathrm B_6+(tf'-f)\mathrm B_7.
\end{aligned}
\]
A direct substitution shows that the matrix of these columns has determinant one and preserves both the bilinear form and the split \(3\)-form \(\varphi\). Hence \(\boldsymbol A^{(1)}\) is a Witt \(G_{2,2}\)-frame. Moreover, \(d\mathrm A_1^{(1)}=\mathrm A_2^{(1)}dt\), so it satisfies the first-order normalization.

Consider the frame
\[
\widetilde{\boldsymbol A}=\boldsymbol A^{(1)}\exp(f''\mathbf Y_1)L\bigl((f''')^{-1}\mathbf e_{11}+f'''\mathbf e_{22}\bigr)N\bigl(2(\log|f'''|)'/5\bigr).
\]
Its first column is \(\widetilde{\mathrm A}_1=\Gamma\), while its second and seventh columns are
\[
\widetilde{\mathrm A}_2=\Gamma'+\tfrac25(\log|f'''|)'\Gamma,\qquad
\widetilde{\mathrm A}_7=-\Gamma''-\tfrac25(\log|f'''|)'\Gamma'-\tfrac{2}{25}\bigl((\log|f'''|)'\bigr)^2\Gamma.
\]
These identities show that \(\widetilde{\boldsymbol A}\) is a second-order frame with \(\eta=dt\) and \(\omega^1{}_1=-\frac25(\log|f'''|)'dt\). Moreover, since \(\widetilde{\mathrm A}_4=f'''(\mathrm B_4+4t\mathrm B_6)=\mathrm V_3\), the frame is of third order. Differentiating \(\widetilde{\mathrm A}_4\) and using \(\widetilde{\mathrm A}_6=f'''\mathrm B_6+\frac1{20}(\log|f'''|)'\widetilde{\mathrm A}_4\), we obtain \(\widetilde{\mathrm A}_4'=\frac45(\log|f'''|)'\widetilde{\mathrm A}_4+4\widetilde{\mathrm A}_6\). Hence \(\omega^3{}_4=0\) and \(\omega^1{}_1-\omega^3{}_3=\frac45(\log|f'''|)'dt\), so that \(\omega^3{}_3=3\omega^1{}_1\). Thus \(\widetilde{\boldsymbol A}\) is a fourth-order frame.

Direct differentiation gives
\[
\widetilde{\mathrm A}_2'=-\widetilde{\mathrm A}_7+\tfrac25\bigl[(\log|f'''|)''-\tfrac15((\log|f'''|)')^2\bigr]\widetilde{\mathrm A}_1.
\]
Since \(\eta=dt\), comparison with the Maurer--Cartan equation \(d\widetilde{\mathrm A}_2=r\eta\,\widetilde{\mathrm A}_1-\eta\,\widetilde{\mathrm A}_7\) yields \(5r=2\big((\log|f'''|)''-\tfrac15((\log|f'''|)')^2\big)\). Thus, by the definition \eqref{eq:quadratic-differential}, \(\mathfrak Q_\gamma|_U=\frac52r\eta^2\), as claimed. \(\square\)

\medskip
\noindent\textbf{Fifth-order frames for curves of exceptional type \(\mathsf T_e^\epsilon\)}
\medskip

Suppose now that \(\gamma\) has exceptional geometric type \(\mathsf T_e^\epsilon\), where \(\epsilon\in\{-1,1\}\). In this case, the quadratic differential \eqref{eq:quadratic-differential} is nowhere vanishing and has constant sign \(\epsilon\). By Proposition~\ref{lem:frame-quadratic}, the function \(r\) associated with any fourth-order frame is nowhere zero and has constant sign \(\epsilon\).

\medskip
\noindent\numberedhead{Definition}\label{def:exceptional-fifth-order-frame} A \emph{fifth-order frame} along \(\gamma\) is a fourth-order frame \(\boldsymbol A=(\mathrm A_1,\ldots,\mathrm A_7)\) whose Maurer--Cartan form satisfies \(\omega^5{}_1=\omega^6{}_1=0\); \(\omega^3{}_1=\omega^4{}_1=0\); \(\omega^1{}_3=\omega^1{}_4=0\); \(\omega^1{}_5=\eta,\ \omega^1{}_6=0\); \(\omega^3{}_3-3\omega^1{}_1=0,\ \omega^3{}_4=0\); \(\omega^1{}_2-\frac{2\epsilon}{5}\eta=0\). Equivalently, \(r=2\epsilon/5\).

\begin{theorem}\label{prop:bundle-exceptional-fifth}\label{thm:exceptional-maurer-cartan}\label{cor:exceptional-fundamental}
Let \(\epsilon\in\{-1,1\}\) and let \(\gamma:C\to\mathcal Q\) be a spacelike rolling-ball motion with twist of exceptional type \(\mathsf T_e^\epsilon\). Fifth-order frames exist locally and constitute a principal subbundle \(\widetilde{\mathcal F}_5(\gamma)\subset\widetilde{\mathcal F}_4(\gamma)\), with structure group
\[
H_5=\{\widehat L(1,t):t\in\mathbb R\}\simeq(\mathbb R,+).
\]
The restriction of \(\eta\) to \(\widetilde{\mathcal F}_5(\gamma)\) is basic and defines a positive differential \(\eta_\gamma\) on \(C\), characterized by \(\mathfrak Q_\gamma=\epsilon\eta_\gamma^2\). Moreover, there exists a unique smooth function \(\upsilon_\gamma:C\to\mathbb R\) such that
\[
\left.\Omega\right|_{\widetilde{\mathcal F}_5}=(\widetilde K_0^\epsilon+\upsilon\widetilde K_1)\eta+\widetilde K_2\theta,
\]
where
\begin{equation}\tag{2.6}\label{eq:exceptional-K}
\left\{
\begin{aligned}
\widetilde K_0^\epsilon={}&\mathbf E_{15}+\mathbf E_{21}-\mathbf E_{47}-4\mathbf E_{53}+4\mathbf E_{64}-\mathbf E_{72}+(2\epsilon/5)\bigl(\mathbf E_{12}-\mathbf E_{27}-\mathbf E_{35}/8+\mathbf E_{46}/8\bigr),\\
\widetilde K_1={}&\mathbf E_{11}+3\mathbf E_{33}-2\mathbf E_{44}+2\mathbf E_{55}-3\mathbf E_{66}-\mathbf E_{77},\\
\widetilde K_2={}&\mathbf E_{43}-\mathbf E_{65}.
\end{aligned}
\right.
\end{equation}
Here \(\eta=\widetilde\pi_5^*\eta_\gamma\), \(\upsilon=\upsilon_\gamma\circ\widetilde\pi_5\), and \(\theta=\left.\omega^4{}_3\right|_{\widetilde{\mathcal F}_5(\gamma)}\), where \(\widetilde\pi_5:\widetilde{\mathcal F}_5(\gamma)\to C\) is the bundle projection.

Conversely, given an interval \(C\subset\mathbb R\), a positive smooth differential \(\eta\) on \(C\), and a smooth function \(\upsilon:C\to\mathbb R\), there exists a spacelike rolling-ball motion with twist \(\gamma:C\to\mathcal Q\) of type \(\mathsf T_e^\epsilon\) such that \(\eta_\gamma=\eta\) and \(\upsilon_\gamma=\upsilon\).

Let \(\gamma:C\to\mathcal Q\) and \(\widetilde\gamma:\widetilde C\to\mathcal Q\) be two motions of the same exceptional type \(\mathsf T_e^\epsilon\), defined on connected domains. Given a diffeomorphism \(\phi:C\to\widetilde C\), there exists an element \(g\in G_{2,2}\) such that \(\widetilde\gamma\circ\phi=g\cdot\gamma\) if and only if \(\phi^*\eta_{\widetilde\gamma}=\eta_\gamma\) and \(\phi^*\upsilon_{\widetilde\gamma}=\upsilon_\gamma\).
\end{theorem}

\noindent\emph{Proof.} Let \(\boldsymbol A^{(4)}:U\to G_{2,2}\) be a fourth-order frame and set \(a=(5|r|/2)^{3/2}>0\). Consider the gauge \(B_4^{\,5}=\widehat L(a,0)\in H_4\). It preserves the previous normalizations, while \(\widetilde r=a^{-2/3}r=2r/(5|r|)=2\epsilon/5\). Thus \(\boldsymbol A^{(5)}=\boldsymbol A^{(4)}B_4^{\,5}\) is a fifth-order frame. An element \(\widehat L(a,t)\in H_4\) preserves \(r=2\epsilon/5\) precisely when \(a=1\). Hence the residual structure group is \(H_5\). Since \(\eta\) is semibasic and invariant under \(H_5\), it descends to a positive differential \(\eta_\gamma\) on \(C\), and \(\mathfrak Q_\gamma=\epsilon\eta_\gamma^2\).

On the fifth-order frame bundle, the normalization conditions give \(\omega^1{}_2=(2\epsilon/5)\eta\). The Maurer--Cartan equations, restricted to this bundle, imply \(d\omega^1{}_2=-\omega^1{}_1\wedge\omega^1{}_2\) and \(d\eta=\omega^1{}_1\wedge\eta\). Differentiating the normalization \(\omega^1{}_2-(2\epsilon/5)\eta=0\), we therefore obtain \(\omega^1{}_1\wedge\eta=0\). Since \(\eta\) is nowhere vanishing, it follows that \(\omega^1{}_1=\upsilon\eta\) for a unique smooth function \(\upsilon\) on \(\widetilde{\mathcal F}_5(\gamma)\). All other independent Maurer--Cartan components have already been fixed by the normalizations, except \(\omega^4{}_3=\theta\). Substitution into the Maurer--Cartan matrix gives the stated expression. To verify that \(\upsilon\) descends to \(C\), observe that the constant matrices satisfy \([\widetilde K_2,\widetilde K_0^\epsilon]=0\) and \([\widetilde K_2,\widetilde K_1]=5\widetilde K_2\). Under a change of fifth-order frame with residual gauge \(\widehat L(1,h)=\exp(h\widetilde K_2)\), we therefore have
\[
\widetilde\Omega=\operatorname{Ad}_{\widehat L(1,h)^{-1}}\Omega+\widehat L(1,h)^{-1}d\widehat L(1,h)=(\widetilde K_0^\epsilon+\upsilon\widetilde K_1)\eta+\widetilde K_2(\theta+dh-5h\upsilon\eta).
\]
Thus \(\eta\) and \(\upsilon\) are invariant under the residual gauge group, and \(\upsilon\) descends to a uniquely determined smooth function \(\upsilon_\gamma\) on \(C\).

Conversely, fix \(\mathrm{x}_0\in C\) and \(\boldsymbol A_0\in G_{2,2}\). The initial-value problem \(\boldsymbol A^{-1}d\boldsymbol A=(\widetilde K_0^\epsilon+\upsilon\widetilde K_1)\eta\), \(\boldsymbol A(\mathrm{x}_0)=\boldsymbol A_0\), has a unique smooth solution \(\boldsymbol A:C\to G_{2,2}\) on the entire interval. Setting \(\gamma=[\mathrm A_1]\), the explicit form of \(\widetilde K_0^\epsilon+\upsilon\widetilde K_1\) shows that \(\boldsymbol A\) satisfies the fifth-order frame normalizations. In particular, \(\dim\mathcal O_3=4\), \(\mathfrak S_\gamma\equiv0\), and \(\mathfrak Q_\gamma=\epsilon\eta^2\). Thus \(\gamma\) has exceptional type \(\mathsf T_e^\epsilon\), with \(\eta_\gamma=\eta\) and \(\upsilon_\gamma=\upsilon\).

Necessity of the equivalence conditions follows from equivariance. Conversely, suppose that a diffeomorphism \(\phi:C\to\widetilde C\) preserves the intrinsic differentials and the functions \(\upsilon_\gamma,\upsilon_{\widetilde\gamma}\). First observe that, on an interval, the fifth-order frame bundle is trivial and hence admits a global section. The gauge transformation law for \(\theta\) shows that the normalization \(\widetilde\theta=0\) amounts to solving the linear differential equation \(dh-5h\upsilon\eta=-\theta\), which admits a global solution on any interval. Lift \(\phi\) and both curves to their universal coverings, which are intervals. Choose global fifth-order frames satisfying \(\theta=0\) along the lifted curves. After identifying their parameters through the lifted diffeomorphism, the two frames have identical Maurer--Cartan forms. They therefore differ by left multiplication by a constant element \(g\in G_{2,2}\). Projecting onto \(\mathcal Q\) and descending from the universal covering gives \(\widetilde\gamma\circ\phi=g\cdot\gamma\) on the original domains. \(\square\)

\medskip
\noindent\numberedhead{Definition}\label{def:exceptional-curvature} The function \(\upsilon_\gamma\) is called the \emph{exceptional curvature} of \(\gamma\).

\medskip
\noindent\textbf{Remark.} As in the generic case, the fourth- and fifth-order reductions are algorithmic. However, the exceptional reduction leaves a nontrivial one-dimensional residual structure group \(H_5\), and therefore does not determine a unique canonical frame.

\medskip
\noindent\textbf{Remark.} For any local fifth-order frame, set \(Z=\boldsymbol A^{(5)}\widetilde K_2(\boldsymbol A^{(5)})^{-1}\). Since \(H_5\) centralizes \(\widetilde K_2\), this defines a global nowhere-vanishing map \(Z:C\to\mathfrak g_{2,2}\), satisfying \(dZ=-5\upsilon_\gamma\eta_\gamma Z\). Thus the line \(\mathbb RZ\) is constant. Writing \(Z=zZ_0\), with \(Z_0\neq0\) constant, gives \(\upsilon_\gamma\eta_\gamma=-\frac15d\log|z|\). In particular, \(\upsilon_\gamma\eta_\gamma\) is exact and \(\int_C\upsilon_\gamma\eta_\gamma=0\) when \(C\simeq S^1\). The one-parameter subgroup generated by \(Z_0\) fixes the curve pointwise. Conversely, by equivariance of the fifth-order reduction, any element of \(G_{2,2}\) fixing \(\gamma\) pointwise belongs to \(\boldsymbol A^{(5)}(\mathrm{x}_0)H_5\boldsymbol A^{(5)}(\mathrm{x}_0)^{-1}=\exp(\mathbb RZ_0)\), where \(\mathrm{x}_0\in C\) is any point in the domain of the local frame. Thus \(\exp(\mathbb RZ_0)\) is the full pointwise stabilizer of \(\gamma\) in \(G_{2,2}\).

\medskip
\noindent\textbf{Remark.} A fifth-order frame satisfying \(\theta=0\) exists globally when \(C\simeq\mathbb R\). For circular domains, the normalization can be performed on the universal covering, as in the proof of Theorem~\ref{cor:exceptional-fundamental}.

\medskip
\noindent\textbf{Degenerate curves of type \(\mathsf T_d\)}
\medskip

Suppose that \(\gamma\) has degenerate geometric type \(\mathsf T_d\). Since the differentials \eqref{eq:sextic-differential} and \eqref{eq:quadratic-differential} vanish identically, Propositions~\ref{lem:frame-sextic} and~\ref{lem:frame-quadratic} give \(\ell_2=r=0\). Thus \(\gamma\) admits the fourth-order reduction \(\widetilde{\mathcal F}_4(\gamma)\) with structure group \(H_4\) constructed above.

\begin{theorem}\label{prop:degenerate-homogeneous}
Every spacelike rolling-ball motion with twist of degenerate type \(\mathsf T_d\) is globally equivalent to an open arc of a homogeneous curve whose full ambient \(G_{2,2}\)-symmetry group is connected and three-dimensional. Consequently, the domain of any such motion is diffeomorphic to an open interval of \(\mathbb R\). In particular, there are no periodic motions of this type. Moreover, such motions admit no nonconstant local scalar differential invariants.
\end{theorem}

\noindent\emph{Proof.} Consider the regular nilpotent element \(E=\mathbf E_{21}+\mathbf E_{15}-4\mathbf E_{53}-\mathbf E_{47}+4\mathbf E_{64}-\mathbf E_{72}\in\mathfrak g_{2,2}\). Let \(\widetilde K_1,\widetilde K_2\) be defined as in \eqref{eq:exceptional-K}. Then \([\widetilde K_1,E]=-E\), \([\widetilde K_1,\widetilde K_2]=-5\widetilde K_2\), and \([E,\widetilde K_2]=0\). Consequently, \(\mathfrak k=\operatorname{span}\{E,\widetilde K_1,\widetilde K_2\}\) is a three-dimensional solvable Lie subalgebra of \(\mathfrak g_{2,2}\). Let \(K\subset G_{2,2}\) be the connected Lie subgroup with Lie algebra \(\mathfrak k\).

The group \(H_4\) is connected and its Lie algebra \(\mathfrak h_4\) is spanned by \(\widetilde K_1\) and \(\widetilde K_2\). The preceding commutation relations imply that \(H_4\) normalizes the one-parameter subgroup generated by \(E\). Consequently, \(K=\exp(\mathbb R E)H_4\). Every element of \(K\) can therefore be written as \(k=\exp(sE)\widehat L(a,t)\), where \(s,t\in\mathbb R\) and \(a>0\). Since \(\widehat L(a,t)\mathrm E_1=a^{1/3}\mathrm E_1\), the orbit of the positive null ray \([\mathrm E_1]\) is parametrized by
\[
\gamma_d(s)=[\mathrm E_1+s\mathrm E_2-2^{-1}s^2\mathrm E_7+6^{-1}s^3(\mathrm E_4+s\mathrm E_6)].
\]
The coefficient of \(\mathrm E_2\) shows that \(\exp(sE)[\mathrm E_1]=[\mathrm E_1]\) only when \(s=0\). Consequently, the stabilizer of \([\mathrm E_1]\) in \(K\) is exactly \(H_4\), and \(K/H_4\simeq\mathbb R\). Moreover, the coordinate ratio \(x^2/x^1\) in the affine chart \(x^1>0\) provides a smooth inverse to the parametrization \(\gamma_d\), which is therefore an embedding. The fourth-order normalization conditions, together with \(\ell_2=r=0\), give \(\left.\Omega\right|_{\widetilde{\mathcal F}_4}=E\eta+\widetilde K_1\omega^1{}_1+\widetilde K_2\omega^4{}_3\). Since the left Maurer--Cartan form of the connected fourth-order frame bundle takes values in \(\mathfrak k\), its image in \(G_{2,2}\) lies in a single left coset of \(K\). Consequently, there exist \(g\in G_{2,2}\) and a smooth map \(u:C\to\mathbb R\) such that \(\gamma=g\cdot(\gamma_d\circ u)\). Since \(\gamma\) is immersed and \(\gamma_d\) is an embedding, \(du\) is nowhere vanishing. Moreover, writing a local fourth-order frame as \(\boldsymbol A=g\exp(uE)\widehat L(a,t)\), we obtain \(\eta=a^{1/3}du\). Since \(a>0\) and \(\eta\) is positive, \(u\) preserves the intrinsic orientation. Thus \(u\) is a diffeomorphism of \(C\) onto an open interval \(J\subset\mathbb R\). This proves the global equivalence and excludes circular domains.

Finally, let \(g\in G_{2,2}\) preserve the complete homogeneous curve \(\gamma_d(\mathbb R)\), and write \(g\cdot\gamma_d(s)=\gamma_d(f(s))\). Setting \(s_0=f(0)\), the element \(\exp(-s_0E)g\) fixes \([\mathrm E_1]\) and its first two osculating spaces, hence belongs to \(P_2\). Writing it as \(X(\lambda,b)\), we obtain \(f'(0)=(\det b)^{-1}>0\), so \(g\) preserves the intrinsic orientation. By equivariance of the fourth-order reduction, \(g\boldsymbol A_d(0)=\boldsymbol A_d(s_0)h\) for some \(h\in H_4\), where \(\boldsymbol A_d(s)=\exp(sE)\). Hence \(g=\exp(s_0E)h\in K\). Since \(K\) preserves the homogeneous orbit, it is the full ambient \(G_{2,2}\)-symmetry group of \(\gamma_d(\mathbb R)\). \(\square\)

\medskip
\noindent\textbf{Remark.} The full ambient \(G_{2,2}\)-symmetry group \(K\) of the complete degenerate homogeneous curve is three-dimensional, but its action has the one-dimensional kernel \(H_5=\{\widehat L(1,t):t\in\mathbb R\}\), which fixes the curve pointwise. Consequently, the effective geometric symmetry group is \(K/H_5\simeq\operatorname{Aff}_+(\mathbb R)\), acting by orientation-preserving affine transformations of the parameter.

\medskip
\noindent\numberedhead{Definition}\label{def:natural-parameter}
Let $\gamma:C\to\mathcal Q$ be a spacelike rolling-ball motion with twist of generic or exceptional type. A local parameter $s$ on $C$ is called a \emph{natural parameter} if $ds=\eta_\gamma$.

\medskip
\noindent\textbf{Remark.} Natural parameters are locally unique up to translations and determine a canonical unimodular affine structure on $C$. If $C\simeq S^1$, they are defined on its universal covering.

\subsection*{2.3. Geometric interpretation of the differential invariants}

We refer to the intrinsic positive differential $\eta_\gamma$ of a generic or exceptional rolling-ball motion with twist as its \emph{infinitesimal strain}. It is dimensionless, independently of the chosen parameter. In this subsection, we give a geometric interpretation of the invariant differentials and of the scalar differential invariants. The former are related to the order of contact with intrinsically associated degenerate curves and to the corresponding normal-valued contact defects. The curvature and torsion of generic motions are interpreted in terms of the relationships between intrinsic projective structures, while the exceptional curvature is related to the variation of a canonical area form on the fixed isotropic plane associated with the motion.

\medskip
\noindent\numberedhead{Definition}\label{def:geometric-contact}
Let $\gamma:I\to\mathcal Q$ and $\delta:J\to\mathcal Q$ be oriented immersed curves meeting at $p=\gamma(t_*)=\delta(v_*)$. They have \emph{geometric contact of order at least $k$} at $p$ (cf., for instance, \cite{Jensen1977}) if there exists a germ of an orientation-preserving diffeomorphism $\phi:(I,t_*)\to(J,v_*)$ such that $j_{t_*}^k\gamma=j_{t_*}^k(\delta\circ\phi)$. The contact is \emph{exactly of order $k$} if it is of order at least $k$, but not of order at least $k+1$.

\medskip
\noindent\numberedhead{Remark}\label{lem:contact-null-lifts}
Let $\Gamma(t)$ and $\Delta(v)$ be arbitrary positive null lifts of $\gamma(t)$ and $\delta(v)$, respectively. By choosing a local section of the projection of the positive null cone onto $\mathcal Q$, one sees that geometric contact of order at least $k$ at $p$ is equivalent to the existence of smooth germs $\phi,\lambda$, with $\phi(t_*)=v_*$, $\phi'(t_*)>0$, and $\lambda(t_*)>0$, such that $j_{t_*}^k\Gamma=j_{t_*}^k(\lambda\,\Delta\circ\phi)$. Moreover, the $k$-jets of $\phi$ and $\lambda$ at $t_*$ are uniquely determined. Indeed, since $\delta$ is immersed, there exists a smooth local function $f$ on $\mathcal Q$ such that $f\circ\delta(v)=v$ near $v_*$. Thus, $j_{t_*}^k\phi=j_{t_*}^k(f\circ\gamma)$, and the $k$-jet of $\lambda$ is then uniquely determined by the equality of the lifted jets.

We now introduce normal-valued tensors measuring the failure of geometric contact to extend to higher order. Let $\gamma:C\to\mathcal Q$ be an oriented immersed curve and let $N_\gamma:=\gamma^*T\mathcal Q/\gamma_*(TC)$ be its normal bundle. Given $\mathrm{x}\in C$, choose a local parameter $t$, with $t(\mathrm{x})=t_*$, and a positive null lift $\Gamma(t)$ of $\gamma(t)$. The canonical identification $T_{\gamma(\mathrm{x})}\mathcal Q\simeq\operatorname{Hom}(\mathbb R\Gamma(t_*),\Gamma(t_*)^\perp/\mathbb R\Gamma(t_*))$ allows us, by evaluation at $\Gamma(t_*)$, to identify the normal space with
\[
N_{\gamma,\mathrm{x}}\simeq\Gamma(t_*)^\perp/\operatorname{span}\{\Gamma(t_*),\Gamma'(t_*)\}.
\]
More precisely, the class of $V\in\Gamma(t_*)^\perp$ represents the normal class of the linear map $\Gamma(t_*)\mapsto V\bmod\mathbb R\Gamma(t_*)$.

\medskip
\noindent\numberedhead{Definition}\label{prop:geometric-contact-defect}
Let $\gamma:C\to\mathcal Q$ and $\delta:J\to\mathcal Q$ be oriented immersed curves having geometric contact of order at least $k-1\geq1$ at $p=\gamma(\mathrm{x})=\delta(v_*)$. Choose a local parameter $t$ on $C$, with $t(\mathrm{x})=t_*$, positive null lifts $\Gamma,\Delta$, and smooth germs $\lambda,\phi$ realizing the contact through order $k-1$ as in Remark~\ref{lem:contact-null-lifts}. Let $R_k\in\Gamma(t_*)^\perp=T_{\Gamma(t_*)}\mathcal N$ be defined by $R_k=(\Gamma-\lambda\,\Delta\circ\phi)^{(k)}(t_*)$. We define the \emph{contact defect of order $k$} of $\gamma$ and $\delta$ at $\mathrm{x}$ by
\[
\mathfrak C_k(\gamma,\delta;\mathrm{x})
=(dt_{t_*})^{\odot k}\otimes[R_k]
\in S^kT_{\mathrm{x}}^*C\otimes N_{\gamma,\mathrm{x}},
\]
where $[R_k]$ denotes the normal class of $R_k$ under the identification described above. It is easily seen that the contact defect $\mathfrak C_k(\gamma,\delta;\mathrm{x})$ is independent of all the choices involved in its definition and vanishes if and only if the geometric contact extends to order $k$.

Let $\gamma_d(u)=[\exp(uE)\mathrm E_1]$, $u\in\mathbb R$, be the complete homogeneous degenerate model introduced in the proof of Theorem~\ref{prop:degenerate-homogeneous}. Its fourth-order adapted frame bundle has structure group $H_4$.

\medskip
\noindent\numberedhead{Definition}\label{def:osculating-degenerate-curve}
Let $\gamma:C\to\mathcal Q$ be a spacelike rolling-ball motion with twist of generic or exceptional type, and let $\mathrm{x}\in C$. If $\gamma$ is generic, put $\boldsymbol A_{\mathrm{x}}=\boldsymbol A_\gamma(\mathrm{x})$, where $\boldsymbol A_\gamma$ is its canonical frame. If $\gamma$ is exceptional, choose any $\boldsymbol A_{\mathrm{x}}\in\widetilde{\mathcal F}_5(\gamma)_{\mathrm{x}}$. The \emph{osculating degenerate curve} of $\gamma$ at $\mathrm{x}$ is $\delta_{\mathrm{x}}(u)=[\boldsymbol A_{\mathrm{x}}\exp(uE)\mathrm E_1]$, $u\in\mathbb R$.

In the exceptional case, any two fifth-order frames over $\mathrm{x}$ differ by an element of the structure group $H_5$ (cf.~Theorem~\ref{prop:bundle-exceptional-fifth}), which fixes $\mathrm E_1$ and centralizes $E$. Hence, in either case, $\delta_{\mathrm{x}}$ is intrinsically determined by $\gamma$ and $\mathrm{x}$. It is a complete homogeneous curve of type $\mathsf T_d$, with $\delta_{\mathrm{x}}(0)=\gamma(\mathrm{x})$, and its fourth-order adapted frame bundle contains $\boldsymbol A_{\mathrm{x}}$ at $u=0$. The construction is clearly $G_{2,2}$-equivariant.

The family $\mathrm{x}\mapsto\delta_{\mathrm{x}}$ varies smoothly along $\gamma$. Whenever the contact has order at least $k-1$ at every point, the corresponding defects define a section $\mathfrak C_k\in\Gamma(S^kT^*C\otimes N_\gamma)$.

The adapted frames also determine distinguished nowhere-vanishing normal sections. In the generic case, put $\nu_g(\mathrm{x})=[\mathrm A_3(\mathrm{x})]$, using the canonical frame. In the exceptional case, put $\nu_e(\mathrm{x})=[\mathrm A_4]$, using any fifth-order frame over $\mathrm{x}$. These classes are understood through the normal-space identification above. The exceptional definition is independent of the frame, since $H_5$ fixes $\mathrm E_1$ and $\mathrm E_4$.

\begin{theorem}\label{thm:contact-strain}
Let $\gamma:C\to\mathcal Q$ be a spacelike rolling-ball motion with twist of generic or exceptional type, and let $\delta_{\mathrm{x}}$ be its osculating degenerate curve at $\mathrm{x}\in C$.

If $\gamma$ has type $\mathsf T_g^\varepsilon$, then $\gamma$ and $\delta_{\mathrm{x}}$ have geometric contact exactly of order three at $\gamma(\mathrm{x})$. Their first nonvanishing contact defect is\footnote{Products, quotients and fractional powers of absolute values of differentials are understood in the graded sense. Thus, if $\mathfrak D=f(dt)^{\odot m}$ is a differential of even degree $m$, with $t$ a positively oriented local parameter, we write $|\mathfrak D|^r=|f|^r(dt)^{\odot mr}$ whenever the expression is defined and $mr$ is a nonnegative integer.}
\[
\mathfrak C_4=
\frac{\mathfrak S_\gamma}{|\mathfrak S_\gamma|^{1/3}}
\otimes\nu_g
\in\Gamma(S^4T^*C\otimes N_\gamma).
\]
If $\gamma$ has type $\mathsf T_e^\epsilon$, then the contact is exactly of order four, and the first nonvanishing contact defect is
\[
\mathfrak C_5=
\mathfrak Q_\gamma|\mathfrak Q_\gamma|^{3/2}
\otimes\nu_e
\in\Gamma(S^5T^*C\otimes N_\gamma).
\]
\end{theorem}

\noindent\emph{Proof.} Fix $\mathrm{x}\in C$ and choose a natural parameter $s$ such that $s(\mathrm{x})=0$. Let $\boldsymbol A_{\mathrm{x}}$ be the frame used to define $\delta_{\mathrm{x}}$. Applying the constant transformation $\boldsymbol A_{\mathrm{x}}^{-1}$, we may assume $\boldsymbol A_{\mathrm{x}}=I$. The osculating degenerate curve then admits the positive null lift
\[
\Delta(u)=\mathrm E_1+u\mathrm E_2-\frac{u^2}{2}\mathrm E_7
+\frac{u^3}{6}\mathrm E_4+\frac{u^4}{6}\mathrm E_6.
\]
Let $\boldsymbol A(s)$ be the canonical frame in the generic case, or a local fifth-order frame satisfying $\theta=0$ in the exceptional case, with $\boldsymbol A(0)=I$. Set $\Gamma(s)=\boldsymbol A(s)\mathrm E_1=\sum_{j=1}^7x_j(s)\mathrm E_j$, and choose $\lambda=x_1$ and $\phi=x_2/x_1$. Then $\lambda(0)=1$, $\phi(0)=0$, and $\phi'(0)=1$. Moreover, the components of $\Gamma$ and $\lambda\Delta\circ\phi$ along $\mathrm E_1,\mathrm E_2$ agree identically. In the generic case, successive differentiation using the canonical linear system \eqref{eq:canonical-linear-system}--\eqref{eq:generic-K} gives $\Gamma-\lambda\,\Delta\circ\phi=\varepsilon s^4\mathrm E_3/4!+O(s^5)$. Since $\mathfrak S_\gamma=\varepsilon(ds)^{\odot6}$, we obtain
\[
\mathfrak C_4=
\varepsilon(ds)^{\odot4}\otimes\nu_g
=\frac{\mathfrak S_\gamma}{|\mathfrak S_\gamma|^{1/3}}
\otimes\nu_g.
\]

In the exceptional case, the Maurer--Cartan equations of Theorem~\ref{prop:bundle-exceptional-fifth}, with $\theta=0$, similarly give $\Gamma-\lambda\,\Delta\circ\phi=\epsilon s^5\mathrm E_4/5!+O(s^6)$. Since $\mathfrak Q_\gamma=\epsilon(ds)^{\odot2}$, we obtain
\[
\mathfrak C_5=
\epsilon(ds)^{\odot5}\otimes\nu_e
=\mathfrak Q_\gamma|\mathfrak Q_\gamma|^{3/2}
\otimes\nu_e.
\]
Since both normal sections are nowhere vanishing, the respective contact orders are exactly three and four. $\square$

The theorem provides a geometric interpretation of the sextic and quadratic differentials in terms of contact with the osculating degenerate curves. In both cases, the infinitesimal strain is recovered by taking the absolute value of the scalar coefficient of the first nonvanishing contact defect relative to the distinguished normal section, and extracting its fourth root in the generic case and its fifth root in the exceptional case.

\medskip
\noindent\textbf{Remark.}
This geometric interpretation motivates the terminology \emph{infinitesimal strain}, in analogy with continuum mechanics, where classical strain measures the local metric distortion of a reference configuration at the level of first-order jets (cf.~\cite[\S7.1]{GurtinFriedAnand2010}). In our setting, the homogeneous degenerate model plays the role of the reference configuration, and the first nonvanishing departure from it occurs at the level of fourth-order jets in the generic case and fifth-order jets in the exceptional case.

We now turn to the geometric interpretation of the curvature and torsion of generic rolling-ball motions with twist by introducing naturally associated projective structures. Recall that a projective structure on an oriented one-dimensional manifold $C$ is determined by an atlas of positively oriented local parameters whose transition functions are M\"obius transformations. The space of projective structures on $C$ is an affine space modeled on the vector space of quadratic differentials (cf.~\cite{OvsienkoTabachnikov2004}).

For a generic or exceptional rolling-ball motion with twist $\gamma:C\to\mathcal Q$, the unimodular affine structure determined by the infinitesimal strain $\eta_\gamma$ induces a projective structure on $C$, denoted by $\mathscr P_0$. Its projective atlas contains all natural parameters of $\gamma$.

Let $\alpha:C\to\mathcal Q$ be an oriented non-null immersed curve. For any positively oriented local parameter $t$, its \emph{normalized null lift} is the unique positive null lift $\Gamma$ satisfying $\langle\Gamma',\Gamma'\rangle=\sigma$, where $\sigma=1$ or $-1$ according to whether $\alpha$ is spacelike or timelike. Under a positively oriented change of parameter $u=u(t)$, the normalized null lift becomes $\widetilde\Gamma(u(t))=u'(t)\Gamma(t)$, and a direct computation gives
\[
\langle\widetilde\Gamma_{uu},\widetilde\Gamma_{uu}\rangle=(u')^{-2}(\langle\Gamma'',\Gamma''\rangle-2\sigma\{u,t\}),
\]
where $\{u,t\}=u'''/u'-(3/2)(u''/u')^2$ is the Schwarzian derivative. The Schwarzian equation $\{u,t\}=(\sigma/2)\langle\Gamma'',\Gamma''\rangle$ admits local positively oriented solutions, any two of which differ by a M\"obius transformation, by the Schwarzian chain rule. Thus, the local parameters for which the second derivative of the normalized null lift is null determine a projective structure on $C$.

\medskip
\noindent\numberedhead{Definition}\label{def:projective-first-kind}
Let $\gamma:C\to\mathcal Q$ be a spacelike rolling-ball motion with twist. A positively oriented local parameter $u_1$ is called a \emph{projective parameter of the first kind} if the corresponding normalized null lift $\Gamma$ satisfies $\langle\Gamma',\Gamma'\rangle=1$ and $\langle\Gamma'',\Gamma''\rangle=0$, where derivatives are taken with respect to $u_1$. The projective structure determined by these parameters is called the \emph{projective structure of the first kind} of $\gamma$ and is denoted by $\mathscr P_1$.

We now suppose that $\gamma$ has generic geometric type $\mathsf T_g^\varepsilon$. Recall the vector $\mathrm V_3=\operatorname{pr}_{\mathcal O_2^\perp}\Gamma'''$ introduced in Sec.~2.1. Under a change of null lift and positively oriented parameter $\widetilde\Gamma(u)=\lambda(u)\Gamma(t(u))$, with $\lambda>0$, it transforms according to $\widetilde{\mathrm V}_3=\lambda(dt/du)^3\mathrm V_3$. Since $\mathrm V_3$ is nowhere vanishing and null, its positive ray determines an intrinsically associated curve $\gamma^\star:C\to\mathcal Q$, $\gamma^\star(\mathrm{x})=[\mathrm V_3(\mathrm{x})]$.

To determine its causal character, let $s$ be a natural parameter and $\boldsymbol A_\gamma=(\mathrm A_1,\ldots,\mathrm A_7)$ be the canonical frame of $\gamma$. Taking $\Gamma=\mathrm A_1$, the canonical linear system \eqref{eq:canonical-linear-system} gives $\mathrm V_3=\mathrm A_4$ and $\mathrm A_4'=\varepsilon\mathrm A_3+4\mathrm A_6$. Consequently, $\langle\mathrm A_4',\mathrm A_4'\rangle=8\varepsilon$. Thus, $\gamma^\star$ is a spacelike or timelike immersed curve according to whether $\varepsilon=1$ or $-1$.

\medskip
\noindent\numberedhead{Definition}\label{def:projective-second-kind}
Let $\gamma:C\to\mathcal Q$ be a spacelike rolling-ball motion with twist of generic type $\mathsf T_g^\varepsilon$. A positively oriented local parameter $u_2$ is called a \emph{projective parameter of the second kind} if the corresponding normalized null lift $\Gamma^\star$ of $\gamma^\star$ satisfies $\langle(\Gamma^\star)',(\Gamma^\star)'\rangle=\varepsilon$ and $\langle(\Gamma^\star)'',(\Gamma^\star)''\rangle=0$, where derivatives are taken with respect to $u_2$. The projective structure determined by these parameters is called the \emph{projective structure of the second kind} of $\gamma$ and is denoted by $\mathscr P_2$.

\medskip
\noindent\textbf{Remark.}
While the projective structure $\mathscr P_1$ is defined for any oriented non-null immersed curve in $\mathcal Q$, the constructions of $\mathscr P_0$ and $\mathscr P_2$ are based on the differential invariants and osculating properties arising from the $G_{2,2}$-invariant geometry of rolling-ball motions with twist.

Given a natural parameter $s$ and a projective parameter $u_j$ of the $j$-th kind, the Schwarzian derivative $\{u_j,s\}$ is independent of the choice of $u_j$, since the latter is determined up to M\"obius transformations. The difference between the projective structures $\mathscr P_j$ and $\mathscr P_0$ is the quadratic differential
\[
\mathscr P_j-\mathscr P_0=\{u_j,s\}(ds)^2.
\]

\begin{theorem}\label{thm:projective-curvature-torsion}
Let $\gamma:C\to\mathcal Q$ be a spacelike rolling-ball motion with twist of generic type $\mathsf T_g^\varepsilon$. Its curvature and torsion are related to the projective structures of the first and second kind by
\[
\tau_\gamma=-\{u_1,s\},\quad
\kappa_\gamma=\varepsilon(\{u_1,s\}/2-\{u_2,s\}),
\]
where $s$ is a natural parameter and $u_j$ is a projective parameter of the $j$-th kind. Equivalently,
\[
\mathscr P_1-\mathscr P_0=-\tau_\gamma\eta_\gamma^2,\quad
\mathscr P_2-(\mathscr P_0+\mathscr P_1)/2=-\varepsilon\kappa_\gamma\eta_\gamma^2.
\]
\end{theorem}

\noindent\emph{Proof.} Let $\boldsymbol A_\gamma=(\mathrm A_1,\ldots,\mathrm A_7)$ be the canonical frame of $\gamma$ and let $s$ be a natural parameter. The canonical linear system \eqref{eq:canonical-linear-system} gives
\[
\mathrm A_1'=\mathrm A_2,\,
\mathrm A_1''=\tau_\gamma\mathrm A_1-\mathrm A_7,\,
\mathrm A_4'=\varepsilon\mathrm A_3+4\mathrm A_6,\,
\mathrm A_4''=(\varepsilon\kappa_\gamma+\tau_\gamma/2)\mathrm A_4-8\varepsilon\mathrm A_5.
\]
The normalized null lifts of $\gamma$ and $\gamma^\star$ with respect to $s$ are therefore $\Gamma=\mathrm A_1$ and $\Gamma^\star=8^{-1/2}\mathrm A_4$, respectively. Moreover, $\langle\Gamma'',\Gamma''\rangle=-2\tau_\gamma$ and $\langle(\Gamma^\star)'',(\Gamma^\star)''\rangle=-2\kappa_\gamma-\varepsilon\tau_\gamma$. By the defining conditions of the projective parameters of the first and second kind, we obtain
\[
\{u_1,s\}=\langle\Gamma'',\Gamma''\rangle/2=-\tau_\gamma,\quad
\{u_2,s\}=(\varepsilon/2)\langle(\Gamma^\star)'',(\Gamma^\star)''\rangle=-\varepsilon\kappa_\gamma-\tau_\gamma/2.
\]
The assertions follow immediately. $\square$

The theorem shows that the torsion measures the discrepancy between the projective structure of the first kind and the projective structure induced by the infinitesimal strain, while the curvature measures, up to the helicity, the discrepancy between the projective structure of the second kind and the affine midpoint of the other two projective structures.

\begin{corollary}\label{cor:projective-curvature-torsion}
Let $\gamma:C\to\mathcal Q$ be a spacelike rolling-ball motion with twist of generic type. Then:

\noindent\quad (i) $\tau_\gamma\equiv0$ if and only if $\mathscr P_1=\mathscr P_0$;

\noindent\quad (ii) $\kappa_\gamma\equiv0$ if and only if $\mathscr P_2=(\mathscr P_0+\mathscr P_1)/2$;

\noindent\quad (iii) $\kappa_\gamma\equiv\tau_\gamma\equiv0$ if and only if $\mathscr P_0=\mathscr P_1=\mathscr P_2$.

In particular, the torsion vanishes identically if and only if natural parameters are projective parameters of the first kind.
\end{corollary}

In the exceptional case, the curvature admits a geometric interpretation in terms of the variation of the area form induced on the fixed isotropic plane associated with the curve.

Let $\gamma:C\to\mathcal Q$ be a rolling-ball motion with twist of type $\mathsf T_e^\epsilon$. Recall from Sec.~2.1 that its fourth osculating space is a fixed five-dimensional subspace $\mathbb W$, whose radical $L=\mathbb W^\perp$ is a canonically oriented totally isotropic two-plane. Let $\operatorname{Vol}=\mathrm E^1\wedge\cdots\wedge\mathrm E^7$ be the ambient $G_{2,2}$-invariant volume form and let $\boldsymbol A=(\mathrm A_1,\ldots,\mathrm A_7)$ be a local fifth-order frame along $\gamma$. The area element
\[
d\mathfrak A_\gamma|_{\mathrm{x}}(X,Y)=\operatorname{Vol}\bigl(\mathrm A_1|_{\mathrm{x}},\mathrm A_2|_{\mathrm{x}},\mathrm A_3|_{\mathrm{x}},X,\mathrm A_5|_{\mathrm{x}},Y,\mathrm A_7|_{\mathrm{x}}\bigr),\qquad X,Y\in L,
\]
is independent of the choice of the fifth-order frame and hence defines a map $d\mathfrak A_\gamma:C\to\Lambda^2_+L^*$, where $\Lambda^2_+L^*$ denotes the space of positive area forms on the oriented plane $L$. By construction, $d\mathfrak A_\gamma(\mathrm A_4,\mathrm A_6)=1$. Since $\Lambda^2L^*$ is a fixed one-dimensional vector space, the logarithmic derivative of $d\mathfrak A_\gamma$ with respect to $\eta_\gamma$ is intrinsically defined.

\begin{proposition}\label{prop:area-exceptional-curvature}
The exceptional curvature of $\gamma$ is related to the canonical area form $d\mathfrak A_\gamma$ by $\upsilon_\gamma\eta_\gamma=d\log(d\mathfrak A_\gamma)/5$. In particular, the exceptional curvature vanishes identically if and only if the canonical area form is constant. Moreover, the differential $\upsilon_\gamma\eta_\gamma$ is exact.
\end{proposition}

\noindent\emph{Proof.} Let $s$ be a natural parameter of $\gamma$. From the Maurer--Cartan equations of the fifth-order frame bundle (cf.~\eqref{eq:exceptional-K}), we have $\mathrm A_4'=-2\upsilon_\gamma\mathrm A_4+4\mathrm A_6$ and $\mathrm A_6'=(\epsilon/20)\mathrm A_4-3\upsilon_\gamma\mathrm A_6$. Differentiating the identity $d\mathfrak A_\gamma(\mathrm A_4,\mathrm A_6)=1$, we obtain $(d\mathfrak A_\gamma)'=5\upsilon_\gamma\,d\mathfrak A_\gamma$. Taking into account that $\eta_\gamma=ds$, we deduce the assertion. $\square$

\setcounter{majorsection}{3}
\section*{3. Periodic homogeneous rolling-ball motions with twist}
\setcounter{proposition}{0}

A rolling-ball motion with twist is said to be \emph{homogeneous} if its group of $G_{2,2}$-symmetries acts transitively on its parameter domain. Complete rolling-ball motions of conic and degenerate types are homogeneous, with symmetry groups of dimensions six and three, respectively. Conic motions are periodic, whereas degenerate motions are not.

A homogeneous rolling-ball motion is necessarily complete. Conversely, a rolling-ball motion of uniform geometric type with constant scalar differential invariants admits a complete homogeneous extension. Thus, for complete rolling-ball motions of uniform geometric type, homogeneity is equivalent to the constancy of their scalar differential invariants.

The purpose of this section is to classify periodic homogeneous rolling-ball motions with twist up to $G_{2,2}$-congruence. Since the conic case has already been described and the degenerate case admits no periodic motions, it remains to investigate the exceptional and generic types. When considering periodic homogeneous motions on circular domains, we assume that they are generically one-to-one.

\Needspace{8\baselineskip}
\subsection*{3.1. Periodicity of exceptional homogeneous rolling-ball motions}

We first consider homogeneous rolling-ball motions of exceptional geometric type $\mathsf T_e^\epsilon$, where $\epsilon\in\{-1,1\}$. Their homogeneity is characterized by the constancy of the exceptional curvature $\upsilon_\gamma$.

\begin{theorem}\label{prop:exceptional-periodic}
A homogeneous rolling-ball motion of exceptional geometric type $\mathsf T_e^\epsilon$ is periodic if and only if $\epsilon=-1$ and $\upsilon_\gamma\equiv0$. Up to $G_{2,2}$-congruence, there exists exactly one such motion. Its least positive period, with respect to the natural parameter, is $T=2\pi\sqrt5$. More precisely, in the canonical Witt $G_{2,2}$-basis, a representative of the periodic motion is given by
\[
\gamma(\sqrt5\,t)=\bigl[\bigl(\tfrac{1+\cos 2t}{2},\,\tfrac{\sqrt5}{2}\sin 2t,\,0,\,\tfrac{5\sqrt5}{3}\sin t(1-\cos t),\,0,\,\tfrac{50}{3}(1-\cos t)^2,\,\tfrac54(\cos 2t-1)\bigr)^{T}\bigr].
\]
\end{theorem}

\begin{proof}
If $\gamma$ is homogeneous and periodic, with constant exceptional curvature $\upsilon_0$ and natural period $T>0$, the exactness of $\upsilon_\gamma\eta_\gamma$ on $\mathbb R/T\mathbb Z$ (cf. Sec.~2.2) implies $0=\int_0^T\upsilon_0\,ds=\upsilon_0T$. Hence $\upsilon_0=0$.

\begingroup\emergencystretch=2em\relax
By the reconstruction result of Theorem~\ref{cor:exceptional-fundamental}, every homogeneous exceptional motion with vanishing exceptional curvature is represented, up to $G_{2,2}$-congruence, by $\gamma(s)=[\exp(sK)\mathrm E_1]$, where $K=\widetilde K_0^\epsilon$ is given by \eqref{eq:exceptional-K}. By inspection, the five-dimensional subspace $\mathbb W=\operatorname{span}\{\mathrm E_1,\mathrm E_2,\mathrm E_4,\mathrm E_6,\mathrm E_7\}$ is $K$-invariant, and $\mathrm E_1$ is a cyclic vector for $K|_{\mathbb W}$. Moreover,\par\endgroup
\[
\det(\lambda I-K|_{\mathbb W})=\lambda(\lambda^2-4\epsilon/5)(\lambda^2-\epsilon/5).
\]
By cyclicity, $\exp(TK)\mathrm E_1=c\mathrm E_1$, with $c>0$, if and only if $\exp(TK)|_{\mathbb W}=cI_{\mathbb W}$. Since $0$ is an eigenvalue of $K|_{\mathbb W}$, necessarily $c=1$. Thus, $\gamma$ is periodic with period $T$ if and only if $\exp(TK)|_{\mathbb W}=I_{\mathbb W}$.

If $\epsilon=1$, the nonzero eigenvalues of $K|_{\mathbb W}$ are real, and periodicity is impossible. If $\epsilon=-1$, the eigenvalues are $0,\ \pm\ii/\sqrt5,\ \pm2\ii/\sqrt5$. Since they are distinct, $K|_{\mathbb W}$ is semisimple, and the least positive period is $T=2\pi\sqrt5$. The trigonometric expression in the statement follows by direct evaluation of $\exp(\sqrt5\,tK)\mathrm E_1$.
\end{proof}

\Needspace{8\baselineskip}
\subsection*{3.2. Elliptic homogeneous rolling-ball motions}

We now consider homogeneous rolling-ball motions of generic geometric type $\mathsf T_g^\varepsilon$, with helicity $\varepsilon\in\{-1,1\}$. Such motions possess a uniquely determined fifth-order canonical frame and, in the homogeneous case, are characterized by two constant differential invariants, the curvature $\kappa$ and the torsion $\tau$. Up to $G_{2,2}$-congruence, every homogeneous motion of this type is represented, in its natural parameter $s$, by $\gamma(s)=[\exp(s\mathcal K_\varepsilon(\kappa,\tau))\E_1]$, where $\mathcal K_\varepsilon$ is the affine map introduced in Theorem~\ref{thm:generic-maurer-cartan}. Suppose that $\gamma$ is periodic, with period $T>0$. Since its canonical frame is uniquely determined, this frame must also be periodic. Consequently, $\exp(T\mathcal K_\varepsilon(\kappa,\tau))=I$. It follows that $\mathcal K_\varepsilon(\kappa,\tau)$ is semisimple with purely imaginary spectrum, or equivalently, that the one-parameter subgroup $\exp(s\mathcal K_\varepsilon(\kappa,\tau))$ has compact closure in $G_{2,2}$. This motivates the study of homogeneous rolling-ball motions with elliptic semisimple generators, henceforth called \emph{elliptic homogeneous rolling-ball motions}, regardless of whether they are periodic.

\begin{definition}\label{def:elliptic-domains}
For each helicity $\varepsilon\in\{-1,1\}$, the \emph{elliptic domain} $\Omega_\varepsilon\subset\mathbb R^2$ is defined as follows:
\begin{equation}\tag{3.1}\label{eq:elliptic-domains}
\maxsizebox{\linewidth}{!}{$\displaystyle
\left\{\begin{aligned}
\Omega_+&=\{(\kappa,\tau)\in\mathbb R^2:2\kappa+3\tau<0,\ \tau(2\kappa-\tau)^2<16,\ \kappa(2\kappa-9\tau)^2<-216\},\\
\Omega_-&=\{(\kappa,\tau)\in\mathbb R^2:2\kappa-3\tau>0,\ \tau(2\kappa+\tau)^2<-16,\ \kappa(2\kappa+9\tau)^2>-216\}.
\end{aligned}\right.
$}
\end{equation}
\end{definition}

\begin{unnumberedremark}
Each of the elliptic domains $\Omega_+$ and $\Omega_-$ has exactly two connected components (see Figure~\ref{fig:resonance-loci}), called its \emph{upper} and \emph{lower elliptic components}. They are denoted by
\begin{equation}\tag{3.2}\label{eq:elliptic-components}
\Omega_+^{\uparrow,\downarrow}=\Omega_+\cap\{2\kappa-9\tau\lessgtr0\},
\quad \Omega_-^{\uparrow,\downarrow}=\Omega_-\cap\{2\kappa+\tau\gtrless0\}.
\end{equation}
\end{unnumberedremark}

\begin{proposition}\label{prop:elliptic-domain}
Let $\varepsilon\in\{-1,1\}$. The homogeneous generator $\mathcal K_\varepsilon(\kappa,\tau)$ is elliptic semisimple if and only if $(\kappa,\tau)\in\Omega_\varepsilon$. Moreover, there exist two uniquely determined real-analytic functions
\[
\omega_1^\varepsilon,\omega_2^\varepsilon:\Omega_\varepsilon\longrightarrow(0,\infty),
\qquad 0<\omega_1^\varepsilon(\kappa,\tau)<\omega_2^\varepsilon(\kappa,\tau),
\]
called the \emph{fundamental spectral frequencies}, such that
\[
\maxsizebox{\linewidth}{!}{$\displaystyle
\Sp\mathcal K_\varepsilon(\kappa,\tau)=\bigl\{0,\ \pm\ii\omega_1^\varepsilon(\kappa,\tau),\ \pm\ii\omega_2^\varepsilon(\kappa,\tau),\ \pm\ii\bigl(\omega_1^\varepsilon(\kappa,\tau)+\omega_2^\varepsilon(\kappa,\tau)\bigr)\bigr\}.
$}
\]
\end{proposition}

\Needspace{10\baselineskip}
\begin{proof}
Fix $\varepsilon\in\{-1,1\}$ and $(\kappa,\tau)\in\mathbb R^2$. Let $a_\varepsilon,b_\varepsilon:\mathbb R^2\to\mathbb R$ be defined by\footnote{The auxiliary functions $a_\varepsilon$ and $b_\varepsilon$ will also be used in the analysis of resonance loci in Section~4.}
\begin{equation}\tag{3.3}\label{eq:elliptic-a-b}
a_\varepsilon(\kappa,\tau)=\varepsilon\kappa+3\tau/2,\qquad
b_\varepsilon(\kappa,\tau)=8\varepsilon-\tau(2\kappa-\varepsilon\tau)^2/2.
\end{equation}
For brevity, put $K=\mathcal K_\varepsilon(\kappa,\tau)$, $a=a_\varepsilon(\kappa,\tau)$ and $b=b_\varepsilon(\kappa,\tau)$. A direct computation gives $\det(\lambda I-K)=\lambda[\lambda^2(\lambda^2-a)^2+b]$. Moreover, from \eqref{eq:generic-K} we obtain $\det(\E_1,K\E_1,\ldots,K^6\E_1)=32(\tau-2\varepsilon\kappa)$, while on the locus $\tau=2\varepsilon\kappa$ we have $\det(\E_6,K\E_6,\ldots,K^6\E_6)=-\varepsilon$. Hence $K$ is cyclic for every $(\kappa,\tau)\in\mathbb R^2$, and its minimal and characteristic polynomials coincide.

Consequently, $K$ is elliptic semisimple if and only if the cubic polynomial $p(u)=u(u+a)^2-b$ has three distinct positive roots. By Vieta's relations, this requires $a<0$. Since the function $u\mapsto u(u+a)^2$ has a local maximum $4(-a)^3/27$ at $u=-a/3$ and a local minimum $0$ at $u=-a$, the necessary and sufficient conditions are $a<0$ and $0<b<4(-a)^3/27$. The identity $b-4(-a)^3/27=\varepsilon(8+\kappa(2\varepsilon\kappa-9\tau)^2/27)$ shows that these inequalities are equivalent to the defining inequalities of $\Omega_\varepsilon$ in \eqref{eq:elliptic-domains}.

If $(\kappa,\tau)\in\Omega_\varepsilon$, the roots $u_1,u_2,u_3$ of $p$ satisfy $0<u_1<-a/3<u_2<-a<u_3$. By Vieta's relations, $u_1+u_2+u_3=-2a$ and $u_1u_2+u_1u_3+u_2u_3=a^2$. Hence $(u_3-u_1-u_2)^2=4u_1u_2$. Since $u_3>-a>u_1+u_2$, we obtain $\sqrt{u_3}=\sqrt{u_1}+\sqrt{u_2}$. Setting $\omega_j^\varepsilon(\kappa,\tau)=\sqrt{u_j}$, $j=1,2$, yields the asserted spectrum. Their uniqueness follows from the prescribed ordering, and their real-analyticity follows from the simplicity and positivity of the roots.
\end{proof}

\begin{unnumberedremark}
The fundamental spectral frequencies and the third spectral frequency can be written as
\[
\maxsizebox{\linewidth}{!}{$\displaystyle
\left\{\begin{aligned}
\omega_j^\varepsilon(\kappa,\tau)&=\bigl(-2a_\varepsilon(\kappa,\tau)/3\,[1+\cos(\theta_\varepsilon(\kappa,\tau)+(-1)^{j+1}2\pi/3)]\bigr)^{1/2},\;j=1,2,\\
\omega_3^\varepsilon(\kappa,\tau)&:=\omega_1^\varepsilon(\kappa,\tau)+\omega_2^\varepsilon(\kappa,\tau)=\bigl(-2a_\varepsilon(\kappa,\tau)/3\,(1+\cos\theta_\varepsilon(\kappa,\tau))\bigr)^{1/2}.
\end{aligned}\right.
$}
\]
where $\theta_\varepsilon:\Omega_\varepsilon\to(0,\pi/3)$ is defined by $\theta_\varepsilon(\kappa,\tau)=3^{-1}\arccos(-1-27b_\varepsilon(\kappa,\tau)(2a_\varepsilon(\kappa,\tau)^3)^{-1})$. These expressions follow from the trigonometric solution of the cubic equation $u(-a_\varepsilon(\kappa,\tau)-u)^2=b_\varepsilon(\kappa,\tau)$.
\end{unnumberedremark}

\Needspace{8\baselineskip}
\subsection*{3.3. Normal forms and geometry of homogeneous rolling-ball motions}

Let $\boldsymbol P=(\mathrm P_1,\ldots,\mathrm P_7)$ be the standard pseudo-orthonormal
$G_{2,2}$-frame introduced in Definition~\ref{def:pseudo-orthonormal-frame}, and consider the associated
orthogonal decomposition $\mathbb R^{3,4}=\mathbb E_-\oplus\mathbb E_+$,
where $\mathbb E_-=\operatorname{span}\{\mathrm P_1,\mathrm P_2,\mathrm P_3\}$
and $\mathbb E_+=\operatorname{span}\{\mathrm P_4,\ldots,\mathrm P_7\}$.
More generally, any pseudo-orthonormal $G_{2,2}$-frame $\boldsymbol B=(\mathrm B_1,\ldots,\mathrm B_7)$
determines an analogous orthogonal decomposition, with $\mathbb E_-(\boldsymbol B)=\operatorname{span}\{\mathrm B_1,\mathrm B_2,\mathrm B_3\}$ and $\mathbb E_+(\boldsymbol B)=\operatorname{span}\{\mathrm B_4,\ldots,\mathrm B_7\}$. Given a rolling-ball motion
$\gamma:I\to\mathcal Q$, let $\Gamma=\Gamma_-+\Gamma_+$ be its unique
positive null lift whose components in this decomposition satisfy $\langle\Gamma_-,\Gamma_-\rangle=-1$ and
$\langle\Gamma_+,\Gamma_+\rangle=1$. We call $\Gamma$ the
\emph{spherically normalized null lift} of $\gamma$ relative to
$\boldsymbol B$, and its components $\gamma_-=\Gamma_-$ and
$\gamma_+=\Gamma_+$ the \emph{spherical components} of $\gamma$
relative to $\boldsymbol B$.

The stabilizer of the decomposition associated with $\boldsymbol P$ in $G_{2,2}$ is
\[
K_{\boldsymbol P}=\bigl\{g\in G_{2,2}:g(\mathbb E_-)=\mathbb E_-,\quad
g(\mathbb E_+)=\mathbb E_+\bigr\}.
\]
It is a maximal compact subgroup, isomorphic to $SO(4)$
(cf.~\cite[Sec.~5 and Appendix~A]{BorMontgomery2009}). Under the
quaternionic identification
$K_{\boldsymbol P}\simeq(S^3\times S^3)/\{\pm(1,1)\}$, its action on
$\mathcal Q\simeq S^2\times S^3$, in the coordinates associated with
$\boldsymbol P$, is given by
$[\mathtt a,\mathtt b]\cdot(\mathtt P,\mathtt p)
=\bigl(\mathtt a\mathtt P\mathtt a^{-1},
\mathtt a\mathtt p\mathtt b^{-1}\bigr)$.

For each helicity $\varepsilon\in\{-1,1\}$ and every
$(\kappa,\tau)\in\Omega_\varepsilon$, let
\[
\mathbb V_j^\varepsilon(\kappa,\tau)
=\ker\bigl(\mathcal K_\varepsilon(\kappa,\tau)^2
+\omega_j^\varepsilon(\kappa,\tau)^2 I\bigr),\qquad j=1,2,3,
\]
denote the three real spectral planes of $\mathcal K_\varepsilon(\kappa,\tau)$.

\begin{lemma}\label{lem:negative-plane}
Exactly one of the three spectral planes
$\mathbb V_j^\varepsilon(\kappa,\tau)$ is negative definite, and the
remaining two are positive definite. The negative spectral plane is
determined by the connected component of $\Omega_\varepsilon$ as follows:
\[
\maxsizebox{\linewidth}{!}{$\displaystyle
\begin{array}{c|c|c}
\text{Elliptic component}&\text{Negative plane}&\text{Frequency}\\\hline
(\kappa,\tau)\in\Omega_+^\uparrow
&\mathbb V_2^+(\kappa,\tau)&\omega_2^+(\kappa,\tau)\\
(\kappa,\tau)\in\Omega_+^\downarrow
&\mathbb V_1^+(\kappa,\tau)&\omega_1^+(\kappa,\tau)\\
(\kappa,\tau)\in\Omega_-^\uparrow
&\mathbb V_3^-(\kappa,\tau)&\omega_3^-(\kappa,\tau)\\
(\kappa,\tau)\in\Omega_-^\downarrow
&\mathbb V_2^-(\kappa,\tau)&\omega_2^-(\kappa,\tau)
\end{array}
$}
\]
\end{lemma}
\begin{proof}
Fix $\varepsilon\in\{-1,1\}$ and $(\kappa,\tau)\in\Omega_\varepsilon$.
Let $\Pi_j^\varepsilon(\kappa,\tau)$ denote the orthogonal spectral
projector onto $\mathbb V_j^\varepsilon(\kappa,\tau)$, $j=1,2,3$.
Since $\mathcal K_\varepsilon(\kappa,\tau)$ is skew-symmetric with respect
to $\langle-,-\rangle$ and has simple purely imaginary spectrum,
its real spectral decomposition is orthogonal and each spectral plane is definite.
The signature $(3,4)$ implies that precisely one of these planes is
negative definite; the one-dimensional kernel of
$\mathcal K_\varepsilon(\kappa,\tau)$ is also negative definite.
To determine which plane is negative, observe that
$\langle\E_1,\mathcal K_\varepsilon(\kappa,\tau)^2\E_1\rangle=-1$,
$\langle\E_1,\mathcal K_\varepsilon(\kappa,\tau)^4\E_1\rangle=-2\tau$,
and $\langle\E_1,\mathcal K_\varepsilon(\kappa,\tau)^6\E_1\rangle=-4\tau^2$.
Applying Lagrange interpolation (cf.~\cite{Higham2008}, Eq.~(1.9), p.~6)
to the spectrum of $-\mathcal K_\varepsilon(\kappa,\tau)^2$, we obtain
\begin{equation}\tag{3.4}\label{eq:homogeneous-spectral-projection}
\bigl\langle\Pi_j^\varepsilon(\kappa,\!\tau)\E_1,\,\Pi_j^\varepsilon(\kappa,\!\tau)\E_1\bigr\rangle
=\frac{1}{\omega_j^\varepsilon(\kappa,\!\tau)^2}
\prod_{\substack{h=1\\h\ne j}}^3
\frac{\omega_h^\varepsilon(\kappa,\!\tau)^2+2\tau}
{\omega_j^\varepsilon(\kappa,\!\tau)^2-\omega_h^\varepsilon(\kappa,\!\tau)^2},
\qquad j=1,2,3.
\end{equation}
Let $a=a_\varepsilon(\kappa,\tau)$ and $b=b_\varepsilon(\kappa,\tau)$ be as in
\eqref{eq:elliptic-a-b}, and let $u_j=\omega_j^\varepsilon(\kappa,\tau)^2$,
$j=1,2,3$, be the roots of $p(u)=u(u+a)^2-b$. As shown in Sec.~3.2,
$0<u_1<-a/3<u_2<-a<u_3$. By \eqref{eq:elliptic-a-b}, we have
$p(-2\tau)=-8\varepsilon$. The defining inequalities of the four elliptic
components in \eqref{eq:elliptic-domains} and \eqref{eq:elliptic-components} yield
\[
\begin{array}{c|c|c}
\text{Elliptic component}&\text{Inequality}&\text{Position of }-2\tau\\ \hline
\Omega_+^\uparrow&-2\tau<-a/3&-2\tau<u_1\\
\Omega_+^\downarrow&-2\tau>-a/3&u_2<-2\tau<u_3\\
\Omega_-^\uparrow&-2\tau<-a&u_1<-2\tau<u_2\\
\Omega_-^\downarrow&-2\tau>-a&u_3<-2\tau
\end{array}
\]
where the last column follows from the sign of $p(-2\tau)$.
Hence the sign patterns of the factors $u_j+2\tau$, $j=1,2,3$, on the
four elliptic components are, respectively, $(+,+,+)$, $(-,-,+)$,
$(-,+,+)$, and $(-,-,-)$. By \eqref{eq:homogeneous-spectral-projection}, the corresponding sign patterns of
$\langle\Pi_j^\varepsilon(\kappa,\tau)\E_1,\Pi_j^\varepsilon(\kappa,\tau)\E_1\rangle$
are $(+,-,+)$, $(-,+,+)$, $(+,+,-)$, and $(+,-,+)$. This proves the assertion.
\end{proof}

\begin{definition}\label{def:homogeneous-geometric-frequencies}
Let $\varepsilon\in\{-1,1\}$. Let $j_-^\varepsilon:\Omega_\varepsilon\to\{1,2,3\}$ be the locally
constant function assigning to each $(\kappa,\tau)\in\Omega_\varepsilon$
the index of the unique negative-definite spectral plane
(cf.~Lemma~\ref{lem:negative-plane}), and set
$j_+^\varepsilon(\kappa,\tau)=\max\bigl(\{1,2,3\}\setminus
\{j_-^\varepsilon(\kappa,\tau)\}\bigr)$\footnote{Explicitly, on the
components $\Omega_+^\uparrow$, $\Omega_+^\downarrow$,
$\Omega_-^\uparrow$, and $\Omega_-^\downarrow$, respectively, the
pairs $(j_-^\varepsilon,j_+^\varepsilon)$ take the values $(2,3)$,
$(1,3)$, $(3,2)$, and $(2,3)$, while the corresponding geometric
frequencies $(\alpha^\varepsilon,\beta^\varepsilon)$ are
$(-\omega_1^+,\omega_3^+)$, $(-\omega_2^+,\omega_3^+)$,
$(\omega_1^-,\omega_2^-)$, and $(-\omega_1^-,\omega_3^-)$}.
The \emph{geometric frequencies} are the functions
$\alpha^\varepsilon,\beta^\varepsilon:\Omega_\varepsilon\to\mathbb R$
defined by
\begin{equation}\tag{3.5}\label{eq:homogeneous-alpha-beta}
\alpha^\varepsilon(\kappa,\tau)
=\omega_{j_-^\varepsilon(\kappa,\tau)}^\varepsilon(\kappa,\tau)
-\omega_{j_+^\varepsilon(\kappa,\tau)}^\varepsilon(\kappa,\tau),\quad
\beta^\varepsilon(\kappa,\tau)
=\omega_{j_+^\varepsilon(\kappa,\tau)}^\varepsilon(\kappa,\tau).
\end{equation}
They are real-analytic on $\Omega_\varepsilon$ and satisfy
$0<|\alpha^\varepsilon(\kappa,\tau)|<\beta^\varepsilon(\kappa,\tau)$ and
$2\alpha^\varepsilon(\kappa,\tau)+\beta^\varepsilon(\kappa,\tau)\ne0$.
\end{definition}

\begin{theorem}\label{prop:quaternionic-form}
Let $\gamma:I\to\mathcal Q$ be a homogeneous rolling-ball motion of geometric
type $\mathsf T_g^\varepsilon$, parametrized by its natural parameter $s$,
with constant differential invariants $(\kappa,\tau)\in\Omega_\varepsilon$.
Then there exists a unique pseudo-orthonormal $G_{2,2}$-frame
$\boldsymbol B_\gamma=(\mathrm B_1^\gamma,\ldots,\mathrm B_7^\gamma)$
of $\mathbb R^{3,4}$ such that the spherical components
$(\gamma_-,\gamma_+)$, relative to $\boldsymbol B_\gamma$, admit the
following parametrizations:
\begingroup\small
\begin{equation}\tag{3.6}\label{eq:homogeneous-spherical-normal-form}
\left\{\begin{aligned}
\gamma_-(s)&=\delta d^{-1}\bigl[3(\alpha+\beta)\mathrm B_1^\gamma-(\beta-\alpha)(\cos\psi\,\mathrm B_1^\gamma+\sin\psi(\cos((\alpha+\beta)s)\mathrm B_2^\gamma+\sin((\alpha+\beta)s)\mathrm B_3^\gamma))\bigr],\\
\gamma_+(s)&=\cos(\psi/2)(\cos(\alpha s)\mathrm B_4^\gamma+\sin(\alpha s)\mathrm B_5^\gamma)-\sin(\psi/2)(\cos(\beta s)\mathrm B_6^\gamma+\sin(\beta s)\mathrm B_7^\gamma).
\end{aligned}\right.
\end{equation}\endgroup
Here $\alpha=\alpha^\varepsilon(\kappa,\tau)$ and
$\beta=\beta^\varepsilon(\kappa,\tau)$ are the geometric frequencies
defined by~\eqref{eq:homogeneous-alpha-beta}, while $\psi\in(0,\pi)$
and $d>0$ are given by
\begin{equation}\tag{3.7}\label{eq:homogeneous-psi}
\begin{aligned}
\psi&=2\arctan
\bigl(\bigl|\alpha(2\alpha+\beta)(\alpha^2+2\tau)\bigr|^{1/2}
\bigl|\beta(\alpha+2\beta)(\beta^2+2\tau)\bigr|^{-1/2}\bigr),\\[6pt]
d&=\sqrt{9(\alpha+\beta)^2+(\beta-\alpha)^2
-6(\alpha+\beta)(\beta-\alpha)\cos\psi},
\end{aligned}
\end{equation}
while $\delta=-1$ on $\Omega_+^\uparrow$ and $\delta=+1$ on the other
three connected components.
\end{theorem}

\begin{proof}
By Theorem~\ref{prop:canonical-frame}, up to $G_{2,2}$-congruence, we may
assume that $\gamma(s)=[\exp(s\mathcal K_\varepsilon(\kappa,\tau))\mathrm E_1]$.
Let $\xi_\varepsilon(\kappa,\tau)\in\mathfrak g_{2,2}$ be the
infinitesimal generator represented by the matrix
$\mathcal K_\varepsilon(\kappa,\tau)$ in the standard Witt $G_{2,2}$-frame
$\boldsymbol E$. Since $\xi_\varepsilon(\kappa,\tau)$ is elliptic
semisimple, the closure of the one-parameter subgroup
$\exp\bigl(\mathbb R\xi_\varepsilon(\kappa,\tau)\bigr)$ is compact.

By conjugacy of maximal compact subgroups, there exists $g\in G_{2,2}$ such that
$\eta_\varepsilon(\kappa,\tau)=\operatorname{Ad}_{g^{-1}}\xi_\varepsilon(\kappa,\tau)$
belongs to the Lie algebra $\mathfrak k_{\boldsymbol P}$ of $K_{\boldsymbol P}$.
Under the identification $\mathfrak k_{\boldsymbol P}\simeq\mathfrak{so}(4)\simeq
\operatorname{Im}\mathbb H\oplus\operatorname{Im}\mathbb H$, the adjoint action
of $K_{\boldsymbol P}$ is given by independent quaternionic conjugations.
We may therefore choose $g$ so that $\eta_\varepsilon(\kappa,\tau)$ corresponds
to $(\mathrm iU,\mathrm iV)$, with $U,V\geq0$. The case $U=0$ would give a kernel
of dimension at least three, and $V=0$ would give coincident positive-plane
rotation frequencies, both contrary to the spectral assumptions. Thus $U,V>0$.

In the coordinates associated with the frame $\boldsymbol B=g\boldsymbol P$,
the one-parameter subgroup generated by $\xi_\varepsilon(\kappa,\tau)$ acts on
$\mathcal Q\simeq S^2\times S^3$ by
$(\mathtt P,\mathtt p)\longmapsto
\bigl(e^{\mathrm iUs}\mathtt P e^{-\mathrm iUs},
e^{\mathrm iUs}\mathtt p e^{-\mathrm iVs}\bigr)$.
It fixes the $\mathrm i$-axis and rotates $\operatorname{span}\{\mathrm j,\mathrm k\}$
with frequency $2U$, while its signed frequencies on the two complex lines of
$\mathbb H=\mathbb C\oplus\mathbb C\mathrm j$ are $U-V$ and $U+V$, respectively.
The negative spectral plane has frequency $2U$, and $U+V>|U-V|$.
By Lemma~\ref{lem:negative-plane} and \eqref{eq:homogeneous-alpha-beta}, we have $\beta=U+V$ and
$\alpha=2U-\beta=U-V$. In the frame $\boldsymbol B$, the generator is thus represented
by $\operatorname{diag}(0,(\alpha+\beta)J,\alpha J,\beta J)$, where
$J=\mathbf e_{21}-\mathbf e_{12}$. The homogeneous curve is represented by
$\mathtt P(s)=e^{\mathrm i(\alpha+\beta)s/2}\mathtt P_0e^{-\mathrm i(\alpha+\beta)s/2}$ and
$\mathtt p(s)=e^{\mathrm i(\alpha+\beta)s/2}\mathtt p_0e^{-\mathrm i(\beta-\alpha)s/2}$.

We first determine the positive component $\mathtt p(s)$. Among the
orthogonal spectral projectors $\Pi_j^\varepsilon(\kappa,\tau)$,
$j=1,2,3$, introduced in the proof of Lemma~\ref{lem:negative-plane},
let $\Pi_\alpha$ and $\Pi_\beta$ denote those onto the two positive
spectral planes associated with the frequencies $|\alpha|$ and $\beta$,
respectively.

By \eqref{eq:homogeneous-spectral-projection}, the quantities $q_\alpha=\langle\Pi_\alpha\mathrm E_1,\Pi_\alpha\mathrm E_1\rangle$ and $q_\beta=\langle\Pi_\beta\mathrm E_1,\Pi_\beta\mathrm E_1\rangle$ are strictly positive. The spherical normalization determines a unique angle $\psi\in(0,\pi)$ such that $\cos^2(\psi/2)=q_\alpha(q_\alpha+q_\beta)^{-1}$ and $\sin^2(\psi/2)=q_\beta(q_\alpha+q_\beta)^{-1}$. In particular, $\tan^2(\psi/2)=q_\beta q_\alpha^{-1}$. Substituting \eqref{eq:homogeneous-spectral-projection} and simplifying, we obtain $\tan^2(\psi/2)=-\alpha(2\alpha+\beta)(\alpha^2+2\tau)\bigl(\beta(\alpha+2\beta)(\beta^2+2\tau)\bigr)^{-1}$, which yields the expression for $\psi$ in \eqref{eq:homogeneous-psi}.

The residual action of the compact Cartan subgroup allows us to
normalize the phases of the two complex components independently.
Hence we may take $\mathtt p_0=\cos(\psi/2)+\sin(\psi/2)\mathrm k$.
We denote the resulting frame by $\boldsymbol B_\gamma$. It follows that $\mathtt p(s)=\cos(\psi/2)e^{\mathrm i\alpha s}
+\mathrm i\sin(\psi/2)e^{\mathrm i\beta s}\mathrm j$.
Expanding the quaternionic exponentials, we obtain
\[
\mathtt p(s)=\cos(\psi/2)(\cos(\alpha s)+\mathrm i\sin(\alpha s))
+\sin(\psi/2)(\cos(\beta s)\mathrm k-\sin(\beta s)\mathrm j).
\]
Recalling that the ordered quaternionic basis
$(1,\mathrm i,-\mathrm k,\mathrm j)$ corresponds to
$(\mathrm B_4^\gamma,\mathrm B_5^\gamma,\mathrm B_6^\gamma,
\mathrm B_7^\gamma)$, we recover the parametrization of $\gamma_+$
in \eqref{eq:homogeneous-spherical-normal-form}.

We next determine $\mathtt P(s)$. In view of the tangency
condition~\eqref{eq:rolling-quaternionic-tangency}, we compute
\[
\mathtt p'\mathtt p^{-1}
=((\alpha+\beta)/2)\mathrm i
-((\beta-\alpha)/2)\mathtt p\mathrm i\mathtt p^{-1},
\]
while
$\mathtt P'\mathtt P=(\alpha+\beta)(\langle\mathrm i,\mathtt P\rangle\mathtt P-\mathrm i)$.
Consequently,
\[
3(\alpha+\beta)\mathrm i
-(\beta-\alpha)\mathtt p\mathrm i\mathtt p^{-1}
=2\bigl((\alpha+\beta)\langle\mathrm i,\mathtt P\rangle
+\lambda\bigr)\mathtt P.
\]
By the explicit expression for $\mathtt p(s)$,
\[
\mathtt p(s)\mathrm i\mathtt p(s)^{-1}
=\cos\psi\,\mathrm i
+\sin\psi\bigl(\cos((\alpha+\beta)s)\mathrm j
+\sin((\alpha+\beta)s)\mathrm k\bigr).
\]
Thus the imaginary quaternion
$\mathtt w(s)=3(\alpha+\beta)\mathrm i
-(\beta-\alpha)\mathtt p(s)\mathrm i\mathtt p(s)^{-1}$
has constant norm
\[
|\mathtt w(s)|^2
=9(\alpha+\beta)^2+(\beta-\alpha)^2
-6(\alpha+\beta)(\beta-\alpha)\cos\psi=d^2.
\]
Since $\beta-\alpha>0$ and $0<\psi<\pi$, we have $d>0$.
The preceding proportionality relation implies
$\mathtt P(s)=\delta\mathtt w(s)/d$, where $\delta\in\{-1,1\}$.
The sign is constant along the connected parameter interval. Expanding
$\mathtt w(s)$ yields the asserted expression for $\gamma_-$. It
remains to determine $\delta$ using the intrinsic orientation. Let
\[
\mathrm H=3(\alpha+\beta)^2+(\beta-\alpha)^2
-4(\alpha+\beta)(\beta-\alpha)\cos\psi.
\]
From the preceding identities, we obtain $2\lambda=\delta d-2(\alpha+\beta)\langle\mathrm i,\mathtt P\rangle=\delta\mathrm H/d$. By the identity $\Gamma\times_\varphi\Gamma'=\lambda\Gamma$ established in Sec.~1.2, applied to the null lift $\Gamma=\gamma_-+\gamma_+$ spherically normalized relative to $\boldsymbol B_\gamma$, the intrinsic orientation (cf.~Sec.~2.1) implies $\lambda>0$. Hence $\delta=\operatorname{sgn}(\mathrm H)$.
Since $\cos\psi=(q_\alpha-q_\beta)/(q_\alpha+q_\beta)$, the definition
of $\mathrm H$ yields
\[
(q_\alpha+q_\beta)\mathrm H
=4\alpha(2\alpha+\beta)q_\alpha+4\beta(\alpha+2\beta)q_\beta.
\]
Substituting the spectral projector formula \eqref{eq:homogeneous-spectral-projection} and simplifying, we obtain
\[
(q_\alpha+q_\beta)\mathrm H
=4((\alpha+\beta)^2+2\tau)\alpha^{-1}\beta^{-1}.
\]
Since $q_\alpha+q_\beta>0$ and $\beta>0$, it follows that
$\delta=\operatorname{sgn}\bigl(\alpha((\alpha+\beta)^2+2\tau)\bigr)$.
Recalling that $\alpha+\beta=\omega_{j_-^\varepsilon}^\varepsilon(\kappa,\tau)$,
the sign patterns of the factors $u_j+2\tau$ obtained in the proof of
Lemma~\ref{lem:negative-plane}, together with \eqref{eq:homogeneous-alpha-beta}, give $\delta=-1$ on
$\Omega_+^\uparrow$ and $\delta=+1$ on the other three elliptic components.

Finally, suppose that $\boldsymbol B_\gamma$ and
$\widetilde{\boldsymbol B}_\gamma$ are two pseudo-orthonormal
$G_{2,2}$-frames satisfying \eqref{eq:homogeneous-spherical-normal-form}. The unique element $h\in G_{2,2}$
such that $\widetilde{\boldsymbol B}_\gamma=h\boldsymbol B_\gamma$ fixes
$\gamma$ pointwise. By Theorem~\ref{prop:canonical-frame}, $h=I$, which
proves the uniqueness of $\boldsymbol B_\gamma$.
\end{proof}

\begin{definition}\label{def:homogeneous-adapted-basis}
Let $\gamma:I\to\mathcal Q$ be as in Theorem~\ref{prop:quaternionic-form}. The unique pseudo-orthonormal
$G_{2,2}$-frame $\boldsymbol B_\gamma$ furnished by
Theorem~\ref{prop:quaternionic-form} is called the \emph{adapted frame}
of $\gamma$. The angle $\psi_\gamma=\psi\in(0,\pi)$ defined by \eqref{eq:homogeneous-psi}
is called the \emph{Hopf angle} of $\gamma$, while the angle
$\vartheta_\gamma\in(0,\pi)$, uniquely determined by
\begin{equation}\tag{3.8}\label{eq:homogeneous-colatitude}
\cos\vartheta_\gamma
=\delta d^{-1}\bigl(3(\alpha+\beta)-(\beta-\alpha)\cos\psi_\gamma\bigr),
\end{equation}
is called its \emph{colatitude}. By \eqref{eq:homogeneous-psi} and \eqref{eq:homogeneous-colatitude},
$\sin\vartheta_\gamma=(\beta-\alpha)d^{-1}\sin\psi_\gamma>0$.
We say that $\gamma$ is in
\emph{symmetric configuration} if $\boldsymbol B_\gamma=\boldsymbol P$,
where $\boldsymbol P$ is the standard pseudo-orthonormal $G_{2,2}$-frame.
\end{definition}

\noindent\textbf{Remark.} Under the kinematic reconstruction map
$\mathcal R$ defined in \eqref{eq:kinematic-reconstruction}, a homogeneous
rolling-ball motion $\gamma$ in symmetric configuration describes the rolling
of the moving unit sphere along a circle of the fixed sphere of radius
$3$. More precisely, the contact point $X(s)=3\mathtt P(s)$ travels
uniformly along the \emph{contact circle}
$C_\gamma=\{X\in S^2(3):\langle X,\mathrm i\rangle=3\cos\vartheta_\gamma\}$,
whose Euclidean radius is $3\sin\vartheta_\gamma$. The angular
velocity of the contact point about the fixed $\mathrm i$-axis is
$\alpha+\beta>0$. Moreover, the twist is constant and, by the proof of
Theorem~\ref{prop:quaternionic-form}, strictly positive:
\begin{equation}\tag{3.9}\label{eq:homogeneous-twist-speed}
\chi_\gamma=\langle\mathtt\omega,\mathtt P\rangle
=\delta d-2(\alpha+\beta)\cos\vartheta_\gamma>0.
\end{equation}

\begin{center}
\begin{minipage}{\linewidth}
\centering
\includegraphics[height=0.48\linewidth]{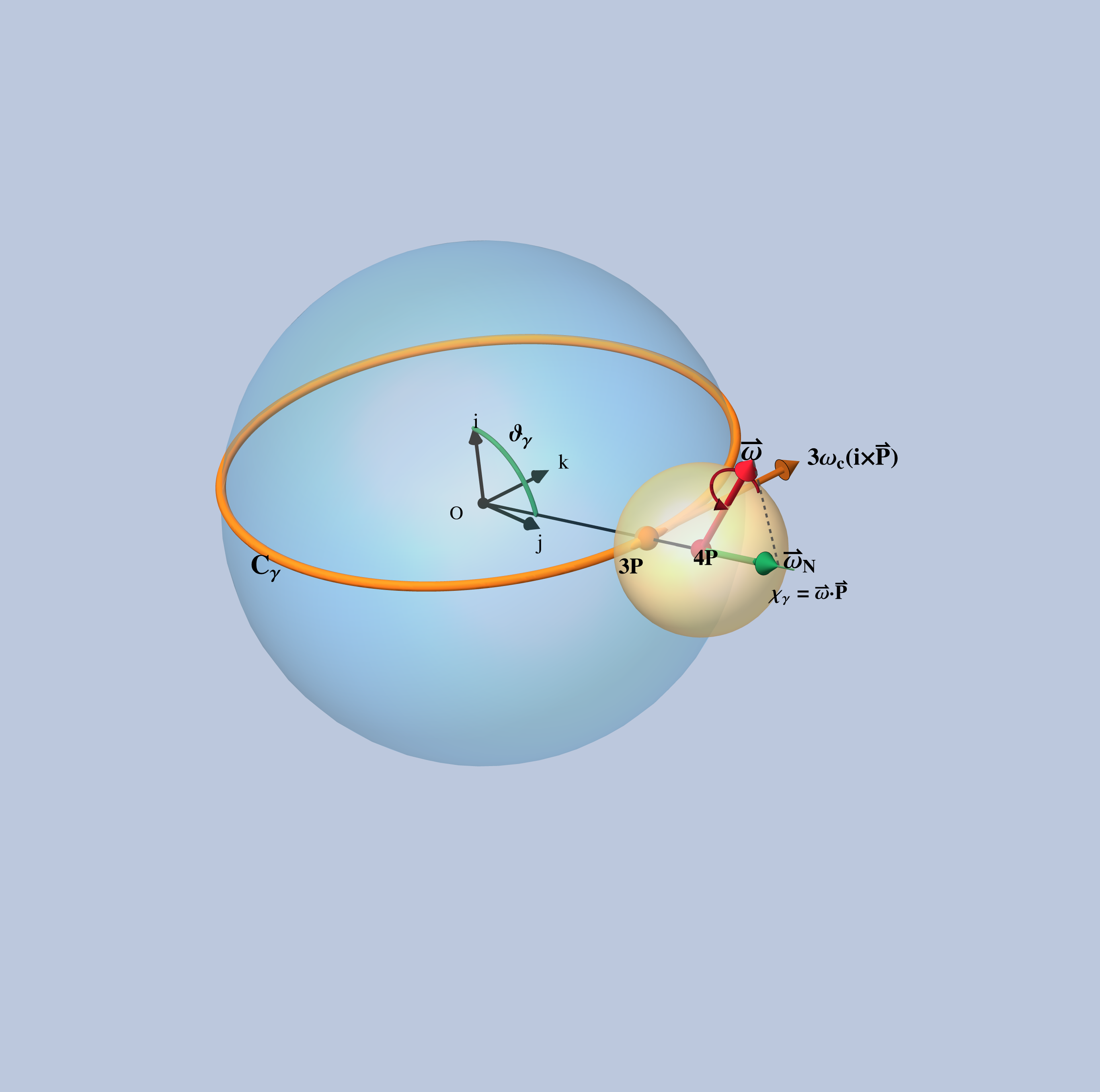}
\captionof{figure}{A periodic homogeneous rolling-ball motion with twist in symmetric configuration, with characteristic numbers $(m,n)=(-2,3)$ (see Theorem~\ref{prop:periodic-frequency}) and differential invariants $(\kappa,\tau)=273^{-1/3}(-11/2,-15)\in\Omega_+^\downarrow$, corresponding to $t=1/7$ in \eqref{eq:resonance-algebraic-parametrization}. The Hopf angle and colatitude satisfy $\cos\psi_\gamma=11/25$ and $\cos\vartheta_\gamma=2/\sqrt{130}$. The contact circle is shown in orange, the velocity of the travelling contact point in dark orange, the angular velocity of the moving sphere in red, and its normal component in green.}
\label{fig:homogeneous-rolling-kinematics}
\end{minipage}
\end{center}

\medskip
\noindent\textbf{Remark.} The adapted frame is $G_{2,2}$-equivariant, that is,
$\boldsymbol B_{g\cdot\gamma}=g\boldsymbol B_\gamma$ for every $g\in G_{2,2}$.
Every $G_{2,2}$-congruence class of naturally parametrized motions as in
Theorem~\ref{prop:quaternionic-form} therefore contains a unique representative
in symmetric configuration.

We now characterize the periodic homogeneous rolling-ball motions in terms
of the geometric frequencies $\alpha,\beta$ defined in \eqref{eq:homogeneous-alpha-beta}.

\begin{theorem}\label{prop:periodic-frequency}
Let $\gamma:I\to\mathcal Q$ be as in Theorem~\ref{prop:quaternionic-form}.
Then $\gamma$ is periodic if and only if $\alpha/\beta\in\mathbb Q$. In this case, there exists a unique
pair of relatively prime integers $(m_\gamma,n_\gamma)$, with
$n_\gamma>0$, such that $\alpha/\beta=m_\gamma/n_\gamma$. The integers
$m_\gamma,n_\gamma$ are called the \emph{characteristic numbers} of
$\gamma$. They satisfy $m_\gamma\ne0$, $n_\gamma>|m_\gamma|$ and
$2m_\gamma+n_\gamma\ne0$.
Moreover, the minimal period of $\gamma$ is
\begin{equation}\tag{3.10}\label{eq:homogeneous-minimal-period}
L=2\pi n_\gamma\beta^{-1}.
\end{equation}
\end{theorem}
\begin{proof}
By \eqref{eq:homogeneous-spherical-normal-form}, since $0<\psi_\gamma<\pi$, both orthogonal components of
$\gamma_+$ are nonzero. Consequently, $\gamma_+$ is periodic if and
only if there exists $L>0$ such that $\alpha L\in2\pi\mathbb Z$ and
$\beta L\in2\pi\mathbb Z$, which is equivalent to
$\alpha/\beta\in\mathbb Q$. By \eqref{eq:homogeneous-spherical-normal-form}, the negative spherical component
$\gamma_-$ has angular frequency $\alpha+\beta$. Thus every period of
$\gamma_+$ is also a period of $\gamma_-$, proving that $\gamma$ is
periodic if and only if $\alpha/\beta\in\mathbb Q$. Writing
$\alpha/\beta=m_\gamma/n_\gamma$ in lowest terms, with
$n_\gamma>0$, gives the minimal period~\eqref{eq:homogeneous-minimal-period}.
Finally, the restrictions on $\alpha,\beta$ in Definition~\ref{def:homogeneous-geometric-frequencies}
imply $m_\gamma\ne0$, $n_\gamma>|m_\gamma|$ and $2m_\gamma+n_\gamma\ne0$.
\end{proof}

The rationality condition $\alpha/\beta\in\mathbb Q$ will be referred
to as the \emph{resonance condition} for the geometric frequencies.

\begin{definition}\label{def:admissible-characteristic-numbers}
A pair of relatively prime integers $(m,n)$, with $n>0$, is said to be a
pair of \emph{admissible characteristic numbers} for an elliptic component
$\Omega_\varepsilon^\nu$, $\nu\in\{\uparrow,\downarrow\}$, if its ratio $m/n$
belongs to the corresponding interval in the following table:
\begin{equation}\tag{3.11}\label{eq:admissible-characteristic-ratios}
\begin{array}{c|c}
\text{Elliptic component}&\text{Admissible characteristic ratio}\\ \hline
\Omega_+^\uparrow&-1/2<m/n<0\\
\Omega_+^\downarrow&-1<m/n<-1/2\\
\Omega_-^\uparrow&0<m/n<1\\
\Omega_-^\downarrow&-1/2<m/n<0
\end{array}
\end{equation}
\end{definition}

By Definition~\ref{def:homogeneous-geometric-frequencies} and the ordering
$0<\omega_1^\varepsilon<\omega_2^\varepsilon<\omega_3^\varepsilon
=\omega_1^\varepsilon+\omega_2^\varepsilon$, the characteristic numbers of a
periodic homogeneous rolling-ball motion are admissible for the elliptic
component containing its differential invariants. In Sec.~4.1, we will
show that every admissible pair is realized by a one-parameter family of
periodic homogeneous rolling-ball motions.

\Needspace{12\baselineskip}
\begin{remark}\label{rem:periodic-spin}
The double covering $\mathcal R:\mathcal Q\to M_*$ distinguishes
two types of periodic physical motions, which we call \emph{spin-1}
and \emph{spin-1/2}, according to whether their lifts to $\mathcal Q$
close after one or two traversals of the physical period. For a periodic
homogeneous rolling-ball motion $\gamma$ in symmetric configuration,
the spin-1/2 case occurs precisely when both characteristic numbers
$m_\gamma,n_\gamma$ are odd. In this case, the least physical period
is $L/2$, where $L$ is the least period given in
Theorem~\ref{prop:periodic-frequency}. Otherwise, the motion is of
spin-1 type and its least physical period is $L$. Indeed, by \eqref{eq:homogeneous-spherical-normal-form}, the
translation $s\mapsto s+L/2$ induces the nontrivial deck transformation
$(\mathtt P,\mathtt p)\mapsto(\mathtt P,-\mathtt p)$ if and only if both
$m_\gamma$ and $n_\gamma$ are odd.
\end{remark}

\medskip
In view of Definition~\ref{def:homogeneous-adapted-basis}, we may study
the geometry of homogeneous rolling-ball motions up to $G_{2,2}$-congruence
in symmetric configuration. We identify the unit sphere of
$\mathbb E_- =\operatorname{span}\{\mathrm P_1,\mathrm P_2,\mathrm P_3\}$
with $S^2$ and the unit
sphere of $\mathbb E_+=\operatorname{span}\{\mathrm P_4,\ldots,\mathrm P_7\}$
with $S^3$.

\begin{definition}\label{def:clifford-torus}
Let $\pi_{\mathrm{cl}}:\mathtt p\in S^3\longmapsto
\mathtt p\mathrm i\mathtt p^{-1}\in S^2$ be the
\emph{Clifford projection} (or \emph{Hopf fibration}). A
\emph{Clifford torus} in $S^3$ is the inverse image of a circle in
$S^2$ under $\pi_{\mathrm{cl}}$. Writing
$\mathbb H=\mathbb C\oplus\mathbb C\mathrm j$, with
$\mathtt p=z_1+z_2\mathrm j$, the circle
$C_\psi=\{\mathtt P\in S^2:\langle\mathtt P,\mathrm i\rangle=\cos\psi\}$,
$0<\psi<\pi$, gives rise to the Clifford torus
\[
\mathfrak T_\psi=\left\{(z_1,z_2)\in S^3:
|z_1|=\cos(\psi/2),\quad
|z_2|=\sin(\psi/2)\right\}.
\]
The family $\{\mathfrak T_\psi\}_{0<\psi<\pi}$, together with the two
singular circles $\mathfrak T_0=S^1\times\{0\}$ and
$\mathfrak T_\pi=\{0\}\times S^1$, forms the standard
isoparametric foliation of $S^3$ \cite{CecilRyan2025},
whose two singular leaves constitute the standard Hopf link
\cite{Lyons2003}.
\end{definition}

\begin{theorem}\label{prop:toric-homology}
Let $\gamma$ be as in Theorem~\ref{prop:quaternionic-form}, in symmetric
configuration, with Hopf angle $\psi_\gamma$ and colatitude $\vartheta_\gamma$.
Its negative spherical component $\gamma_-$ parametrizes the \emph{normalized contact circle}
$C_{\vartheta_\gamma}=\{\mathtt P\in S^2:\langle\mathtt P,\mathrm i\rangle=\cos\vartheta_\gamma\}$,
while its positive spherical component $\gamma_+$ is a geodesic of the flat
Clifford torus $\mathfrak T_{\psi_\gamma}$. The Clifford projection
$\pi_{\mathrm{cl}}\circ\gamma_+$ parametrizes the circle $C_{\psi_\gamma}$.
Both circle parametrizations have minimal period $2\pi/(\alpha+\beta)$.
In quaternionic coordinates, the two spherical components are related by
\[
\gamma_-(s)=\frac{\delta}{d}\bigl(3(\alpha+\beta)\mathrm i
-(\beta-\alpha)\pi_{\mathrm{cl}}(\gamma_+(s))\bigr).
\]
If $\gamma$ is periodic, with characteristic numbers $(m_\gamma,n_\gamma)$
and minimal period $L$, the induced map
$\gamma_+:\mathbb R/L\mathbb Z\to\mathfrak T_{\psi_\gamma}$ is an embedding
whose image is a torus knot of type $(m_\gamma,n_\gamma)$ and whose free homotopy
class is $(m_\gamma,n_\gamma)\in\pi_1(\mathfrak T_{\psi_\gamma})\simeq\mathbb Z^2$.
The induced maps $\gamma_-$ and $\pi_{\mathrm{cl}}\circ\gamma_+$ have degree
$m_\gamma+n_\gamma$, with both circles oriented by positive rotation about
$\mathrm i$. If $\gamma$ is not periodic, $\gamma_+$ is nonclosed and dense
in $\mathfrak T_{\psi_\gamma}$.
\end{theorem}
\begin{proof}
By \eqref{eq:homogeneous-spherical-normal-form} and \eqref{eq:homogeneous-colatitude}, $\langle\gamma_-,\mathrm i\rangle=\cos\vartheta_\gamma$,
and the other two coordinates of $\gamma_-$ describe a circle with angular
frequency $\alpha+\beta>0$. By \eqref{eq:homogeneous-spherical-normal-form}, the positive spherical component,
in complex coordinates on $S^3$, is
\[
\gamma_+(s)=\bigl(\cos(\psi_\gamma/2)e^{\mathrm i\alpha s},\,
\mathrm i\sin(\psi_\gamma/2)e^{\mathrm i\beta s}\bigr).
\]
The two radii are nonzero, so its image lies in $\mathfrak T_{\psi_\gamma}$.
In angular coordinates $(u,v)$, the induced metric is
$\cos^2(\psi_\gamma/2)\,du^2+\sin^2(\psi_\gamma/2)\,dv^2$, and the angular
velocities are constant and equal to $\alpha$ and $\beta$. Thus $\gamma_+$
is a geodesic. By the quaternionic computation in the proof of
Theorem~\ref{prop:quaternionic-form},
\[
\pi_{\mathrm{cl}}(\gamma_+(s))=\cos\psi_\gamma\,\mathrm i
+\sin\psi_\gamma\bigl(\cos((\alpha+\beta)s)\mathrm j
+\sin((\alpha+\beta)s)\mathrm k\bigr).
\]
The Clifford projection parametrizes $C_{\psi_\gamma}$ with angular frequency
$\alpha+\beta$. Both circles are nondegenerate and have minimal period
$2\pi/(\alpha+\beta)$. The relation between $\gamma_-$ and
$\pi_{\mathrm{cl}}\circ\gamma_+$ follows from the identity
$\mathtt P(s)=\delta\mathtt w(s)/d$ in the same proof.

If $\gamma$ is periodic, Theorem~\ref{prop:periodic-frequency} gives
$L=2\pi n_\gamma\beta^{-1}$ and $\alpha/\beta=m_\gamma/n_\gamma$.
Putting $t=\beta s/n_\gamma$ gives the standard torus-knot parametrization
with angular winding numbers $(m_\gamma,n_\gamma)$. Their coprimality
implies that the induced map $\mathbb R/L\mathbb Z\to\mathfrak T_{\psi_\gamma}$
is an embedding representing a primitive free homotopy class. The degree
of each induced circle map is $(\alpha+\beta)L/(2\pi)=m_\gamma+n_\gamma$.
If $\gamma$ is not periodic, $\alpha/\beta$ is irrational by
Theorem~\ref{prop:periodic-frequency}, and the corresponding linear flow
on the flat torus is nonclosed and dense.
\end{proof}

The torus knot and its Hopf projection are illustrated in Figure~\ref{fig:clifford-torus-hopf} for characteristic numbers $(-2,3)$.

\begin{center}
\begin{minipage}{\linewidth}
\centering
\includegraphics[height=0.48\linewidth]{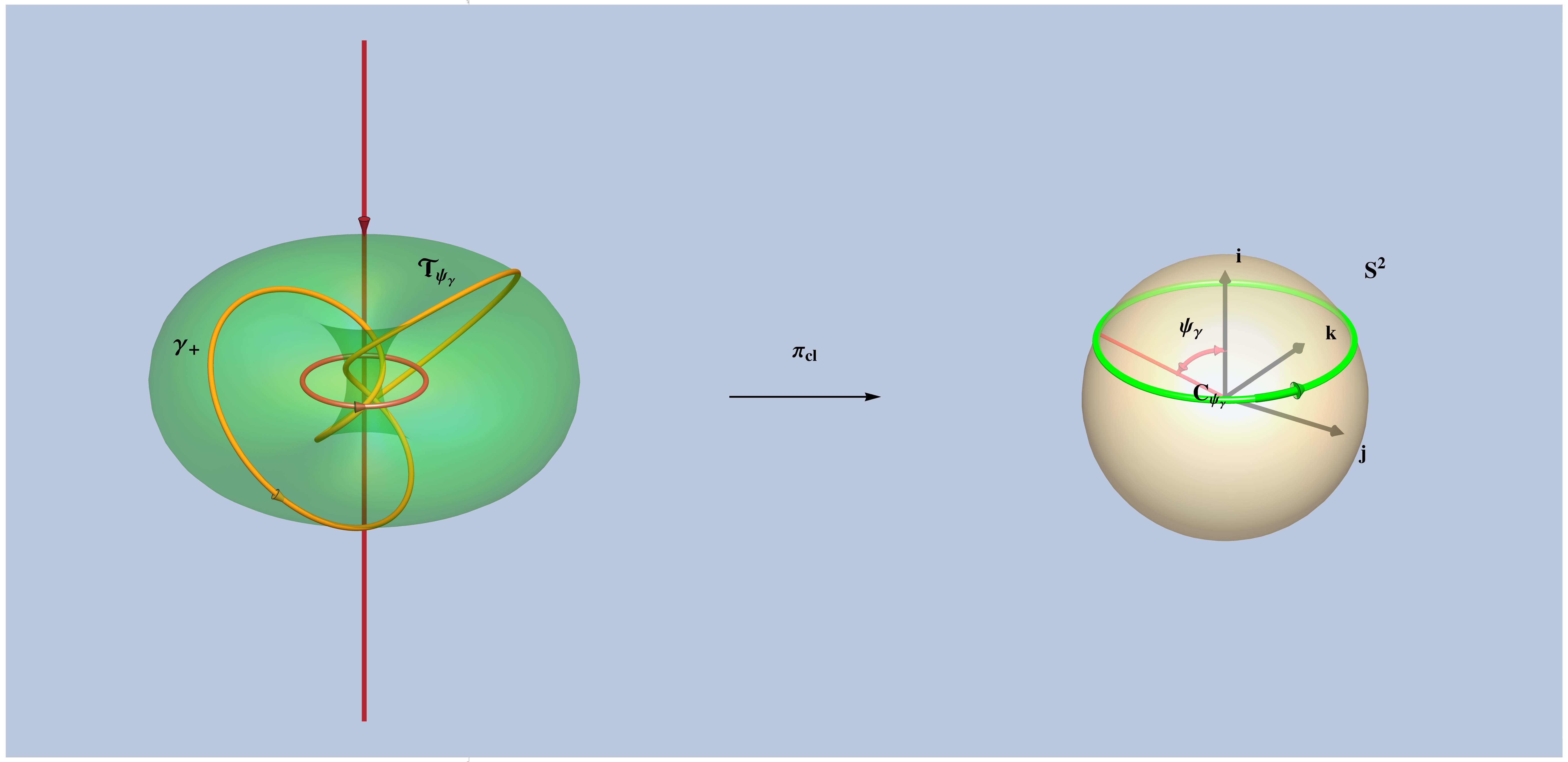}
\captionof{figure}{Geometric description of the positive spherical component of the homogeneous rolling-ball motion illustrated in Figure~\ref{fig:homogeneous-rolling-kinematics}. Left: stereographic projections from $1\in S^3$ of the Clifford torus $\mathfrak T_{\psi_\gamma}$ (green), the torus knot $\gamma_+$ of type $(-2,3)$ (yellow), and the two singular Hopf circles $\mathfrak T_0$ and $\mathfrak T_\pi$ (red). Right: the circle $C_{\psi_\gamma}$ (green), parametrized with degree $m+n=1$ by the Clifford projection $\pi_{\mathrm{cl}}\circ\gamma_+$, with $\cos\psi_\gamma=11/25$. The arrowheads indicate the orientations of the curves.}
\label{fig:clifford-torus-hopf}
\end{minipage}
\end{center}

\Needspace{8\baselineskip}
\setcounter{majorsection}{4}
\section*{4. Isoresonant deformations and Lawson minimal surfaces in $S^3$}
\setcounter{proposition}{0}

Two periodic homogeneous rolling-ball motions of the same generic geometric
type $\mathsf T_g^\varepsilon$ are said to be \emph{isoresonant} if they have
the same characteristic numbers $(m,n)$. Since each such motion is
$G_{2,2}$-congruent to a unique motion in symmetric configuration, we shall
work with these canonical representatives. We study the corresponding
resonance loci, their associated isoresonant deformations, and the
relationship with Lawson minimal tori and Klein bottles in $S^3$.

\Needspace{13\baselineskip}
\subsection*{4.1. Resonance loci and isoresonant deformations}

\begin{figure}[!htbp]
\centering
\includegraphics[width=0.48\linewidth,height=0.48\linewidth,keepaspectratio]{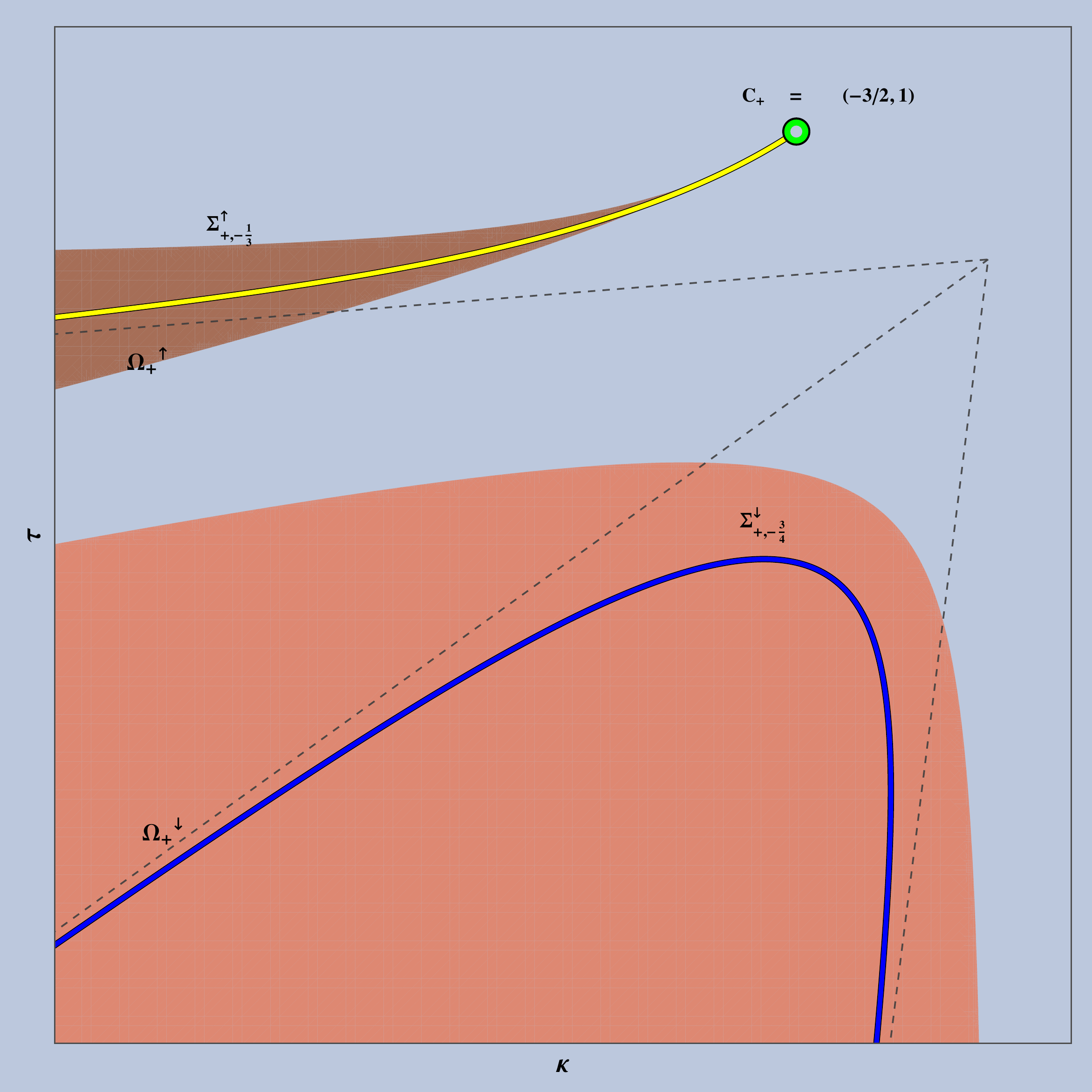}\hfill
\includegraphics[width=0.48\linewidth,height=0.48\linewidth,keepaspectratio]{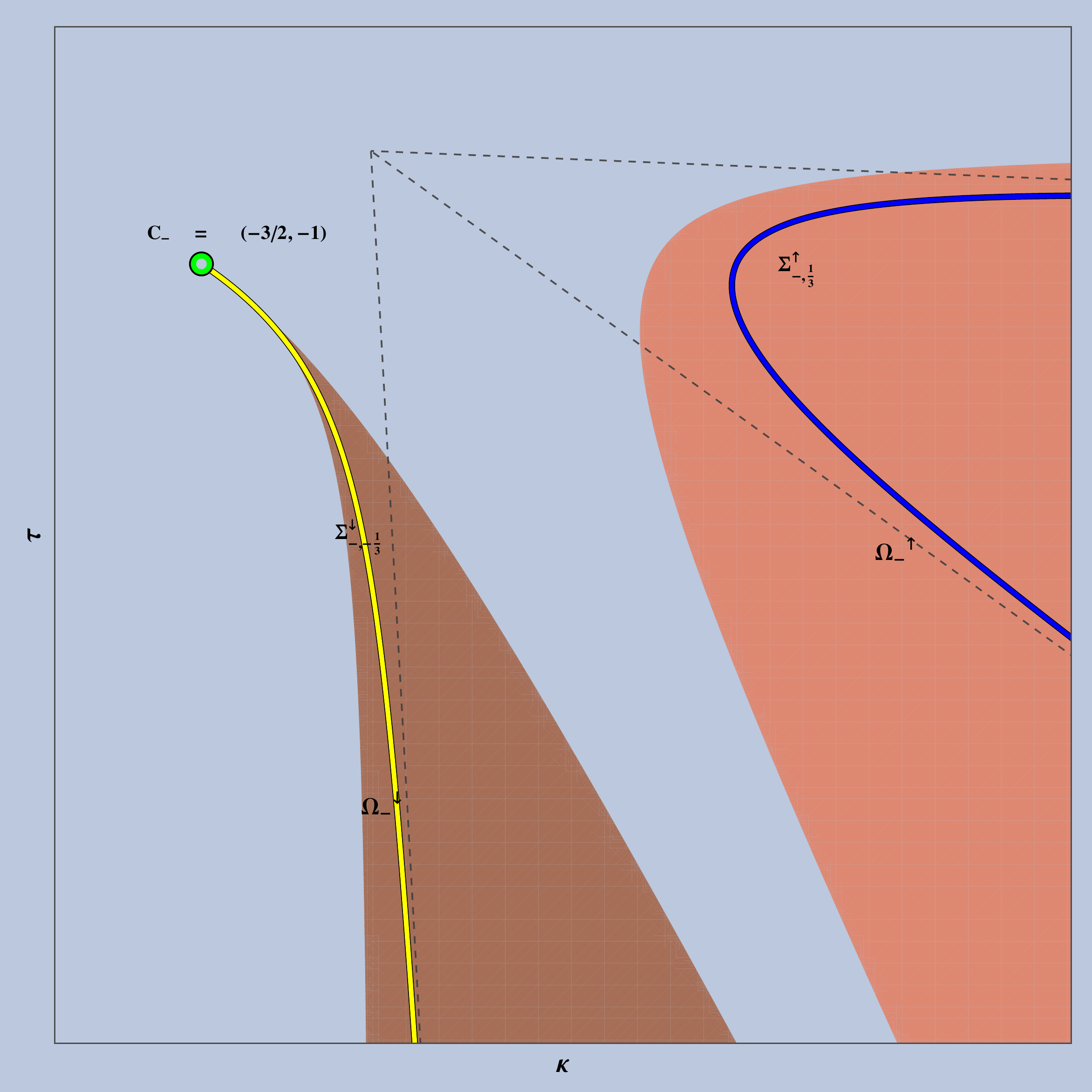}
\caption{Resonance loci in the elliptic domains $\Omega_+$ (left)
and $\Omega_-$ (right). The yellow curves $\Sigma_{+,-1/3}^{\uparrow}$
and $\Sigma_{-,-1/3}^{\downarrow}$ are complementary resonance loci (cf. Section~4.3) with
characteristic ratio $m/n=-1/3$; the blue curves correspond to
$m/n=-3/4$ (left) and $m/n=1/3$ (right). The brown regions are
$\Omega_+^\uparrow$ and $\Omega_-^\downarrow$, respectively.
The green open circles mark the boundary cusp points
$C_+=(-3/2,1)$ and $C_-=(-3/2,-1)$, which do not belong
to the resonance loci.}
\label{fig:resonance-loci}
\end{figure}

\begin{definition}\label{def:resonance-loci}
Let $\varepsilon\in\{-1,1\}$, $\nu\in\{\uparrow,\downarrow\}$, and let
$(m,n)$ be a pair of admissible characteristic numbers for the elliptic
component $\Omega_\varepsilon^\nu$ (cf. Definition~\ref{def:admissible-characteristic-numbers}).
The set
\[
\Sigma_{\varepsilon,m/n}^{\nu}
=\left\{(\kappa,\tau)\in\Omega_\varepsilon^\nu:
\alpha^\varepsilon(\kappa,\tau)
\bigl(\beta^\varepsilon(\kappa,\tau)\bigr)^{-1}=m/n\right\}
\]
is called the \emph{resonance locus} with characteristic numbers $(m,n)$
in $\Omega_\varepsilon^\nu$. Its points parametrize the congruence classes of naturally parametrized
periodic homogeneous rolling-ball motions with characteristic numbers $(m,n)$
in the given elliptic component. Examples of resonance loci in the four elliptic components are
shown in Figure~\ref{fig:resonance-loci}.
\end{definition}

Throughout this section, for any admissible pair of characteristic numbers $(m,n)$, we set
\begin{equation}\tag{4.1}\label{eq:resonance-D-rho}
D_{m,n}=m^2+mn+n^2,\qquad
\rho_{m,n}=m^2n^2(m+n)^2D_{m,n}^{-3}.
\end{equation}

The identity $4D_{m,n}^{3}-27m^2n^2(m+n)^2=(m-n)^2(2m+n)^2(m+2n)^2$
and the admissibility conditions~\eqref{eq:admissible-characteristic-ratios}
imply that $0<\rho_{m,n}<4/27$.

\begin{proposition}\label{prop:iso-families}
Every resonance locus $\Sigma_{\varepsilon,m/n}^{\nu}$ is a nonempty,
unbounded, real-analytic embedded curve in the corresponding elliptic
component $\Omega_\varepsilon^\nu$. More precisely, the parametrization
$\sigma_{\varepsilon,m/n}$ given in~\eqref{eq:resonance-algebraic-parametrization},
restricted to the interval $I_{\varepsilon,m/n}^{\nu}$ specified in~\eqref{eq:resonance-intervals},
is a real-analytic diffeomorphism onto $\Sigma_{\varepsilon,m/n}^{\nu}$.
\end{proposition}
\begin{proof}
For brevity, put $a=a_\varepsilon(\kappa,\tau)$, $b=b_\varepsilon(\kappa,\tau)$,
$\alpha=\alpha^\varepsilon(\kappa,\tau)$ and $\beta=\beta^\varepsilon(\kappa,\tau)$,
with $a,b$ as in~\eqref{eq:elliptic-a-b}. By~\eqref{eq:homogeneous-alpha-beta},
the roots of the polynomial $u(u+a)^2-b$ are precisely
$\alpha^2$, $\beta^2$, and $(\alpha+\beta)^2$. Vi\`ete's formulas yield
$-a=\alpha^2+\alpha\beta+\beta^2$ and $b=\alpha^2\beta^2(\alpha+\beta)^2$.

Hence, on each resonance locus, $\alpha/\beta=m/n$ implies $b=\rho_{m,n}(-a)^3$. Therefore, every resonance locus
is contained in the real-algebraic curve
\begin{equation}\tag{4.2}\label{eq:resonance-algebraic-curve}
\Sigma_{\varepsilon,m/n}:\quad
\tau(2\kappa-\varepsilon\tau)^2/2
-\rho_{m,n}(\varepsilon\kappa+3\tau/2)^3=8\varepsilon.
\end{equation}
The map $(\lambda,t)\longmapsto(\kappa,\tau)
=\lambda\bigl(\varepsilon(3t-2)/2,\,-(t+2)\bigr)$
is a real-analytic diffeomorphism from $(0,\infty)\times\mathbb R$
onto the half-plane
\[
H_\varepsilon=\bigl\{(\kappa,\tau)\in\mathbb R^2:
\varepsilon\kappa+3\tau/2<0\bigr\},
\]
which contains $\Omega_\varepsilon$. Put
$P_{m,n}(t)=t^2(t+2)-8\rho_{m,n}$. In the coordinates
$(\lambda,t)$, the equation of $\Sigma_{\varepsilon,m/n}$ becomes
$\lambda^3P_{m,n}(t)=-\varepsilon$. Consequently,
$\Sigma_{\varepsilon,m/n}\cap H_\varepsilon$ admits the real-analytic
parametrization
\begin{equation}\tag{4.3}\label{eq:resonance-algebraic-parametrization}
\sigma_{\varepsilon,m/n}(t)
=|P_{m,n}(t)|^{-1/3}
\bigl(\varepsilon(3t-2)/2,\!-(t+2)\bigr),
\quad \varepsilon P_{m,n}(t)<0.
\end{equation}
The polynomial $P_{m,n}$ factors as
\begin{equation}\tag{4.4}\label{eq:resonance-polynomial-factorization}
P_{m,n}(t)=
\bigl(t-2mnD_{m,n}^{-1}\bigr)
\bigl(t+2m(m+n)D_{m,n}^{-1}\bigr)
\bigl(t+2n(m+n)D_{m,n}^{-1}\bigr).
\end{equation}
Denote its three real roots, in increasing order, by
$t_{m/n,1}<t_{m/n,2}<t_{m/n,3}$. Since $0<\rho_{m,n}<4/27$, we have
$P_{m,n}(-2)<0$, $P_{m,n}(-4/3)>0$ and $P_{m,n}(0)<0$. Hence,
$-2<t_{m/n,1}<-4/3<t_{m/n,2}<0<t_{m/n,3}$.
The condition $\varepsilon P_{m,n}(t)<0$ gives the intervals
$(-\infty,t_{m/n,1})\cup(t_{m/n,2},t_{m/n,3})$ for
$\varepsilon=+1$, and
$(t_{m/n,1},t_{m/n,2})\cup(t_{m/n,3},\infty)$ for
$\varepsilon=-1$.

Along the parametrization~\eqref{eq:resonance-algebraic-parametrization}, we have
$a_\varepsilon(\sigma_{\varepsilon,m/n}(t))=-4|P_{m,n}(t)|^{-1/3}$ and
$b_\varepsilon(\sigma_{\varepsilon,m/n}(t))=64\rho_{m,n}|P_{m,n}(t)|^{-1}$.
Since $0<\rho_{m,n}<4/27$, the characterization of the elliptic
 domains in Proposition~\ref{prop:elliptic-domain} implies that
$\sigma_{\varepsilon,m/n}$ takes values in $\Omega_\varepsilon$.
Moreover,
\[
\maxsizebox{\linewidth}{!}{$\displaystyle
(2\kappa-9\tau)\circ\sigma_{+,m/n}(t)
=4(3t+4)|P_{m,n}(t)|^{-1/3},\qquad
(2\kappa+\tau)\circ\sigma_{-,m/n}(t)
=-4t|P_{m,n}(t)|^{-1/3}.
$}
\]
Together with the ordering of the roots, these identities determine the
parameter intervals mapped into the four elliptic components. Taking into
account the admissibility conditions~\eqref{eq:admissible-characteristic-ratios}, we obtain
\begin{equation}\tag{4.5}\label{eq:resonance-intervals}
\begin{array}{c|c|c}
\text{Elliptic component}&\text{Characteristic ratio}&\text{Parameter interval}\\ \hline
\Omega_+^{\uparrow}&-1/2<m/n<0
&I_{+,m/n}^{\uparrow}=(-\infty,t_{m/n,1})\\[6pt]
\Omega_+^{\downarrow}&-1<m/n<-1/2
&I_{+,m/n}^{\downarrow}=(t_{m/n,2},t_{m/n,3})\\[6pt]
\Omega_-^{\uparrow}&0<m/n<1
&I_{-,m/n}^{\uparrow}=(t_{m/n,1},t_{m/n,2})\\[6pt]
\Omega_-^{\downarrow}&-1/2<m/n<0
&I_{-,m/n}^{\downarrow}=(t_{m/n,3},\infty)
\end{array}
\end{equation}

We now show that, for each admissible pair of characteristic numbers, the
restriction of $\sigma_{\varepsilon,m/n}$ to $I_{\varepsilon,m/n}^\nu$
parametrizes precisely the resonance locus $\Sigma_{\varepsilon,m/n}^\nu$.
Put $\mathfrak f(t)=2D_{m,n}^{-1/2}|P_{m,n}(t)|^{-1/6}$.
By~\eqref{eq:resonance-D-rho} and the preceding expressions for $a$ and $b$,
the spectral polynomial along $\sigma_{\varepsilon,m/n}$ factors as
\[
 u(u+a)^2-b=
\bigl(u-m^2\mathfrak f(t)^2\bigr)
\bigl(u-n^2\mathfrak f(t)^2\bigr)
\bigl(u-(m+n)^2\mathfrak f(t)^2\bigr).
\]
The ordering of the corresponding positive spectral frequencies is
determined by the admissibility conditions~\eqref{eq:admissible-characteristic-ratios}:
\[
\begin{array}{c|c}
\text{Elliptic component}&\text{Ordering}\\ \hline
\Omega_+^\uparrow&|m|<m+n<n\\[4pt]
\Omega_+^\downarrow&m+n<|m|<n\\[4pt]
\Omega_-^\uparrow&m<n<m+n\\[4pt]
\Omega_-^\downarrow&|m|<m+n<n
\end{array}
\]
Hence, by Lemma~\ref{lem:negative-plane}, the frequency of the negative-definite
spectral plane is $(m+n)\mathfrak f(t)$, while the largest frequency of the
two positive-definite spectral planes is $n\mathfrak f(t)$.
By Definition~\ref{def:homogeneous-geometric-frequencies}, the geometric
frequencies along the restriction of $\sigma_{\varepsilon,m/n}$ to
$I_{\varepsilon,m/n}^\nu$ are therefore given by
\[
\maxsizebox{\linewidth}{!}{$\displaystyle
\alpha^\varepsilon(\sigma_{\varepsilon,m/n}(t))
=2mD_{m,n}^{-1/2}|P_{m,n}(t)|^{-1/6},\qquad
\beta^\varepsilon(\sigma_{\varepsilon,m/n}(t))
=2nD_{m,n}^{-1/2}|P_{m,n}(t)|^{-1/6}.
$}
\]
In particular, their ratio is $m/n$. Hence, for each admissible pair of
characteristic numbers, the restriction of $\sigma_{\varepsilon,m/n}$ to
$I_{\varepsilon,m/n}^\nu$ has image precisely the resonance locus
$\Sigma_{\varepsilon,m/n}^\nu$. Finally, since the map $(\lambda,t)\mapsto(\kappa,\tau)$ is a
diffeomorphism, each admissible interval determines a connected
real-analytic embedded curve. At every finite endpoint $t_{m/n,j}$,
the factor $|P_{m,n}(t)|^{-1/3}$ tends to infinity, and hence the
corresponding curve escapes to infinity in the $(\kappa,\tau)$-plane.
Each resonance locus is therefore nonempty, unbounded and
diffeomorphic to an open interval.
\end{proof}

\begin{definition}\label{def:resonance-algebraic-parametrization}
For each resonance locus $\Sigma_{\varepsilon,m/n}^\nu$, the restriction
$\sigma_{\varepsilon,m/n}^\nu=\sigma_{\varepsilon,m/n}\big|_{I_{\varepsilon,m/n}^\nu}$
is called its \emph{algebraic parametrization}.
\end{definition}

\begin{remark}\label{rem:resonance-cusp-limits}
For $-1/2<m/n<0$, the algebraic parametrizations
$\sigma_{+,m/n}^{\uparrow}$ and $\sigma_{-,m/n}^{\downarrow}$
converge to the cusp points of the boundaries of the corresponding
elliptic domains:
\[
\lim_{t\to-\infty}\sigma_{+,m/n}^{\uparrow}(t)
=(-3/2,1),\qquad
\lim_{t\to+\infty}\sigma_{-,m/n}^{\downarrow}(t)
=(-3/2,-1).
\]
The asymptotic behaviour of the resonance loci is illustrated in Figure~\ref{fig:resonance-loci}.
\end{remark}

\Needspace{7\baselineskip}
\begin{definition}\label{def:isoresonant-deformation}
Let $\varepsilon\in\{-1,1\}$, $\nu\in\{\uparrow,\downarrow\}$,
and let $(m,n)$ be a pair of admissible characteristic numbers for the
elliptic component $\Omega_\varepsilon^\nu$ (cf. Definition~\ref{def:admissible-characteristic-numbers}).
Consider the corresponding resonance locus $\Sigma_{\varepsilon,m/n}^\nu$.
For each $\mathfrak d=(\kappa,\tau)\in\Sigma_{\varepsilon,m/n}^\nu$,
let $\gamma_{\mathfrak d}:\mathbb R\to\mathcal Q$ be the unique naturally parametrized periodic
homogeneous rolling-ball motion in symmetric configuration with
constant differential invariants $(\kappa,\tau)$. The real-analytic family
\[
\mathfrak D_{\varepsilon,m/n}^\nu:
(s,\mathfrak d)\in\mathbb R\times\Sigma_{\varepsilon,m/n}^\nu
\longmapsto\gamma_{\mathfrak d}(s)\in\mathcal Q
\]
is called the \emph{isoresonant deformation} associated with the
resonance locus $\Sigma_{\varepsilon,m/n}^\nu$.
Its expression in the algebraic parameter $t\in I_{\varepsilon,m/n}^\nu$
is denoted by $\gamma_{\varepsilon,m/n}^\nu(s,t)
=\mathfrak D_{\varepsilon,m/n}^\nu
\bigl(s,\sigma_{\varepsilon,m/n}^\nu(t)\bigr)$.
When the resonance locus is fixed, we simply write
$\gamma_t(s)=\gamma_{\varepsilon,m/n}^\nu(s,t)$.
\end{definition}

The real-analyticity of the deformation follows from
\eqref{eq:homogeneous-alpha-beta}--\eqref{eq:homogeneous-psi}.
Distinct points of the resonance locus correspond to noncongruent
homogeneous rolling-ball motions, since their canonical differential
invariants $(\kappa,\tau)$ are distinct.

\Needspace{8\baselineskip}
\subsection*{4.2. Lawson minimal tori and Klein bottles in $S^3$}

In this subsection, we show that the positive spherical components of
isoresonant deformations in symmetric configuration sweep out portions
of Lawson's minimally immersed tori and Klein bottles in $S^3$. We briefly recall Lawson's construction of these surfaces; see
\cite{Lawson1970}. For relatively prime nonzero integers $m,n$,
consider the minimal immersion
\[
\overline{\Lambda}_{m,n}:
(u,\rho)\in S^1\times S^1
\longmapsto
\bigl(
\cos\rho\,e^{\mathrm i m u},
\mathrm i\sin\rho\,e^{\mathrm i n u}
\bigr)\in S^3,
\]
where $S^1=\mathbb R/(2\pi\mathbb Z)$.

\smallskip
\noindent\numberedhead{Remark}\label{rem:lawson-immersions} \emph{Lawson tori.} If $m,n$ are both odd, the
immersion $\overline{\Lambda}_{m,n}$ is invariant under the
fixed-point-free, orientation-preserving involution
$(u,\rho)\mapsto(u+\pi,\rho+\pi)$. Consequently, it descends to
a minimal immersion of the quotient torus
$\mathbb T^2$ into $S^3$.

\emph{Lawson Klein bottles.} If $m,n$ have opposite parity, the immersion
$\overline{\Lambda}_{m,n}$ is invariant under the fixed-point-free,
orientation-reversing involution $(u,\rho)\mapsto(u+\pi,-\rho)$ when $m$ is even,
and $(u,\rho)\mapsto(u+\pi,\pi-\rho)$ when $n$ is even. In either case,
it descends to a minimal immersion of the
quotient Klein bottle $\mathbb B^2$ into $S^3$.

With a slight abuse of notation, we continue to denote the induced
immersions of $\mathbb T^2$ and $\mathbb B^2$ by
$\overline{\Lambda}_{m,n}$. We denote by $\tau_{m,n}\subset S^3$
the common image of the original immersion and its induced immersion
on the quotient, and call it the \emph{standard Lawson surface}
associated with the signed indices $(m,n)$.

\smallskip
\noindent\numberedhead{Remark}\label{rem:lawson-cylinder} By the coprimality of $m,n$, the restriction
$\Lambda_{m,n}=\overline{\Lambda}_{m,n}|_{S^1\times(0,\pi/2)}$
is an embedding. Its image
$\mathfrak c_{m/n}:=\Lambda_{m,n}(S^1\times(0,\pi/2))\subset\tau_{m,n}$
is a geodesically ruled minimal cylinder, called the \emph{standard Lawson cylinder}.
Consider the orientation-preserving involutive isometry of $S^3$ given by
$R_n(z_1,z_2)=((-1)^n z_1,(-1)^{n+1}z_2)$.
The parity of $m,n$ and the involutions described in Remark~\ref{rem:lawson-immersions} yield the decomposition
$\tau_{m,n}=\overline{\mathfrak c_{m/n}}\cup R_n(\overline{\mathfrak c_{m/n}})$,
where the two open cylinders are disjoint and their closures intersect precisely along
the two coordinate great circles of $S^3$. The induced Lawson immersions are one-to-one
away from the two coordinate great circles $\mathfrak T_0$ and $\mathfrak T_\pi$, along which the multiplicities are $|m|$ and $|n|$, respectively.
Figure~\ref{fig:lawson-two-cylinders} illustrates this decomposition for a Lawson Klein bottle and a Lawson torus.

\begin{center}
\begin{minipage}{\linewidth}
\centering
\includegraphics[width=0.48\linewidth,height=0.48\linewidth,keepaspectratio]{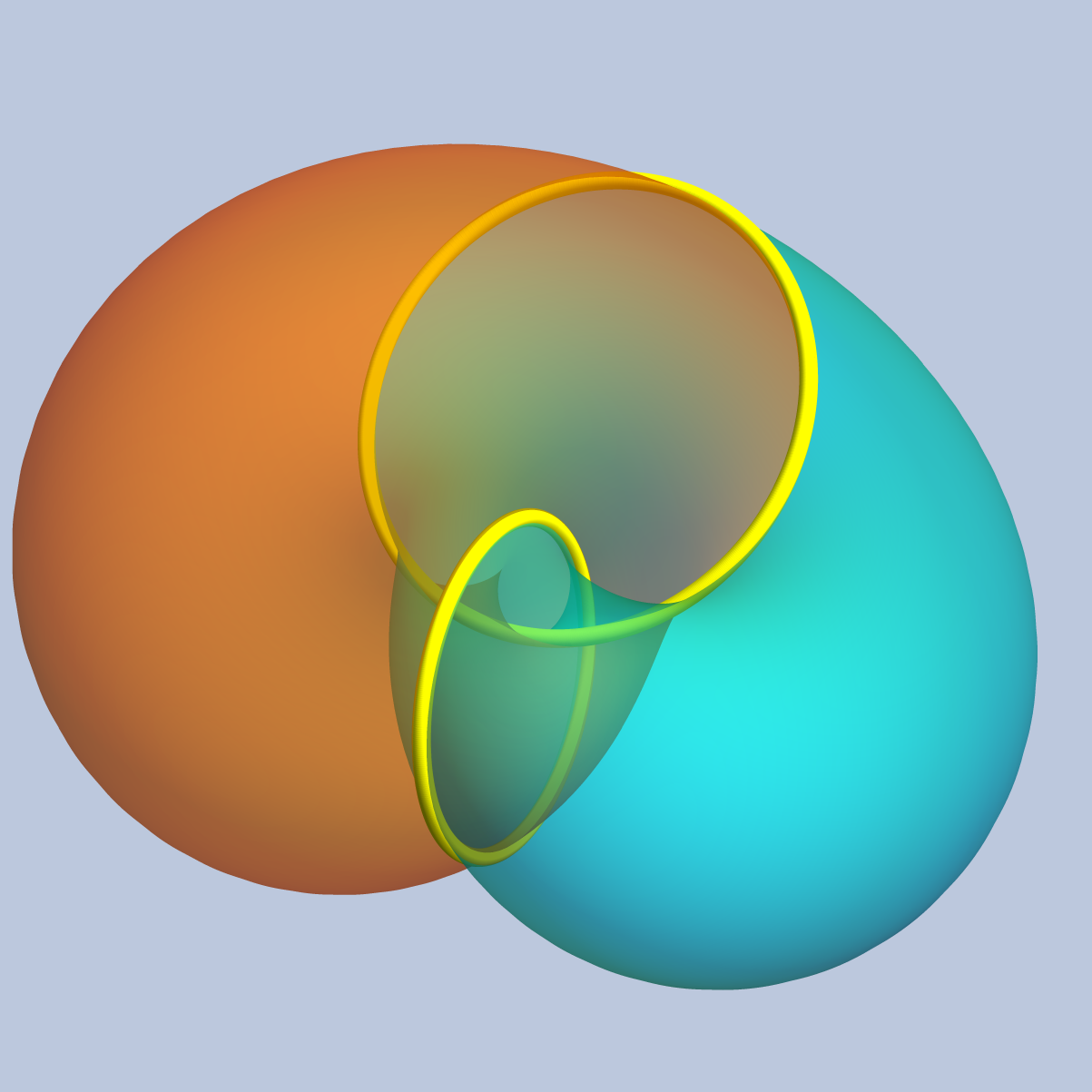}\hfill
\includegraphics[width=0.48\linewidth,height=0.48\linewidth,keepaspectratio]{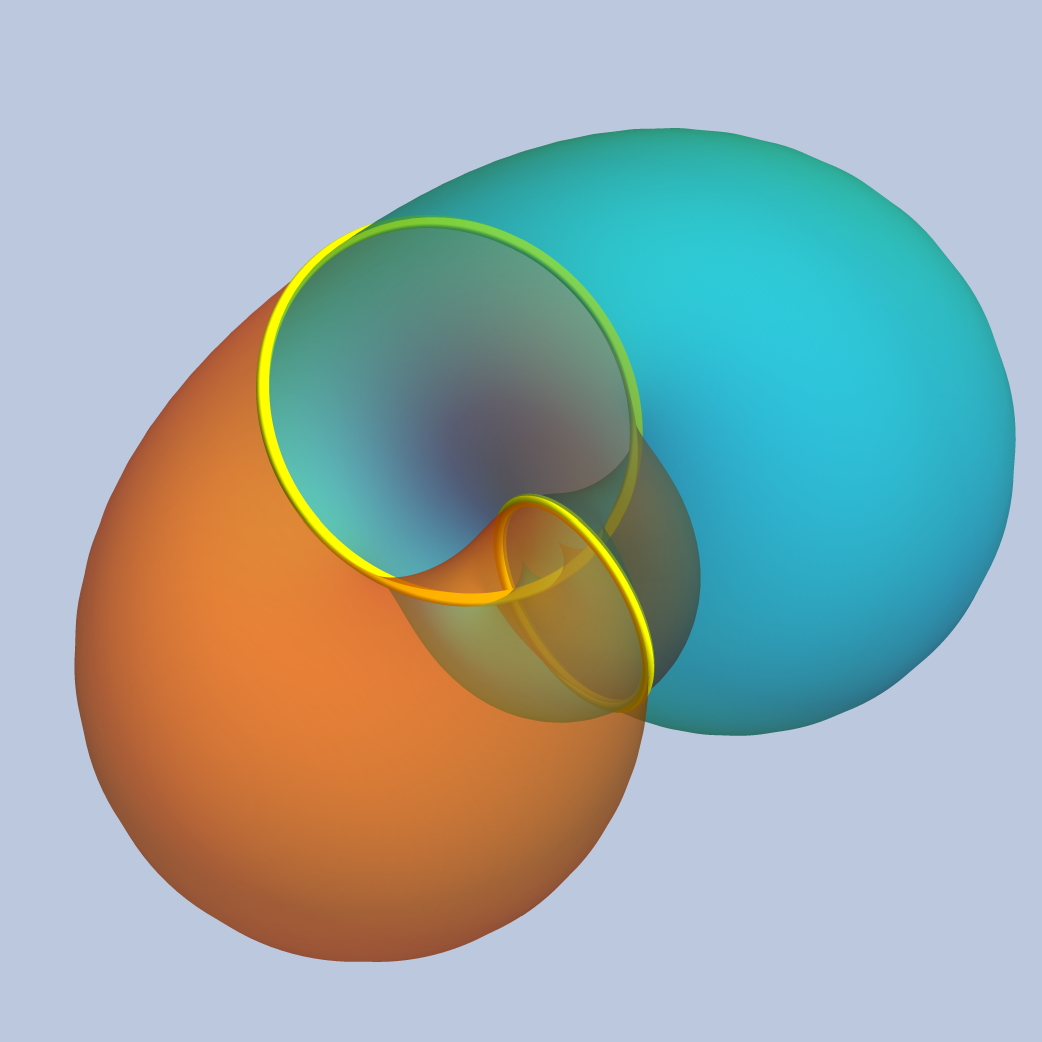}
\captionof{figure}{Stereographic projections of the Lawson Klein bottle
$\tau_{1,2}$ (left) and the Lawson torus $\tau_{-1,3}$ (right).
The standard Lawson cylinder is orange on the left and cyan on the right;
its image under $R_n$ is cyan on the left and orange on the right.
The two coordinate great circles common to the closures of the cylinders
are shown in yellow.}
\label{fig:lawson-two-cylinders}
\end{minipage}
\end{center}

We now return to the isoresonant deformation associated with a fixed
resonance locus $\Sigma_{\varepsilon,m/n}^{\nu}$ and abbreviate $\gamma=\gamma_{\varepsilon,m/n}^{\nu}$ and $I=I_{\varepsilon,m/n}^{\nu}$.
The Hopf angle \eqref{eq:homogeneous-psi}, the colatitude \eqref{eq:homogeneous-colatitude}, the geometric frequencies \eqref{eq:homogeneous-alpha-beta},
and the minimal period in $\mathcal Q$ \eqref{eq:homogeneous-minimal-period} are regarded as functions of the
deformation parameter $t$, denoted by $\psi(t)$, $\vartheta(t)$, $\alpha(t)$,
$\beta(t)$, and $L(t)$, respectively.

Consider the real-analytic diffeomorphism
$F:(u,t)\in\mathbb R\times I\longmapsto
(L(t)u/2\pi,t)\in\mathbb R\times I$.
Since $\gamma\circ F$ is $2\pi$-periodic in $u$, it induces the
\emph{uniform parametrization} of the isoresonant deformation
\begin{equation}\tag{4.6}\label{eq:isoresonant-uniform}
\maxsizebox{0.98\linewidth}{!}{$\displaystyle
\mathscr L_{\varepsilon,m/n}^{\nu}:(u,t)\in S^1\times I_{\varepsilon,m/n}^{\nu}
\longmapsto\gamma_{\varepsilon,m/n}^{\nu}\bigl(L(t)u/2\pi,t\bigr)\in\mathcal Q.
$}
\end{equation}
Here $u\in S^1$ is the uniform periodic parameter. When the elliptic
component and the characteristic numbers are fixed, we simply write
$\mathscr L(u,t)$.
By \eqref{eq:homogeneous-spherical-normal-form} and \eqref{eq:homogeneous-minimal-period}, the spherical components of the
uniform parametrization $\mathscr L$, in symmetric configuration, are
\[
\left\{
\begin{aligned}
\mathscr L_-(u,t)
={}&\cos\vartheta(t)\,\mathrm i
-\delta\sin\vartheta(t)
\bigl(
\cos((m+n)u)\,\mathrm j
+\sin((m+n)u)\,\mathrm k
\bigr),\\[6pt]
\mathscr L_+(u,t)
={}&\bigl(
\cos\tfrac{\psi(t)}2\,e^{\mathrm i m u},
\mathrm i\sin\tfrac{\psi(t)}2\,e^{\mathrm i n u}
\bigr),
\end{aligned}
\right.
\]
where $\delta=-1$ on $\Omega_+^\uparrow$ and $\delta=1$ on the
other three elliptic components.

\begin{theorem}\label{thm:isoresonant-lawson}
Let $\gamma$ be an isoresonant deformation in symmetric configuration with characteristic numbers $(m,n)$,
parameter interval $I$, and uniform parametrization
$\mathscr L:S^1\times I\to S^2\times S^3$.
Then its positive spherical component
$\mathscr L_+:S^1\times I\to S^3$ is a real-analytic embedding
onto an open subset of the standard Lawson cylinder
$\mathfrak c_{m/n}$.
\end{theorem}
\begin{proof}
Substituting (4.3) and the expressions for the geometric frequencies obtained in \S4.1
into \eqref{eq:homogeneous-psi}, and using the admissibility conditions and the parameter intervals (4.5), we obtain
\begin{equation}\tag{4.7}\label{eq:isoresonant-hopf-angle}
\tan^2(\psi(t)/2)=
-\frac{m(n+2m)(D_{m,n}t+2n(m+n))}
{n(2n+m)(D_{m,n}t+2m(m+n))}.
\end{equation}
Since $0<\psi(t)<\pi$ and the right-hand side is a nonconstant fractional linear function of $t$,
the map $\psi:I\to(0,\pi)$ is a real-analytic diffeomorphism onto its image.
Moreover, $\mathscr L_+(u,t)=\Lambda_{m,n}(u,\psi(t)/2)$.
By Remark~\ref{rem:lawson-cylinder}, $\Lambda_{m,n}$ is an embedding on $S^1\times(0,\pi/2)$, and the conclusion follows.
\end{proof}

\Needspace{5\baselineskip}
\medskip
\begingroup\emergencystretch=2em\relax
\noindent\numberedhead{Definition} For each resonance locus
$\Sigma_{\varepsilon,m/n}^{\nu}$, the open subset
$\mathfrak c_{\varepsilon,m/n}^{\nu}
=\allowbreak(\mathscr L_{\varepsilon,m/n}^{\nu})_+
(S^1\times I_{\varepsilon,m/n}^{\nu})
\subseteq\allowbreak\mathfrak c_{m/n}$ is called the
\emph{effective Lawson cylinder} of the corresponding isoresonant deformation.\par\endgroup

\smallskip
\noindent\numberedhead{Remark}\label{rem:complementary-deformations}
For each characteristic ratio $m/n\in(-1/2,0)$, define
\begin{equation}\tag{4.8}\label{eq:critical-hopf-angle}
\psi_{m,n}^{*}=2\arctan\left[\bigl(-m(n+2m)/(n(2n+m))\bigr)^{1/2}\right],
\end{equation}
which is the limiting Hopf angle as $t\to-\infty$ in $\Omega_+^\uparrow$
and as $t\to+\infty$ in $\Omega_-^\downarrow$. From (4.5) and \eqref{eq:isoresonant-hopf-angle},
we obtain the following table of admissible characteristic ratios, ranges of the Hopf angle,
and signs of its derivative:
\begin{equation}\tag{4.9}\label{eq:isoresonant-angle-ranges}
\begin{array}{c|c|c|c}
\text{Elliptic component}
&\text{Characteristic ratio}
&\text{Range of }\psi
&\operatorname{sgn}\psi'(t)\\ \hline
\Omega_+^\uparrow
&-\frac12<\frac mn<0
&0<\psi<\psi_{m,n}^{*}
&-\\[6pt]
\Omega_+^\downarrow
&-1<\frac mn<-\frac12
&0<\psi<\pi
&+\\[6pt]
\Omega_-^\uparrow
&0<\frac mn<1
&0<\psi<\pi
&+\\[6pt]
\Omega_-^\downarrow
&-\frac12<\frac mn<0
&\psi_{m,n}^{*}<\psi<\pi
&-
\end{array}
\end{equation}
In the regimes $\Omega_+^\downarrow$ and $\Omega_-^\uparrow$, the effective Lawson cylinder
coincides with $\mathfrak c_{m/n}$. In the regimes $\Omega_+^\uparrow$ and $\Omega_-^\downarrow$,
the effective Lawson cylinders $\mathfrak c_{+,m/n}^\uparrow$ and $\mathfrak c_{-,m/n}^\downarrow$
are the two connected components of the standard Lawson cylinder $\mathfrak c_{m/n}$
with the torus knot $\Lambda_{m,n}(S^1\times\{\psi_{m,n}^{*}/2\})$ removed.
We call the corresponding isoresonant deformations \emph{complementary}.

\smallskip
\noindent\textbf{Remark.} By Theorem~\ref{prop:toric-homology} and the relation $\alpha/\beta=m/n$,
the spherical components of the uniform parametrization of an isoresonant deformation
in symmetric configuration are related by
\begin{equation}\tag{4.10}\label{eq:isoresonant-reconstruction}
\mathscr L_-=
\delta\frac{3(m+n)\mathrm i-(n-m)\pi_{\mathrm{cl}}(\mathscr L_+)}
{|3(m+n)\mathrm i-(n-m)\pi_{\mathrm{cl}}(\mathscr L_+)|}.
\end{equation}
Since the denominator is bounded below by $2|n+2m|>0$, the map relating the two spherical components extends real-analytically
to the whole of $S^3$. Thus, the uniform parametrization $\mathscr L$ is a real-analytic embedding
whose image is a graph over the effective Lawson cylinder, explicitly determined by the characteristic
numbers $(m,n)$ and the sign $\delta$. The deformation parameter $t$ can be recovered from
the Hopf angle by inverting \eqref{eq:isoresonant-hopf-angle}.

\smallskip
\noindent\textbf{Remark.} By Remark~\ref{rem:periodic-spin}, a periodic homogeneous rolling-ball motion
in symmetric configuration has spin-1/2 or spin-1 according to whether its characteristic numbers
$m,n$ are both odd or have opposite parity. Accordingly, the domain of the associated Lawson immersion
is an orientable torus in the spin-1/2 case and a nonorientable Klein bottle in the spin-1 case.

\medskip
\noindent\textbf{Examples.}
We consider three representative choices of characteristic numbers.
Figures~\ref{fig:isoresonant-klein-lawson} and
\ref{fig:isoresonant-complementary-lawson} show stereographic
projections of the positive spherical components of the corresponding
isoresonant deformations, together with the associated compact Lawson
surfaces. In each case, the projection pole is chosen by numerically maximizing
its spherical distance from the corresponding compact Lawson surface.
By the conformal invariance of the Willmore functional, the stereographic projections
of the compact Lawson immersions are Willmore immersions in $\mathbb R^3$
(see, for instance, \cite{JensenMussoNicolodi2016}).

The positive spherical components of the isoresonant deformations
$\mathscr L_{+,-2/3}^{\downarrow}$ and $\mathscr L_{-,1/2}^{\uparrow}$,
illustrated in Figure~\ref{fig:isoresonant-klein-lawson}, sweep out the standard Lawson cylinders
of the Klein bottles $\tau_{-2,3}$ and $\tau_{1,2}$, respectively. The swept-out standard Lawson
cylinders are shown in red, while the remaining portions of the compact
Lawson surfaces are translucent blue-gray. The three interior yellow
curves represent selected positive spherical trajectories of the
deformation and are drawn with equal thickness. The limiting
positive spherical trajectories at the endpoints of each deformation
are highlighted by the green and turquoise boundary circles.

\begin{center}
\begin{minipage}{\linewidth}
\centering
\includegraphics[width=0.48\linewidth,height=0.48\linewidth,keepaspectratio]{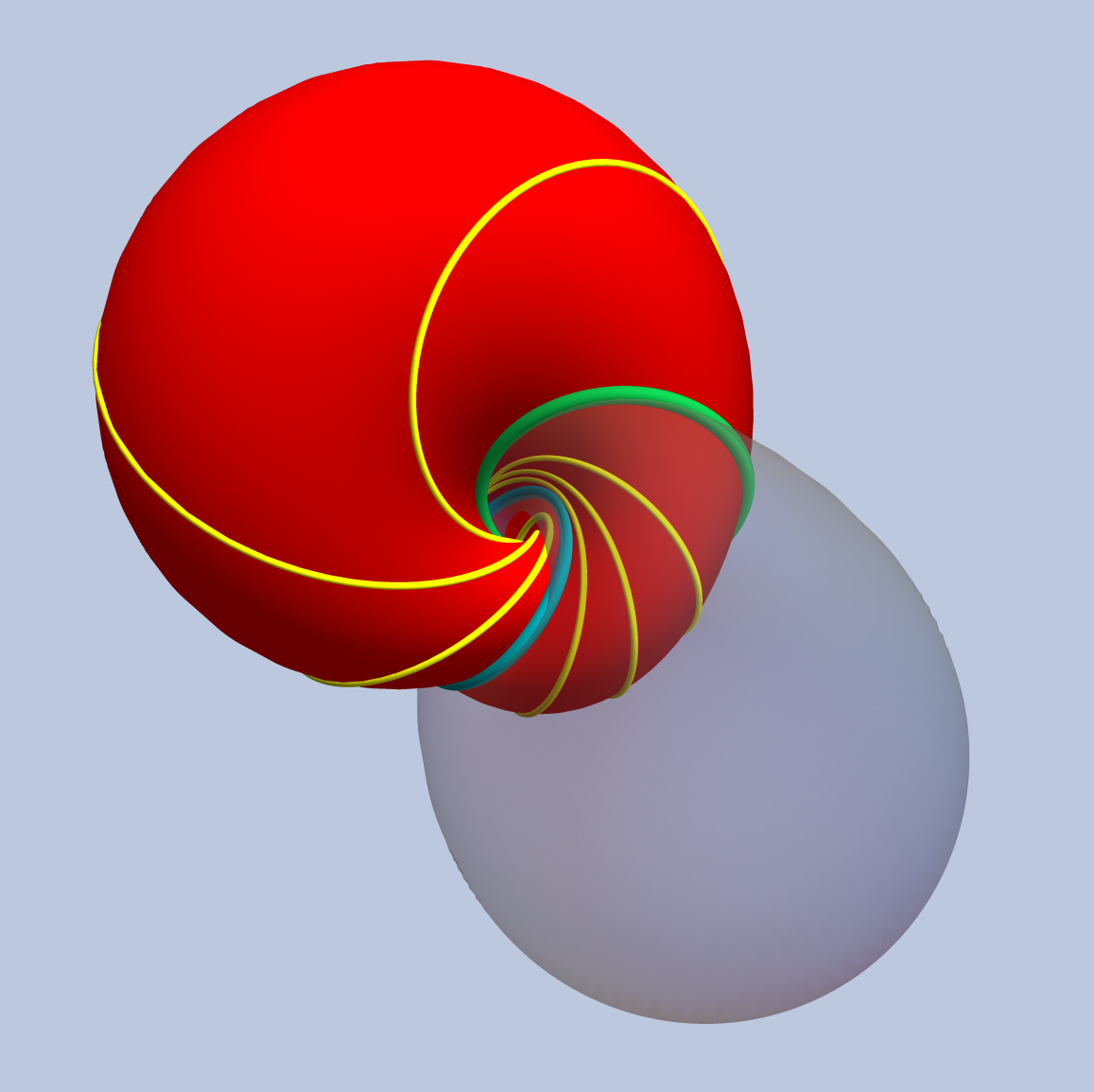}\hfill
\includegraphics[width=0.48\linewidth,height=0.48\linewidth,keepaspectratio]{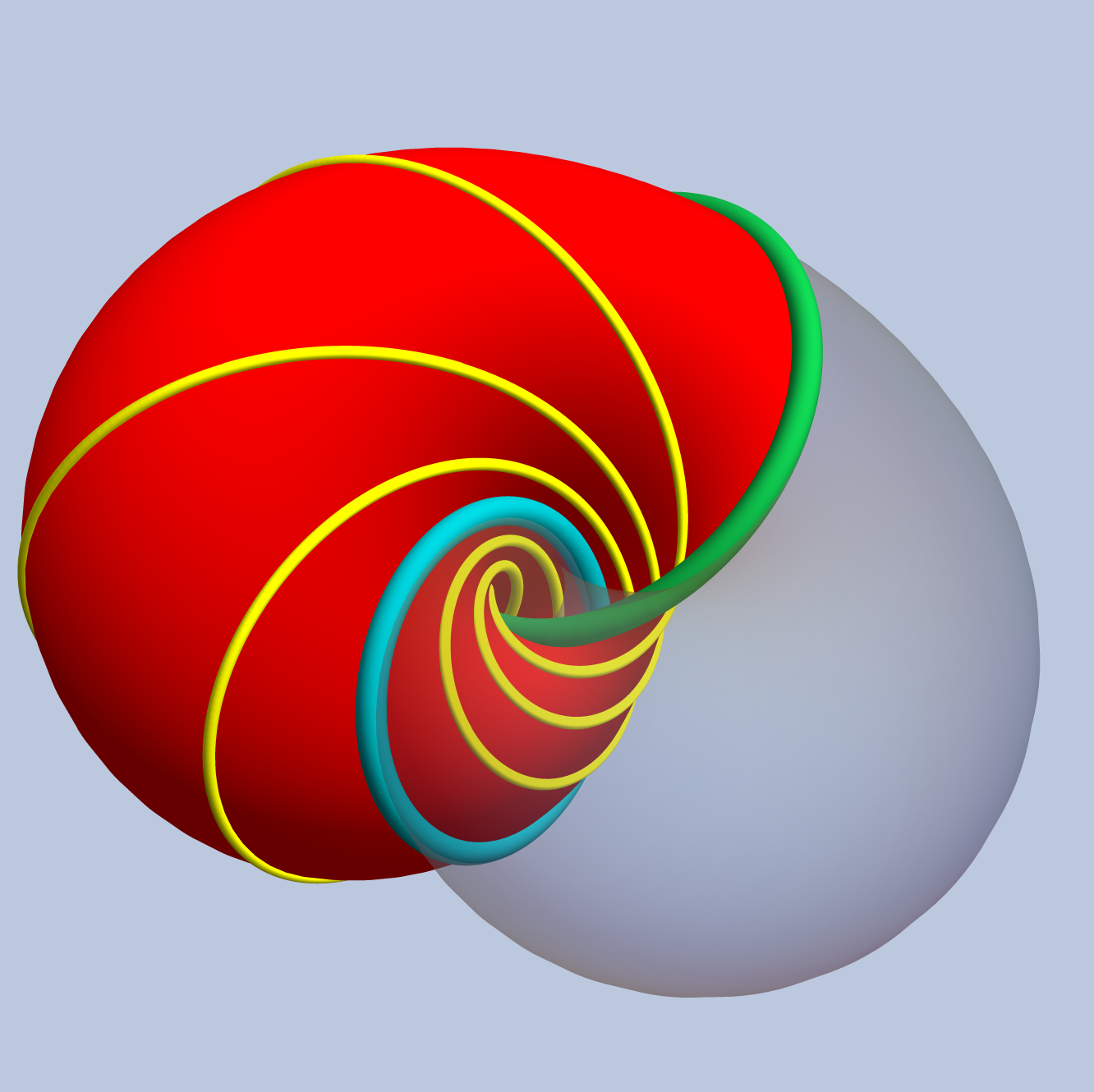}
\captionof{figure}{Isoresonant deformations on Lawson Klein bottles:
$\mathscr L_{+,-2/3}^{\downarrow}$ (left) and
$\mathscr L_{-,1/2}^{\uparrow}$ (right).}
\label{fig:isoresonant-klein-lawson}
\end{minipage}
\end{center}

The positive spherical components of the complementary isoresonant deformations
$\mathscr L_{+,-1/3}^{\uparrow}$ and $\mathscr L_{-,-1/3}^{\downarrow}$,
illustrated in Figure~\ref{fig:isoresonant-complementary-lawson}, sweep out the two effective Lawson cylinders
of the Lawson torus $\tau_{-1,3}$. Their respective
effective Lawson cylinders are shown in light red and dark red, while
the remainder of the compact Lawson torus is translucent blue-gray.
Each cylinder carries three yellow trajectories. The thick green torus
knot is their common separating boundary, corresponding to
$\psi=\psi_{-1,3}^{*}$; the turquoise curves mark the other limiting
boundaries of the effective cylinders.

\begin{center}
\begin{minipage}{\linewidth}
\centering
\includegraphics[width=0.48\linewidth,height=0.48\linewidth,keepaspectratio]{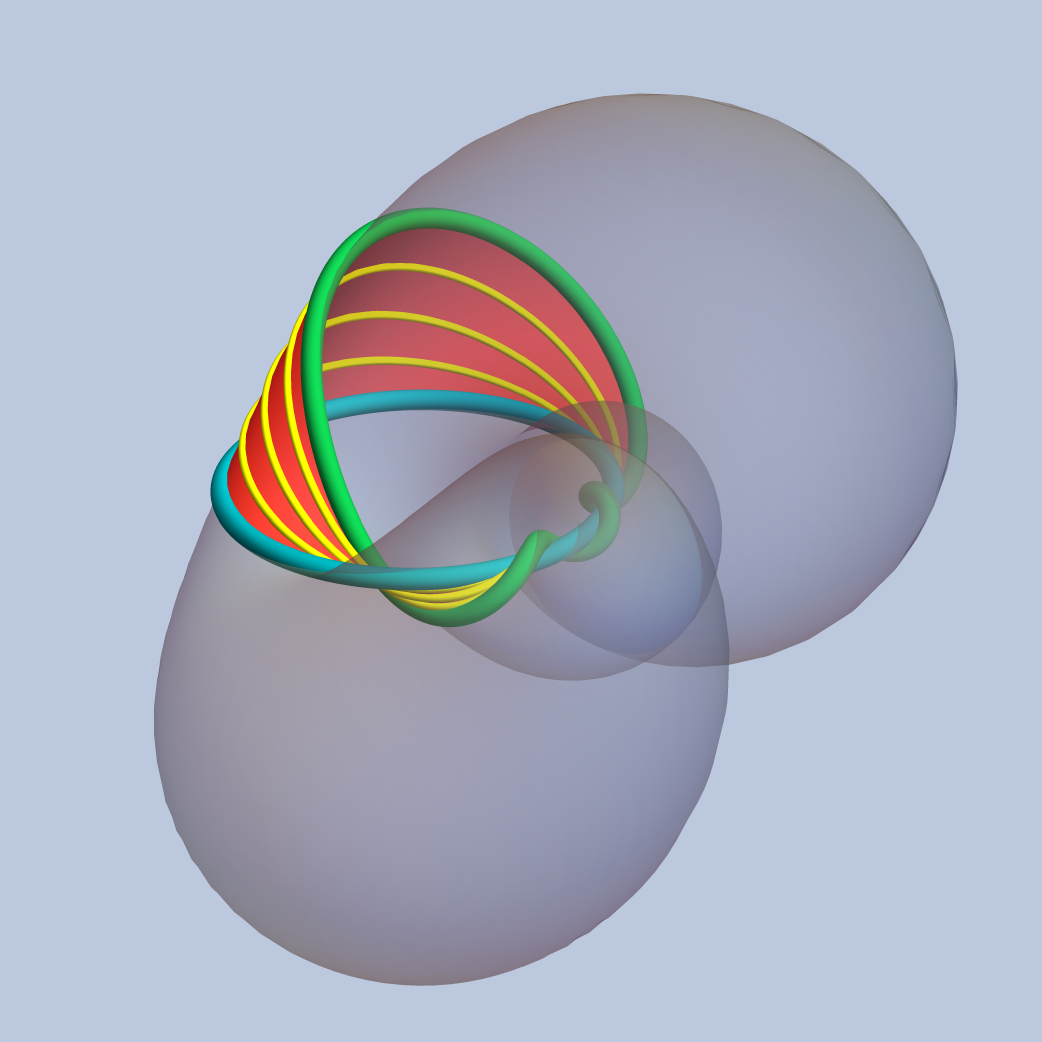}\hfill
\includegraphics[width=0.48\linewidth,height=0.48\linewidth,keepaspectratio]{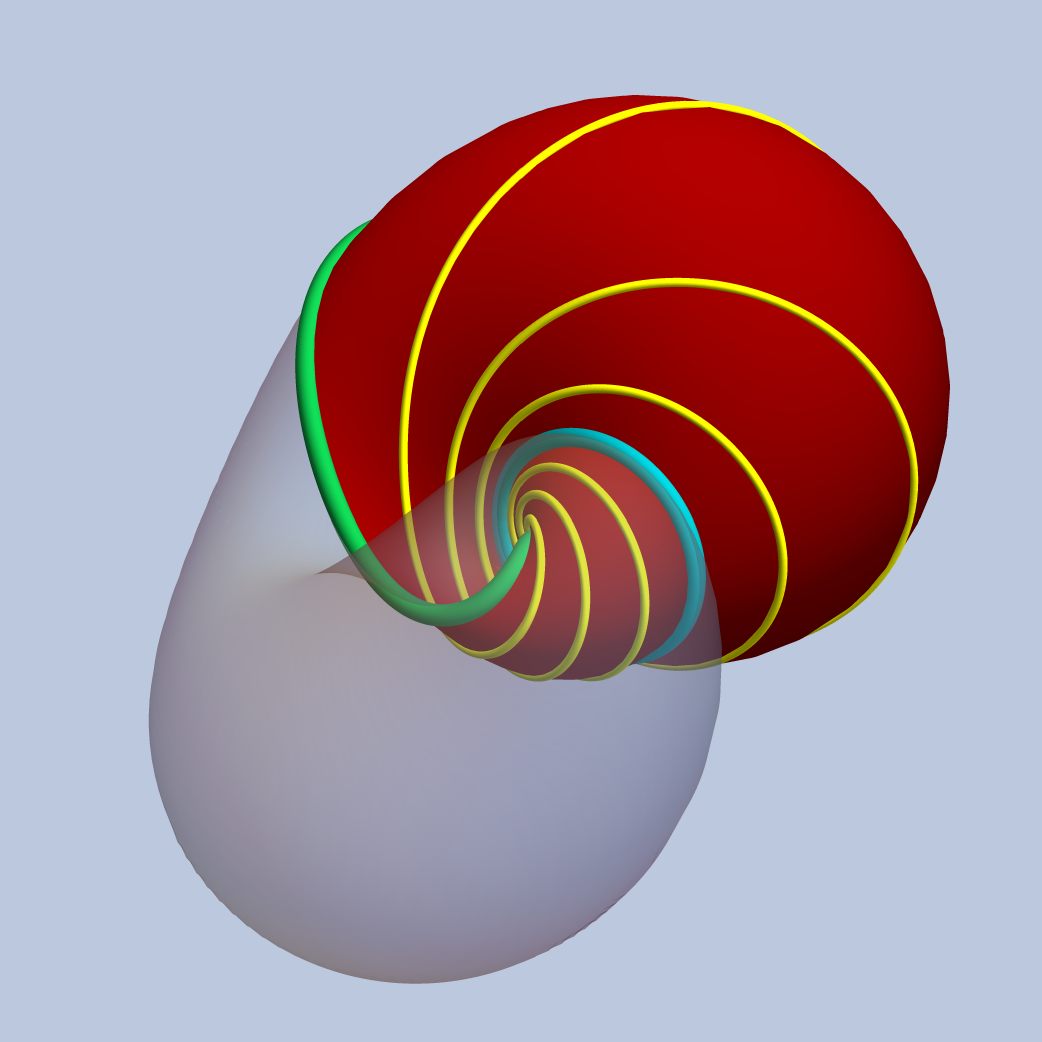}
\captionof{figure}{Complementary isoresonant deformations on the Lawson torus $\tau_{-1,3}$:
$\mathscr L_{+,-1/3}^{\uparrow}$ (left) and $\mathscr L_{-,-1/3}^{\downarrow}$ (right).}
\label{fig:isoresonant-complementary-lawson}
\end{minipage}
\end{center}

\Needspace{8\baselineskip}
\subsection*{4.3. The flip-gluing of complementary isoresonant deformations}
In this subsection, we show that two complementary isoresonant deformations (see Remark~\ref{rem:complementary-deformations})
can be joined real-analytically, after applying the flip to one of them,
through a periodic rolling-ball motion without twist. The resulting family
projects diffeomorphically onto the entire standard Lawson cylinder in $S^3$.
We first describe the corresponding construction in the $(\kappa,\tau)$-plane.

\medskip
\noindent\numberedhead{Definition} Let $(m,n)$ be relatively prime integers
with $n>0$ and $-1/2<m/n<0$. Let $\mathrm{Rf}:\mathbb R^2\to\mathbb R^2$
be the reflection across the $\kappa$-axis and put $p_*=C_+=(-3/2,1)$.
The \emph{geometric flip-gluing} of the complementary resonance loci
$\Sigma^\uparrow_{+,m/n}$ and $\Sigma^\downarrow_{-,m/n}$ is the
subset $\widehat\Sigma_{m/n}$ of the $(\kappa,\tau)$-plane defined by
$\widehat\Sigma_{m/n}=\allowbreak\Sigma^\uparrow_{+,m/n}
\cup\{p_*\}\cup\mathrm{Rf}(\Sigma^\downarrow_{-,m/n})$.
The point $p_*$ is called the \emph{joining point} of the
geometric flip-gluing (see Remark~\ref{rem:resonance-cusp-limits}).
By (4.2), $\mathrm{Rf}(\Sigma_{-,m/n})=\Sigma_{+,m/n}$
and $p_*\in\Sigma_{+,m/n}$. Hence $\widehat\Sigma_{m/n}\subseteq\Sigma_{+,m/n}$.

The algebraic parametrizations (4.3), after a common change of parameter,
yield a global real-analytic parametrization of $\widehat\Sigma_{m/n}$.

\begin{property}\label{prop:geometric-flip-gluing}
$\widehat\Sigma_{m/n}$ is a regular real-analytic embedded curve,
diffeomorphic to an open interval. More precisely, putting
$\widehat I_{m,n}=(t_{m/n,1}^{-1},t_{m/n,3}^{-1})$, the map
\[
\widehat\sigma_{m/n}:\zeta\in\widehat I_{m,n}\longmapsto
(1+2\zeta-8\rho_{m,n}\zeta^3)^{-1/3}
\bigl((2\zeta-3)/2,\,1+2\zeta\bigr)\in\widehat\Sigma_{m/n}
\]
is a real-analytic diffeomorphism.
\end{property}
\begin{proof}
By (4.5), the parameter intervals of the complementary resonance loci are
$I^\uparrow_{+,m/n}=(-\infty,t_{m/n,1})$ and
$I^\downarrow_{-,m/n}=(t_{m/n,3},+\infty)$. After the change of parameter
$\zeta=1/t$, the algebraic parametrizations (4.3) give
\[
\widehat\sigma_{m/n}(\zeta)=
\begin{cases}
\sigma^\uparrow_{+,m/n}(1/\zeta),&\zeta<0,\\[4pt]
p_*,&\zeta=0,\\[4pt]
\mathrm{Rf}\bigl(\sigma^\downarrow_{-,m/n}(1/\zeta)\bigr),&\zeta>0.
\end{cases}
\]
Indeed, for $\zeta\neq0$, we have
$1+2\zeta-8\rho_{m,n}\zeta^3=\zeta^3P_{m,n}(1/\zeta)$.
By the factorization \eqref{eq:resonance-polynomial-factorization} and the
ordering of the roots, this expression does not vanish in
$\widehat I_{m,n}\setminus\{0\}$. Since it equals $1$ at $\zeta=0$,
it is strictly positive throughout $\widehat I_{m,n}$. The three
expressions therefore coincide with the stated formula for
$\widehat\sigma_{m/n}$. Hence this map is real-analytic across $\zeta=0$,
with image precisely $\widehat\Sigma_{m/n}$.
Writing $\widehat\sigma_{m/n}(\zeta)=(\kappa,\tau)$, we obtain
$2\kappa-\tau=-4(1+2\zeta-8\rho_{m,n}\zeta^3)^{-1/3}<0$,
and consequently $\zeta=-(2\kappa+3\tau)/(2(2\kappa-\tau))$.
Thus $\widehat\sigma_{m/n}$ admits a real-analytic left inverse defined
on the open half-plane $2\kappa-\tau<0$, and hence is a real-analytic embedding.
\end{proof}

Let $\gamma_2(u,t)=\mathscr L^\uparrow_{+,m/n}(u,t)$ and
$\gamma_1(u,t)=\mathscr L^\downarrow_{-,m/n}(u,t)$ be the uniform
parametrizations of the two complementary isoresonant deformations
defined in (4.6).

Let $\Phi_{m,n}$ be the real-analytic map defined by
\eqref{eq:isoresonant-reconstruction} with $\delta=1$:
\[
\Phi_{m,n}:\mathtt p\in S^3\longmapsto
\frac{3(m+n)\mathrm i-(n-m)\pi_{\mathrm{cl}}(\mathtt p)}
{|3(m+n)\mathrm i-(n-m)\pi_{\mathrm{cl}}(\mathtt p)|}\in S^2.
\]

\medskip
\noindent\numberedhead{Definition}\label{def:flip-gluing} The \emph{flip-gluing} of $\gamma_2$ and $\gamma_1$ is the family $\gamma_2\star\gamma_1:S^1\times\widehat I_{m,n}\to\mathcal Q$,
defined by
\begin{equation}\tag{4.11}\label{eq:flip-gluing}
(\gamma_2\star\gamma_1)(u,\zeta)=
\begin{cases}
\mathcal F\bigl(\gamma_2(u,1/\zeta)\bigr),&\zeta<0,\\[5pt]
\bigl(\mathtt P_*(u),\mathtt p_*(u)\bigr),&\zeta=0,\\[5pt]
\gamma_1(u,1/\zeta),&\zeta>0.
\end{cases}
\end{equation}
Here $\mathcal F$ is the flip introduced in Remark~\ref{rem:flip},
$\mathtt p_*(u)=\Lambda_{m,n}(u,\psi_{m,n}^*/2)$ and
$\mathtt P_*(u)=\Phi_{m,n}(\mathtt p_*(u))$, with
$\psi_{m,n}^*$ as in \eqref{eq:critical-hopf-angle} and $\Lambda_{m,n}$
as in Remark~\ref{rem:lawson-cylinder}.
The curve $u\mapsto(\mathtt P_*(u),\mathtt p_*(u))$ is called the
\emph{intermediate curve} of the flip-gluing.

\begin{proposition}\label{prop:flip-gluing}
The flip-gluing $\gamma_2\star\gamma_1$ is a real-analytic embedding
of $S^1\times\widehat I_{m,n}$ into $\mathcal Q$, whose image is the
 graph of the restriction of $\Phi_{m,n}$ to the standard Lawson cylinder
$\mathfrak c_{m/n}$:
$\operatorname{Im}(\gamma_2\star\gamma_1)=\allowbreak
\{(\Phi_{m,n}(\mathtt p),\mathtt p):\mathtt p\in\mathfrak c_{m/n}\}$.
Consequently, the map
\[
\widehat\gamma_{m,n}:(u,p)\in S^1\times\widehat\Sigma_{m/n}\longmapsto
(\gamma_2\star\gamma_1)\bigl(u,\widehat\sigma_{m/n}^{-1}(p)\bigr)\in\mathcal Q
\]
is a real-analytic embedding. Its $S^3$-component
$\widehat\gamma_{m,n,+}:S^1\times\widehat\Sigma_{m/n}\to S^3$
is a real-analytic diffeomorphism onto the entire standard Lawson
cylinder $\mathfrak c_{m/n}$. For every $p\neq p_*$, the curve
$u\mapsto\widehat\gamma_{m,n}(u,p)$ is a regular periodic rolling-ball
motion with twist (a spacelike curve tangent to $\mathcal D_3$).
At $p=p_*$, the intermediate curve $u\mapsto(\mathtt P_*(u),\mathtt p_*(u))$
is a regular periodic rolling-ball motion without twist (a curve tangent
to $\mathcal D_2$).
\end{proposition}
\begin{proof}
By \eqref{eq:isoresonant-hopf-angle}, after the change of parameter $\zeta=1/t$,
the Hopf angles of the two complementary deformations are restrictions of
the function $\Psi:\widehat I_{m,n}\to(0,\pi)$, defined by
\[
\tan^2\frac{\Psi(\zeta)}2
=-\frac{m(2m+n)}{n(m+2n)}
\frac{D_{m,n}+2n(m+n)\zeta}
{D_{m,n}+2m(m+n)\zeta}.
\]
The factorization \eqref{eq:resonance-polynomial-factorization} gives
$\widehat I_{m,n}=(-D_{m,n}/[2n(m+n)],-D_{m,n}/[2m(m+n)])$.
Since $-1/2<m/n<0$, the function $\zeta\mapsto\tan^2(\Psi(\zeta)/2)$
is a nonconstant fractional linear function, strictly positive on
$\widehat I_{m,n}$, with limits $0$ and $+\infty$ at its left and right
endpoints, respectively. It is therefore a real-analytic diffeomorphism
onto $(0,+\infty)$. Consequently, $\Psi$ is a real-analytic diffeomorphism
from $\widehat I_{m,n}$ onto $(0,\pi)$. Moreover, by
\eqref{eq:critical-hopf-angle}, $\Psi(0)=\psi_{m,n}^*$.

Define $\mathtt p(u,\zeta)=\Lambda_{m,n}(u,\Psi(\zeta)/2)$.
Recall that $\delta=-1$ on $\Omega_+^\uparrow$, $\delta=1$ on
$\Omega_-^\downarrow$, and
$\mathcal F(\mathtt P,\mathtt p)=(-\mathtt P,\mathtt p)$.
By (4.6) and (4.10), we have
\[
(\gamma_2\star\gamma_1)(u,\zeta)
=\bigl(\Phi_{m,n}(\mathtt p(u,\zeta)),\mathtt p(u,\zeta)\bigr)
\]
for $\zeta\neq0$. By Definition~\ref{def:flip-gluing} and the identity
$\Psi(0)=\psi_{m,n}^*$, the same formula holds at $\zeta=0$.

Since both $\Psi/2:\widehat I_{m,n}\to(0,\pi/2)$ and
$\Lambda_{m,n}:S^1\times(0,\pi/2)\to\mathfrak c_{m/n}$ are real-analytic
diffeomorphisms, the map $(u,\zeta)\mapsto\mathtt p(u,\zeta)$ is a real-analytic
diffeomorphism onto $\mathfrak c_{m/n}$. The preceding identity shows that
$\gamma_2\star\gamma_1$ is a real-analytic embedding whose image is the
graph of the restriction of $\Phi_{m,n}$ to $\mathfrak c_{m/n}$. The
assertions concerning $\widehat\gamma_{m,n}$ and its $S^3$-component
now follow from Property~\ref{prop:geometric-flip-gluing}.

Since $\gamma_2\star\gamma_1$ is an embedding, all the curves of the
family are regular and periodic. For $\zeta\neq0$, they are rolling-ball
motions with twist, by Definition~\ref{def:flip-gluing} and the invariance of the rolling
distributions under the flip (see Remark~\ref{rem:flip}). By continuity, the curve corresponding
to $\zeta=0$ is also tangent to $\mathcal D_3$. It remains to show that
it has no twist. Let $\lambda_*(u)$ denote the coefficient in (1.7)
for the intermediate curve. Since
$\mathtt p_*'\mathtt p_*^{-1}=\bigl((m+n)\mathrm i-(n-m)\pi_{\mathrm{cl}}(\mathtt p_*)\bigr)/2$
and $\langle\mathrm i,\pi_{\mathrm{cl}}(\mathtt p_*)\rangle=\cos\psi_{m,n}^*$,
taking the scalar product of (1.7) with $\mathtt P_*=\Phi_{m,n}(\mathtt p_*)$ yields
\[
\lambda_*(u)=\left\langle\mathtt p_*'\mathtt p_*^{-1},\mathtt P_*\right\rangle
=\frac{2\bigl(D_{m,n}-(n^2-m^2)\cos\psi_{m,n}^*\bigr)}
{|3(m+n)\mathrm i-(n-m)\pi_{\mathrm{cl}}(\mathtt p_*)|}=0.
\]
Here we have used the identity $\cos\psi_{m,n}^*=D_{m,n}/(n^2-m^2)$,
which follows from \eqref{eq:critical-hopf-angle}. Thus the intermediate
curve is a regular periodic rolling-ball motion without twist, tangent
to $\mathcal D_2$.
\end{proof}

\Needspace{6\baselineskip}
Figure~\ref{fig:flip-gluing-lawson} illustrates the geometric flip-gluing
and its realization by periodic rolling-ball motions for $(m,n)=(-1,3)$.

\begin{center}
\begin{minipage}{\linewidth}
\centering
\includegraphics[width=0.48\linewidth,height=0.48\linewidth,keepaspectratio]{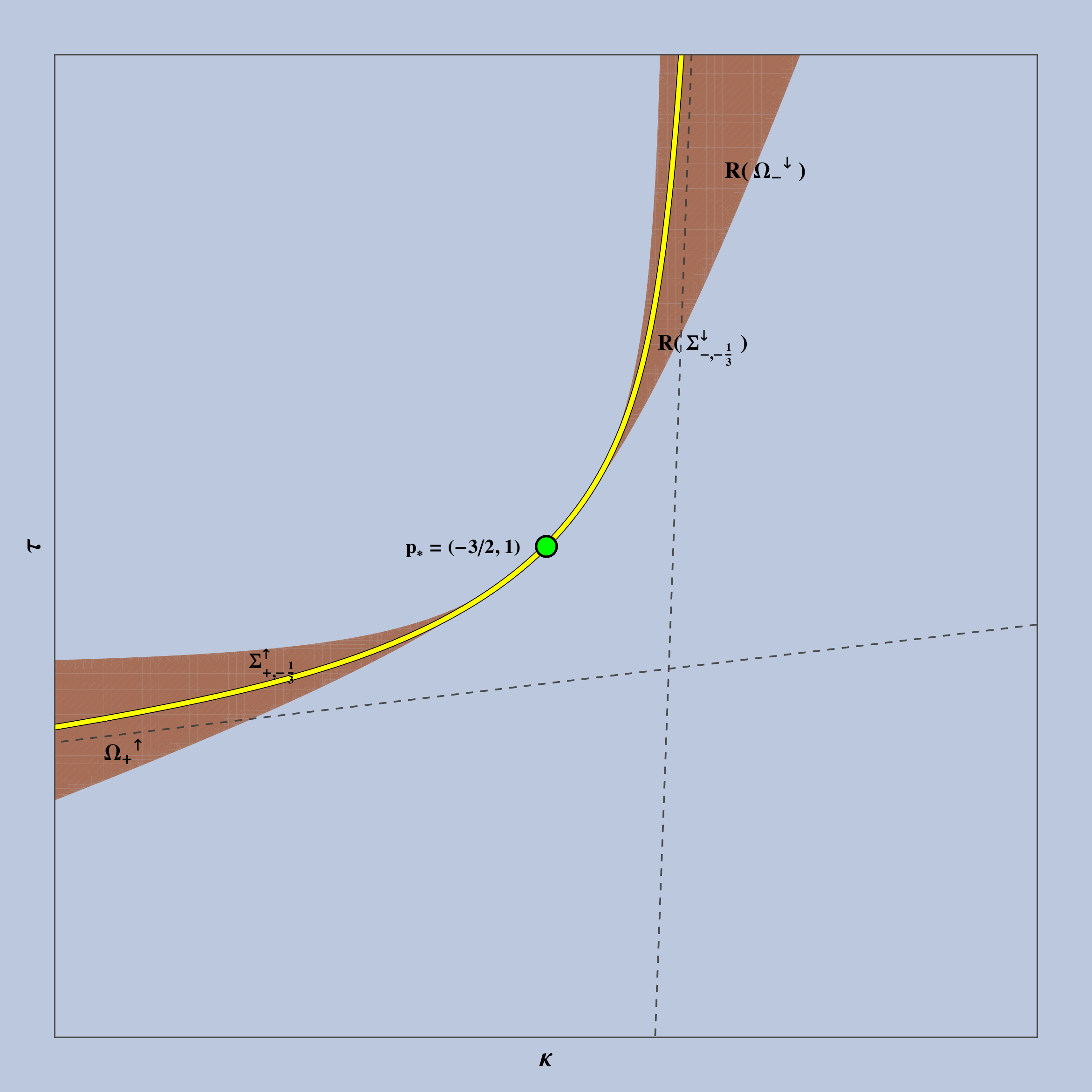}\hfill
\includegraphics[width=0.48\linewidth,height=0.48\linewidth,keepaspectratio]{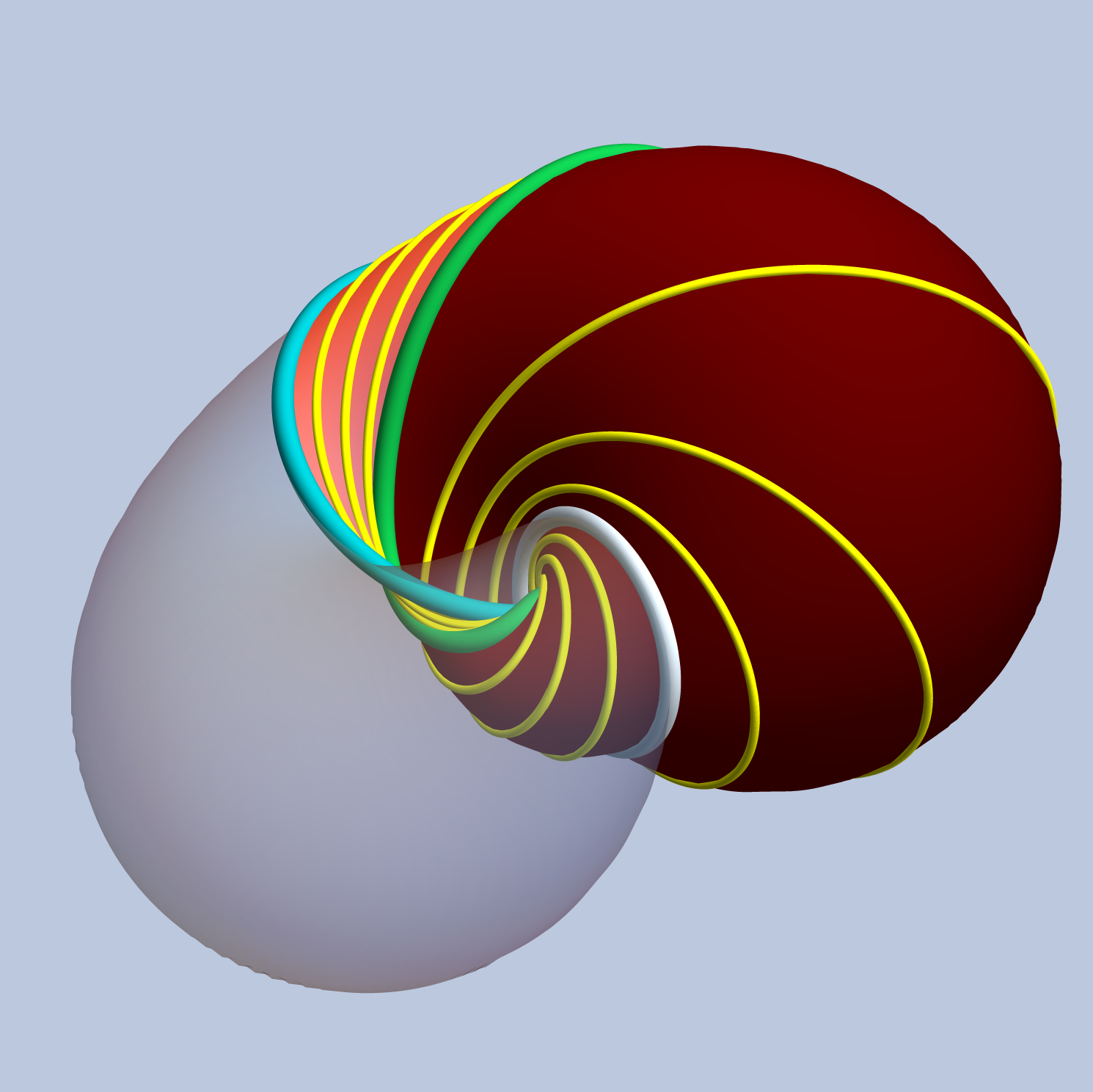}
\captionof{figure}{Geometric flip-gluing of complementary resonance
loci and its realization by periodic rolling-ball motions for
$(m,n)=(-1,3)$. Left: the real-analytic curve
$\widehat\Sigma_{-1/3}$, with the green joining point and the original
and reflected resonance loci. Right: the corresponding Lawson
surface, whose two effective cylinders are separated by the green
torus knot of the intermediate rolling-ball motion.}
\label{fig:flip-gluing-lawson}
\end{minipage}
\end{center}

\Needspace{8\baselineskip}
\subsection*{4.4. Kinematics of isoresonant deformations and flip-gluings}

We now study the kinematics of the full-cylinder isoresonant
deformations and of the flip-gluings of complementary deformations.
In each case, the $S^3$-component parametrizes an entire standard
Lawson cylinder.

By Theorem~\ref{thm:isoresonant-lawson}, the angle ranges in \eqref{eq:isoresonant-angle-ranges}, and
Proposition~\ref{prop:flip-gluing}, the Hopf angle provides a
real-analytic diffeomorphism from the respective deformation interval
onto $(0,\pi)$. We therefore use $\psi$ as the common deformation
parameter, so that the $S^3$-component is $\Lambda_{m,n}(u,\psi/2)$.
We shall describe the physical kinematics of these families in terms
of two quantities independent of the parametrization of the
individual rolling-ball motions.

We use the quaternionic parametrizations (4.6)
and \eqref{eq:flip-gluing}, with the fixed $\mathrm i$-axis as the axis of symmetry.
Let $h=3\langle\mathtt P,\mathrm i\rangle$ denote the signed height
of the contact circle on the fixed sphere, let $\omega_{\mathrm c}$
denote the signed angular velocity of the contact point about this axis,
and let $\chi$ denote the signed twist of the moving sphere, as defined
in (1.1). For the homogeneous normal forms \eqref{eq:homogeneous-spherical-normal-form}, parametrized by
their natural parameter, $\omega_{\mathrm c}=\alpha+\beta$, where
$\alpha,\beta$ are the geometric frequencies defined by \eqref{eq:homogeneous-alpha-beta}.

We define the \emph{normalized twist} by
$\widetilde\chi=\chi/\omega_{\mathrm c}$. It measures the instantaneous
signed twisting rate per unit angular displacement of the contact
point. Since both angular velocities are multiplied by the same factor
under a regular reparametrization, their ratio is independent of the
chosen parameter. In particular, with respect to the uniform periodic
parameter $u$, one has $\omega_{\mathrm c}=m+n>0$ for all three types
of families, including the intermediate null motion of the flip-gluing.

The height function $h$ and the normalized twist $\widetilde\chi$
describe, respectively, the geometry of the contact circles and the
relative twisting of the moving sphere. Both remain meaningful for
the intermediate null motion of a flip-glued family.

Put $r=(n-m)/(n+m)>0$. The spherical normal forms \eqref{eq:homogeneous-spherical-normal-form}--\eqref{eq:homogeneous-colatitude},
together with the flip-gluing construction \eqref{eq:flip-gluing}, yield the following
expressions, valid for all three types of families:
\begin{equation}\tag{4.12}\label{eq:height-normalized-twist}
h(\psi)=3(3-r\cos\psi)(9+r^2-6r\cos\psi)^{-1/2},\;
\widetilde\chi(\psi)=(3+r^2-4r\cos\psi)(9+r^2-6r\cos\psi)^{-1/2}.
\end{equation}

For the two full-cylinder isoresonant regimes, these expressions
follow directly from \eqref{eq:homogeneous-psi}--\eqref{eq:homogeneous-twist-speed}, since $\delta=1$. For the
flip-glued families, applying $\mathcal F$ to the first complementary
deformation reverses the signs of both the height and the signed
twist, while leaving $\omega_{\mathrm c}$ unchanged. Consequently,
the same expressions hold throughout the flip-gluing, with respect
to the common uniform periodic parameter $u$.

Both functions are real-analytic on $(0,\pi)$. Direct differentiation of \eqref{eq:height-normalized-twist}
gives
\[
\begin{aligned}
h'(\psi)
&=3r^2\sin\psi\,(r-3\cos\psi)
(9+r^2-6r\cos\psi)^{-3/2},\\[6pt]
\widetilde\chi'(\psi)
&=r\sin\psi\,(r^2+27-12r\cos\psi)
(9+r^2-6r\cos\psi)^{-3/2}.
\end{aligned}
\]
The qualitative behavior of the two functions depends only on the
characteristic ratio $m/n$, or equivalently on $r$.

\medskip

\noindent\emph{The component $\Omega_-^\uparrow$.} Suppose
$0<m/n<1$, so that $0<r<1$. The height function is strictly positive
throughout the deformation and tends to $3$ at both endpoints of the
Hopf-angle interval. It decreases to a unique interior minimum,
attained at $\psi_h=\arccos(r/3)$, with
$h(\psi_h)=(9-r^2)^{1/2}$, and subsequently increases towards $3$.
Consequently, as $\psi$ increases, the contact circles expand from
the north pole of the fixed sphere, reach their maximal radius, and
then contract towards the same pole. Throughout the deformation, the
contact circles remain in the northern hemisphere. The normalized
twist $\widetilde\chi$ is strictly positive and strictly increasing
on $(0,\pi)$, with limiting values
\[
\lim_{\psi\to0^+}\widetilde\chi(\psi)=1-r=2m(m+n)^{-1},\qquad
\lim_{\psi\to\pi^-}\widetilde\chi(\psi)=1+r=2n(m+n)^{-1}.
\]
Thus, although the radii of the contact circles first increase and
then decrease, the twist per unit angular displacement of the contact
point increases monotonically throughout the deformation.

\medskip
\noindent\emph{The component $\Omega_+^\downarrow$.} Suppose
$-1<m/n<-1/2$, so that $r>3$. The height function is strictly
increasing from $-3$ to $3$. It vanishes precisely at
$\psi_0=\arccos(3r^{-1})$, when the contact circle coincides with the
equator of the fixed sphere. Thus, as $\psi$ increases, the contact
circles expand from the south pole to the equator, where they attain
their maximal possible radius, and subsequently contract towards the
north pole. The normalized twist remains strictly positive throughout
the deformation, with limiting values
\[
\lim_{\psi\to0^+}\widetilde\chi(\psi)=r-1,\qquad
\lim_{\psi\to\pi^-}\widetilde\chi(\psi)=r+1.
\]
Its monotonicity depends on the characteristic ratio.

If $3<r<9$, equivalently $-4/5<m/n<-1/2$, the normalized twist
initially decreases, attains a unique interior minimum at
$\psi_\chi=\arccos\bigl((r^2+27)(12r)^{-1}\bigr)$, with
$\widetilde\chi(\psi_\chi)=2\sqrt2\,3^{-1}\sqrt{r^2-9}$, and
subsequently increases. Moreover, $\psi_\chi<\psi_0$, so that the
minimum of the normalized twist occurs before the contact circle
reaches the equator.

If $r\geq9$, equivalently $-1<m/n\leq-4/5$, the normalized twist
is strictly increasing throughout the deformation. Thus, unlike the
qualitative behavior of the height function, the existence of an
interior minimum of the normalized twist depends on the characteristic
numbers.

\medskip
\noindent\emph{The flip-glued families.} Suppose $-1/2<m/n<0$, so that $1<r<3$, and consider the flip-gluing
of the two complementary isoresonant deformations. By
Proposition~\ref{prop:flip-gluing}, the $S^3$-component of the
flip-gluing is a real-analytic diffeomorphism onto the standard Lawson
cylinder $\mathfrak c_{m/n}$. Hence, the Hopf angle $\psi\in(0,\pi)$
parametrizes the entire family, including the intermediate
rolling-ball motion, which corresponds to $\psi=\psi_{m,n}^*$.
The height function is strictly positive throughout the deformation
and tends to $3$ at both endpoints. It decreases to a unique interior
minimum, attained at $\psi_h=\arccos(r/3)$, with
$h(\psi_h)=\sqrt{9-r^2}$, and subsequently increases towards $3$.
Consequently, as $\psi$ increases, the contact circles expand from
the north pole, reach their maximal radius, and then contract towards
the same pole, remaining entirely in the northern hemisphere. The
normalized twist is strictly increasing on $(0,\pi)$, with limiting
values
\[
\lim_{\psi\to0^+}\widetilde\chi(\psi)=1-r=2m(m+n)^{-1}<0,\qquad
\lim_{\psi\to\pi^-}\widetilde\chi(\psi)=1+r=2n(m+n)^{-1}>0.
\]
It vanishes at the unique value
$\psi_{m,n}^*=\arccos((r^2+3)/(4r))$, which is precisely the Hopf
angle of the intermediate rolling-ball motion introduced in \S4.3.
Moreover, $\psi_{m,n}^*<\psi_h$. Thus, the vanishing of the normalized
twist occurs strictly before the contact circle attains its maximal
radius. At the intermediate motion, the contact circle is
nondegenerate, with height
$h(\psi_{m,n}^*)=3(2\sqrt2)^{-1}(9-r^2)^{1/2}$, and the normalized
twist vanishes. The intermediate member is therefore a regular
periodic rolling-ball motion without twist.

For $\psi\neq\psi_{m,n}^*$, the flip-glued motions have nonzero twist. The
normalized twist is negative for $0<\psi<\psi_{m,n}^*$ and positive
for $\psi_{m,n}^*<\psi<\pi$. With respect to the uniform periodic
parameter $u$, for which $\omega_{\mathrm c}>0$, and the right-hand
convention of \S1.1, the moving sphere instantaneously twists clockwise
on the first branch and counterclockwise on the second, as viewed
from the positive side of the common normal. Thus, as the deformation
parameter $\psi$ varies, the flip-gluing passes analytically from
periodic rolling-ball motions with negative normalized twist to
motions with positive normalized twist, through the intermediate motion.
Since the
normalized twist is independent of the parametrization of the
individual motions, the change of sign has a genuine kinematic meaning
and is not an artifact of the uniform periodic parameter.

An animation illustrating the flip-gluing for $(m,n)=(-2,5)$,
together with the associated Lawson geometry and the corresponding
rolling-ball kinematics, is available in \cite{MussoZenodo2026}.

\section*{Further developments}
A natural continuation of the present work concerns the variational
problem for the total strain functional
$\mathcal A(\gamma)=\int_\gamma\eta_\gamma$ on generic rolling-ball
motions. In a separate investigation, we have derived the corresponding
Euler--Lagrange equations and shown that, after one integration, they
admit a Hamiltonian formulation in terms of the integrable system of
Ramani, Dorizzi, and Grammaticos \cite{RamaniDorizziGrammaticos1982},
including its one-parameter deformation studied by Hietarinta
\cite{Hietarinta1983}. The deformation parameter arises from a constant
of integration. Semmel and van Straten \cite{SemmelVanStraten2013}
established the algebraic complete integrability of this system,
showing that the generic complex common level sets of its first
integrals compactify to $(1,6)$-polarized abelian surfaces on which
the Hamiltonian vector fields extend as translation-invariant vector fields.

In the contact-geometric formulation of the variational problem, one
of the two independent first integrals of the reduced Hamiltonian system
pulls back to a function of the $G_{2,2}$-moment map, whereas the other
yields an additional polynomial first integral. Together with the first
integrals furnished by the moment map, this additional integral yields
infinitesimal noncommutative integrability (cf.~\cite{Jovanovic2025} for
the general framework of noncommutative contact integrability).

The geometry of the real invariant manifolds, the reconstruction of
extremals, and the characterization of closed extremals remain subjects
for further investigation.

\medskip
\Needspace{8\baselineskip}
\noindent\textbf{Declaration of AI use.} The research presented in this article was developed through an extensive and sustained interaction between the author and OpenAI's ChatGPT. This interaction contributed substantially to the exploration of mathematical ideas, the formulation and development of results, the elaboration and critical examination of proofs, the interpretation of geometric phenomena, and the development of computational algorithms. ChatGPT also assisted in the preparation and revision of the manuscript and its supplementary material. The author takes full responsibility for the mathematical results and the scientific content of the article.

\medskip
\Needspace{6\baselineskip}
\noindent\textbf{Acknowledgements.} The author gratefully acknowledges the intellectual and computational assistance of ChatGPT, affectionately nicknamed A.~Vera, whose continuous involvement accompanied the development of this work. Special thanks also go to Mac Mahon, the computer on which the extensive graphical and numerical computations were performed, for its remarkable computational endurance and seemingly inexhaustible patience.

\medskip
\begingroup\linespread{1.01}
\endgroup

\bigskip
\noindent (E. Musso) Dipartimento di Scienze Matematiche ``G. L. Lagrange'',
Politecnico di Torino, Corso Duca degli Abruzzi 24, I-10129 Torino, Italy.

\smallskip
\noindent \textit{E-mail address:} \href{mailto:emilio.musso@polito.it}{emilio.musso@polito.it}


\small
\begin{thebibliography}{99}
\setlength{\itemsep}{0.5pt}
\bibitem{Agrachev2007}
A. A. Agrachev, \emph{Rolling balls and octonions}, \emph{Proceedings of the Steklov Institute of Mathematics} \textbf{258} (2007), 13--22. \href{https://doi.org/10.1134/S0081543807030030}{DOI}. \href{https://arxiv.org/pdf/math/0611812}{PDF}.

\bibitem{AgrachevZelenko2006}
A. A. Agrachev and I. Zelenko, \emph{Nurowski's conformal structures for $(2,5)$-distributions via dynamics of abnormal extremals}, \emph{RIMS Kôkyûroku} \textbf{1502} (2006), 204--218. \href{https://arxiv.org/pdf/math/0605059}{PDF}.
\bibitem{Agricola2008}
I. Agricola, \emph{Old and new on the exceptional Lie group $G_2$}, \emph{Notices of the American Mathematical Society} \textbf{55}, no. 8 (2008), 922--929. \href{https://geometry-marburg.de/wp-content/uploads/2025/09/G2-notices.pdf}{PDF}.

\bibitem{AnNurowski2014}
D. An and P. Nurowski, \emph{Twistor space for rolling bodies}, \emph{Communications in Mathematical Physics} \textbf{326} (2014), 393--414. \href{https://doi.org/10.1007/s00220-013-1839-2}{DOI}. \href{https://arxiv.org/pdf/1210.3536}{PDF}. \href{https://arxiv.org/abs/1210.3536}{online}.

\bibitem{Appell1899}
P. Appell, \emph{Les mouvements de roulement en dynamique}, Scientia, Carré et Naud, Paris, 1899. With two notes by J. Hadamard. \href{https://www.neo-classical-physics.info/uploads/3/4/3/6/34363841/appell\_-\_rolling\_motions.pdf}{PDF}.

\bibitem{BaezHuerta2014}
J. C. Baez and J. Huerta, \emph{$G_2$ and the rolling ball}, \emph{Transactions of the American Mathematical Society} \textbf{366}, no. 10 (2014), 5257--5293. \href{https://doi.org/10.1090/S0002-9947-2014-05977-1}{DOI}. \href{https://math.ucr.edu/home/baez/ball.pdf}{PDF}.

\bibitem{BorHernandezLamoneda2023}
G. Bor and L. Hernández Lamoneda, \emph{Dancing polygons, rolling balls, and the Cartan--Engel distribution}, \emph{New York Journal of Mathematics} \textbf{29} (2023), 981--1015. \href{https://nyjm.albany.edu/j/2023/29-38v.pdf}{PDF}.

\bibitem{BorMontgomery2009}
G. Bor and R. Montgomery, \emph{G$_2$ and the rolling distribution}, \emph{L'Enseignement Mathématique} \textbf{55}, no. 1--2 (2009), 157--196. \href{https://doi.org/10.4171/LEM/55-1-8}{DOI}. \href{https://arxiv.org/pdf/math/0612469}{PDF}. \href{https://arxiv.org/abs/math/0612469}{online}.

\bibitem{Bour1865}
E. Bour, \emph{Cours de mécanique et machines professé à l'École polytechnique.
Premier fascicule: Cinématique}, avec atlas de 30 planches in-4\textdegree,
Gauthier-Villars, Paris, 1865. Digitized copy: \href{https://histoire.ec-lyon.fr/docannexe/file/1804/10563v01.pdf}{PDF}.

\bibitem{BryantHsu1993}
R. L. Bryant and L. Hsu, \emph{Rigidity of integral curves of rank 2 distributions}, \emph{Inventiones Mathematicae} \textbf{114}, no. 1 (1993), 435--461. \href{https://doi.org/10.1007/BF01232676}{DOI}.

\bibitem{Cartan1893}
É. Cartan, \emph{Sur la structure des groupes finis et continus}, \emph{Comptes rendus de l'Académie des sciences de Paris} \textbf{116} (1893), 784--786. \href{https://commons.wikimedia.org/wiki/File:Comptes_rendus_hebdomadaires_des_s\%C3\%A9ances_de_l\%E2\%80\%99Acad\%C3\%A9mie_des_sciences\%2C_tome_116\%2C_1893.djvu}{online}.

\bibitem{Cartan1894}
É. Cartan, \emph{Sur la structure des groupes de transformations finis et continus}, Doctoral thesis, Nony, Paris, 1894; reprinted in \emph{\OE uvres compl\`etes}, Partie I, vol. 1, \emph{Groupes de Lie}, Gauthier-Villars, Paris, 1952. \href{https://books.google.com/books?id=JY8LAAAAYAAJ}{online}.

\bibitem{Cartan1910}
É. Cartan, \emph{Les systèmes de Pfaff à cinq variables et les équations aux dérivées partielles du second ordre}, \emph{Annales scientifiques de l'École Normale Supérieure} (ser. 3) \textbf{27} (1910), 109--192. \href{https://doi.org/10.24033/asens.618}{DOI}. \href{https://www.numdam.org/article/ASENS\_1910\_3\_27\_\_109\_0.pdf}{PDF}. \href{https://www.numdam.org/articles/10.24033/asens.618/}{online}.

\bibitem{Cartan1914}
É. Cartan, \emph{Les groupes réels simples, finis et continus}, \emph{Annales scientifiques de l'École Normale Supérieure} (ser. 3) \textbf{31} (1914), 263--355. Included for the historical distinction between complex and real forms. \href{https://doi.org/10.24033/asens.676}{DOI}. \href{https://www.numdam.org/article/ASENS\_1914\_3\_31\_\_263\_0.pdf}{PDF}.

\bibitem{Cartan1935}
\'E. Cartan, \emph{La m\'ethode du rep\`ere mobile, la th\'eorie des groupes continus et les espaces g\'en\'eralis\'es}, Expos\'es de g\'eom\'etrie V, Hermann, Paris, 1935.

\bibitem{CecilRyan2025}
T. E. Cecil and P. J. Ryan, \emph{On the Work of Cartan and M\"unzner on Isoparametric Hypersurfaces}, \emph{Axioms} \textbf{14}, no. 1 (2025), 56. \href{https://doi.org/10.3390/axioms14010056}{DOI}. \href{https://arxiv.org/pdf/2411.04231}{PDF}. \href{https://arxiv.org/abs/2411.04231}{online}.

\bibitem{Chaplygin1897}
S. A. Chaplygin, \emph{Sur une généralisation possible du théorème des aires avec application au problème du roulement des sphères}, \emph{Matematicheskii Sbornik} \textbf{20}, no. 1 (1897), 1--32. Russian original; French bibliographic title. \href{https://www.mathnet.ru/eng/sm7986}{online}.

\bibitem{Chern1985}
S.-S. Chern, \emph{Moving frames}, \emph{Ast\'erisque}, hors s\'erie (1985), 67--77. \href{https://www.numdam.org/article/AST\_1985\_\_S131\_\_67\_0.pdf}{PDF}. \href{https://www.numdam.org/item/AST_1985__S131__67_0/}{online}.

\bibitem{Clelland2017}
J. N. Clelland, \emph{From Frenet to Cartan: The Method of Moving Frames}, Graduate Studies in Mathematics, vol. 178, American Mathematical Society, Providence, RI, 2017. \href{https://doi.org/10.1090/gsm/178}{DOI}.

\bibitem{Darboux1896}
G. Darboux, \emph{Leçons sur la théorie générale des surfaces et les applications géométriques du calcul infinitésimal, quatrième partie}, Gauthier-Villars, Paris, 1896. Contains the chapter ``Roulement de deux surfaces'', beginning at p. 111.

\bibitem{Engel1893}
F. Engel, \emph{Sur un groupe simple à quatorze paramètres}, \emph{Comptes rendus de l'Académie des sciences de Paris} \textbf{116} (1893), 786--788.

\bibitem{Gray1969}
A. Gray, \emph{Vector cross products on manifolds}, \emph{Transactions of the American Mathematical Society} \textbf{141} (1969), 465--504. \href{https://doi.org/10.1090/S0002-9947-1969-0243469-5}{DOI}.

\bibitem{Green1978}
M. L. Green, \emph{The moving frame, differential invariants and rigidity theorems for curves in homogeneous spaces}, \emph{Duke Mathematical Journal} \textbf{45} (1978), 735--779. \href{https://doi.org/10.1215/S0012-7094-78-04535-0}{DOI}.

\bibitem{Griffiths1974}
P. A. Griffiths, \emph{On Cartan's method of Lie groups and moving frames as applied to uniqueness and existence questions in differential geometry}, \emph{Duke Mathematical Journal} \textbf{41} (1974), 775--814. \href{https://doi.org/10.1215/S0012-7094-74-04180-5}{DOI}. \href{https://publications.ias.edu/sites/default/files/cartansmethod.pdf}{PDF}. \href{https://publications.ias.edu/node/207}{online}.

\bibitem{Gundogan2010}
H. G\"undo\u{g}an, \emph{The component group of the automorphism group of a simple Lie algebra and the splitting of the corresponding short exact sequence}, \emph{Journal of Lie Theory} \textbf{20}, no. 4 (2010), 709--737. \href{https://doi.org/10.5802/jolt.616}{DOI}. \href{https://www.heldermann-verlag.de/jlt/jlt20/guendola2e.pdf}{PDF}.

\bibitem{GurtinFriedAnand2010}
M. E. Gurtin, E. Fried, L. Anand, \emph{The Mechanics and Thermodynamics of Continua}, Cambridge University Press, Cambridge, 2010. \href{https://doi.org/10.1017/CBO9780511762956}{DOI}. \href{https://www.cambridge.org/highereducation/books/the-mechanics-and-thermodynamics-of-continua/D098B8CCA2EC48608BC2444FBD03D43F/stretch-strain-and-rotation/B3EF81CDFF2DBCBF22DA99A2FB7C1E42}{Chapter 7}.

\bibitem{Hadamard1895}
J. Hadamard, \emph{Sur les mouvements de roulement}, \emph{Mémoires de la Société des sciences physiques et naturelles de Bordeaux} (ser. 4) \textbf{5} (1895), 397--417.

\bibitem{Hietarinta1983}
J. Hietarinta, \emph{Integrable families of H\'enon--Heiles-type Hamiltonians and a new duality}, \emph{Physical Review A} \textbf{28}, no. 6 (1983), 3670--3672. \href{https://doi.org/10.1103/PhysRevA.28.3670}{DOI}.

\bibitem{Higham2008}
N. J. Higham, \emph{Functions of Matrices: Theory and Computation}, SIAM, Philadelphia, 2008. \href{https://doi.org/10.1137/1.9780898717778}{DOI}.

\bibitem{HwangThe2025}
J.-M. Hwang and D. The, \emph{Symmetries of $(2,3,5)$-distributions and associated Legendrian cone structures}, \emph{Annals of Global Analysis and Geometry} \textbf{67} (2025), article no. 18. \href{https://doi.org/10.1007/s10455-025-09992-1}{DOI}. \href{https://arxiv.org/pdf/2408.11459}{PDF}.

\bibitem{Jensen1977}
G. R. Jensen, \emph{Higher Order Contact of Submanifolds of Homogeneous Spaces}, Springer-Verlag, Lecture Notes in Mathematics, vol. 610, 1977. \href{https://doi.org/10.1007/BFb0068415}{DOI}.

\bibitem{JensenMussoNicolodi2016}
G. R. Jensen, E. Musso and L. Nicolodi, \emph{Surfaces in Classical Geometries: A Treatment by Moving Frames}, Springer, Cham, Universitext, 2016. \href{https://doi.org/10.1007/978-3-319-27076-0}{DOI}.

\bibitem{Jovanovic2025}
B. Jovanovi{\'c}, \emph{Contact line bundles, foliations and integrability}, \emph{Sbornik: Mathematics} \textbf{216}, no. 5 (2025), 689--713. \href{https://doi.org/10.4213/sm10156e}{DOI}. \href{https://arxiv.org/pdf/2502.02935}{PDF}.

\bibitem{Killing1888}
W. Killing, \emph{Die Zusammensetzung der stetigen endlichen Transformationsgruppen}, \emph{Mathematische Annalen} \textbf{31} (1888), 252--290. \href{https://doi.org/10.1007/BF01211904}{DOI}.

\bibitem{Killing1889a}
W. Killing, \emph{Die Zusammensetzung der stetigen endlichen Transformationsgruppen. Zweiter Theil}, \emph{Mathematische Annalen} \textbf{33} (1889), 1--48. \href{https://doi.org/10.1007/BF01444109}{DOI}.

\bibitem{Killing1889b}
W. Killing, \emph{Die Zusammensetzung der stetigen endlichen Transformationsgruppen. Dritter Theil}, \emph{Mathematische Annalen} \textbf{34} (1889), 57--122. \href{https://doi.org/10.1007/BF01446792}{DOI}.

\bibitem{Killing1890}
W. Killing, \emph{Die Zusammensetzung der stetigen endlichen Transformationsgruppen. Vierter Theil}, \emph{Mathematische Annalen} \textbf{36} (1890), 161--189. \href{https://doi.org/10.1007/BF01207837}{DOI}.

\bibitem{KnarrStroppel2025}
N. Knarr and M. J. Stroppel, \emph{Subalgebras of octonion algebras}, \emph{Journal of Algebra} \textbf{664} (2025), 42--74. \href{https://doi.org/10.1016/j.jalgebra.2024.10.004}{DOI}. \href{https://arxiv.org/pdf/2303.00335}{PDF}.

\bibitem{KruglikovLlabres2022}
B. Kruglikov and A. Llabrés, \emph{Differential invariants of curves in $G_2$ flag varieties}, \emph{Differential Geometry and its Applications} \textbf{82} (2022), 101889. \href{https://doi.org/10.1016/j.difgeo.2022.101889}{DOI}. \href{https://munin.uit.no/bitstream/10037/27795/2/article.pdf}{PDF}.

\bibitem{Lawson1970}
H. B. Jr. Lawson, \emph{Complete minimal surfaces in $S^3$}, \emph{Annals of Mathematics} (ser. 2) \textbf{92}, no. 3 (1970), 335--374. \href{https://doi.org/10.2307/1970625}{DOI}. \href{https://math.jhu.edu/~js/Math646/lawson.s3.pdf}{PDF}.

\bibitem{LeistnerNurowskiSagerschnig2017}
T. Leistner, P. Nurowski, and K. Sagerschnig,
\emph{New relations between $G_2$ geometries in dimensions 5 and 7},
\emph{International Journal of Mathematics} \textbf{28} (2017), no.~13, 1750094 (46 pp.). \href{https://doi.org/10.1142/S0129167X1750094X}{DOI}. \href{https://arxiv.org/pdf/1601.03979}{PDF}.

\bibitem{Lyons2003}
D. W. Lyons, \emph{An Elementary Introduction to the Hopf Fibration}, \emph{Mathematics Magazine} \textbf{76}, no. 2 (2003), 87--98. \href{https://doi.org/10.1080/0025570X.2003.11953158}{DOI}. \href{https://arxiv.org/pdf/2212.01642}{PDF}. \href{https://arxiv.org/abs/2212.01642}{online}.

\bibitem{McMillan2024}
B. B. McMillan, \emph{A characterization of Pfaffian embeddings from $(2,3,5)$- into flat $(4,7)$-geometries}, arXiv:2404.14988 (2024; revised 2026). \href{https://arxiv.org/pdf/2404.14988}{PDF}. \href{https://arxiv.org/abs/2404.14988}{online}.

\bibitem{MussoZenodo2026}
E. Musso, \emph{Supplementary material}, Zenodo (2026). \href{https://doi.org/10.5281/zenodo.24891896}{DOI}.

\bibitem{Nurowski2005}
P. Nurowski, \emph{Differential equations and conformal structures}, \emph{Journal of Geometry and Physics} \textbf{55}, no. 1 (2005), 19--49. \href{https://arxiv.org/pdf/math/0406400}{PDF}. \href{https://arxiv.org/abs/math/0406400}{online}.

\bibitem{OvsienkoTabachnikov2004}
V. Ovsienko and S. Tabachnikov, \emph{Projective Differential Geometry Old and New: From the Schwarzian Derivative to the Cohomology of Diffeomorphism Groups}, Cambridge Tracts in Mathematics, vol.~165, Cambridge University Press, Cambridge, 2004. \href{https://doi.org/10.1017/CBO9780511543142}{DOI}.

\bibitem{Penrose2004}
R. Penrose, \emph{The Road to Reality: A Complete Guide to the Laws of the Universe}, Jonathan Cape, London, 2004.

\bibitem{RamaniDorizziGrammaticos1982}
A. Ramani, B. Dorizzi, and B. Grammaticos, \emph{Painlev\'e conjecture revisited}, \emph{Physical Review Letters} \textbf{49}, no. 21 (1982), 1539--1541. \href{https://doi.org/10.1103/PhysRevLett.49.1539}{DOI}.

\bibitem{SemmelVanStraten2013}
M. Semmel and D. van Straten, \emph{An abelian surface with $(1,6)$-polarization}, \emph{Nonlinearity} \textbf{26}, no. 11 (2013), 2973--2992. \href{https://doi.org/10.1088/0951-7715/26/11/2973}{DOI}. \href{https://arxiv.org/pdf/1211.6200}{PDF (arXiv)}.

\bibitem{Vierkandt1892}
A. Vierkandt, \emph{Über gleitende und rollende Bewegung}, \emph{Monatshefte für Mathematik und Physik} \textbf{3}, no. 1 (1892), 31--38, 39--54, 97--116, 117--134. Four separately paginated installments; the section on two spheres is pp. 97--116. Russian translation in Nelin. Dinam. 11 (2015), 397--442. \href{https://doi.org/10.1007/BF01692422}{DOI I}. \href{https://doi.org/10.1007/BF01692423}{DOI II}. \href{https://doi.org/10.1007/BF01692429}{DOI III}. \href{https://doi.org/10.1007/BF01692430}{DOI IV}. \href{https://www.mathnet.ru/eng/nd487}{online}.

\bibitem{Zelenko2006a}
I. Zelenko, \emph{On variational approach to differential invariants of rank two distributions}, \emph{Differential Geometry and its Applications} \textbf{24} (2006), 235--259. \href{https://doi.org/10.1016/j.difgeo.2005.09.004}{DOI}. \href{https://arxiv.org/pdf/math/0402171}{PDF}.

\bibitem{Zelenko2006b}
I. Zelenko, \emph{Fundamental form and Cartan tensor of $(2,5)$-distributions coincide}, \emph{Journal of Dynamical and Control Systems} \textbf{12} (2006), 247--276. \href{https://doi.org/10.1007/s10450-006-0383-1}{DOI}. \href{https://arxiv.org/pdf/math/0402195}{PDF}.
\end{thebibliography}
\end{document}